\documentclass[11pt]{amsart} 
\usepackage[english]{babel}
\usepackage[T1]{fontenc}

\usepackage{amsmath, amssymb, latexsym, amsfonts, amscd, amsthm, extarrows, mathtools, enumerate, lmodern, graphicx, tikz-cd, fancyhdr, stackengine, upgreek, enumitem, mathrsfs}

\usepackage{hyperref}
\hypersetup{
    pdftoolbar = true, 
    pdftitle={P-ORDINARY HIDA THEORY}, 
    pdffitwindow=true, 
    colorlinks=true, 
    citecolor=blue, 
    filecolor=black, 
    linkcolor=red, 
    urlcolor=red, 
    hypertexnames=false
}

\newtheoremstyle{thmlike}
{8pt}
{3pt}
{\slshape}
{}
{\bfseries}
{.}
{1em}
{}

\newtheoremstyle{deflike}
{8pt}
{3pt}
{}
{}
{\bfseries}
{.}
{1em}
{}

\theoremstyle{thmlike}
\newtheorem{theorem}{Theorem}[section]
\newtheorem{proposition}[theorem]{Proposition}
\newtheorem{lemma}[theorem]{Lemma}
\newtheorem{corollary}[theorem]{Corollary}
\newtheorem{conjecture}[theorem]{Conjecture}

\theoremstyle{deflike}
\newtheorem{definition}[theorem]{Definition}
\newtheorem{remark}[theorem]{Remark}

\newtheorem{hypothesis}[theorem]{HYPOTHESIS}

\newcommand{\alg}{\mathrm{alg}}
\newcommand{\can}{\mathrm{can}}
\newcommand{\cusp}{\mathrm{cusp}}
\newcommand{\et}{\mathrm{ét}}

\newcommand{\Hodge}{\mathrm{Hodge}}

\newcommand{\mult}{\mathrm{mult}}

\newcommand{\opp}{\mathrm{op}}

\newcommand{\Pord}{\text{$P$-ord}}

\newcommand{\tor}{\mathrm{tor}}
\renewcommand{\top}{\mathrm{top}}
\newcommand{\tp}[1]{\prescript{t}{}{#1}} 

\newcommand{\diag}{\operatorname{diag}}
\newcommand{\ehom}{\operatorname{End}}
\newcommand{\fil}{\operatorname{fil}}
\newcommand{\gr}{\operatorname{gr}}
\newcommand{\Hecke}{\mathscr{H}}
\renewcommand{\hom}{\operatorname{Hom}}
\newcommand{\id}{\operatorname{id}}

\newcommand{\isom}{\operatorname{Isom}}
\renewcommand{\ker}{\operatorname{ker}}
\newcommand{\Wst}{W_{\mathrm{ST}}}

\newcommand{\Ig}{\operatorname{Ig}}
\newcommand{\incl}{\operatorname{incl}}
\newcommand{\nc}{\operatorname{nc}}
\newcommand{\rig}{\operatorname{rig}}
\newcommand{\Sh}{\operatorname{Sh}}
\newcommand{\Sord}{\mathscr{S}}
\newcommand{\spec}{\operatorname{Spec}}

\newcommand{\spm}{\operatorname{Spm}}
\newcommand{\w}{\omega}

\newcommand{\Gm}{\operatorname{\mathbb{G}_{m}}}

\newcommand{\Gal}{\operatorname{Gal}}
\newcommand{\GL}{\operatorname{GL}}
\newcommand{\Lie}{\operatorname{Lie}}
\newcommand{\SL}{\operatorname{SL}}

\newcommand{\GSp}{\operatorname{GSp}}
\newcommand{\GU}{\operatorname{GU}}
\newcommand{\SU}{\operatorname{SU}}

\renewcommand{\det}{\operatorname{det}}

\newcommand{\rk}{\operatorname{rank}}
\newcommand{\tr}{\operatorname{Tr}}
\renewcommand{\v}{\operatorname{\nu}} 

\newcommand{\Ind}{\operatorname{Ind}}

\newcommand{\res}{\operatorname{res}}

\renewcommand{\AA}{\mathbb{A}}
\newcommand{\AAcal}{\mathcal{A}}
\newcommand{\CC}{\mathbb{C}}
\newcommand{\EEcal}{\mathcal{E}}

\newcommand{\FF}{\mathbb{F}}

\newcommand{\HH}{\mathbb{H}}
\newcommand{\HHcal}{\mathcal{H}}
\newcommand{\hhfrak}{\mathfrak{h}}

\newcommand{\KK}{\mathcal{K}}
\newcommand{\LL}{\mathcal{L}}
\newcommand{\MM}{\mathrm{M}}
\newcommand{\MMcal}{\mathcal{M}}
\newcommand{\NN}{\mathbb{N}}
\newcommand{\OO}{\mathcal{O}}
\newcommand{\PP}{\mathcal{P}}

\newcommand{\QQ}{\mathbb{Q}}
\newcommand{\bQQ}{\overline{\QQ}}
\newcommand{\RR}{\mathbb{R}}
\newcommand{\RRcal}{\mathcal{R}}
\newcommand{\TT}{\mathbb{T}} 
\newcommand{\VV}{\mathbb{V}}
\newcommand{\VVcal}{\mathcal{V}}
\newcommand{\Vscr}{\mathscr{V}}
\newcommand{\WW}{\mathbb{W}}
\newcommand{\WWcal}{\mathcal{W}}
\newcommand{\Wscr}{\mathscr{W}}
\newcommand{\ZZ}{\mathbb{Z}}
\newcommand{\bZZ}{\overline{\ZZ}}

\newcommand{\p}{\mathfrak{p}}

\renewcommand{\d}{\operatorname{\mathbf{d}}} 

\newcommand{\la}{\langle} 
\newcommand{\ra}{\rangle}
\newcommand{\brkt}[2]{\la #1, #2 \ra}
\newcommand{\brktdotdot}{\brkt{\cdot}{\cdot}}
\newcommand{\absv}[1]{\left|#1\right|}

\newcommand {\ol}[1] {\overline{#1}}
\newcommand {\ul}[1] {\underline{#1}}

\newcommand{\at}{\makeatletter @\makeatother}

\title[$P$-ordinary Hida Theory on unitary groups]{$P$-ordinary Hida Theory on unitary groups}

\author[D. Marcil]{David Marcil}
\address{David Marcil, Department of Mathematics, University of Oregon, Fenton Hall, Eugene, OR 97403, USA}
\email{dmarcil\at uoregon.edu}

\date{\today}
\subjclass[2010]{Primary: 11F33, 11F55, 11F70, 11F85. Secondary: 11F03, 11G18, 11R23}
\keywords{Types, $P$-ordinary representations, Hida families}

\usepackage{comment}
\newcommand {\DM}[1] {\large \textbf{\textcolor{orange}{DM: #1}}}

\begin{document}

\begin{abstract}
    	We construct $p$-adic Hida families of $P$-ordinary cuspidal forms on a general unitary group $G$, where $P$ is a standard parabolic subgroup of $G(\QQ_p)$ satisfying a natural Hodge condition. Our work is inspired by analogous work of Pilloni for $P$-ordinary families on symplectic groups, which in turn generalizes work of Hida. This present article extends such frameworks in two significant ways. 
    
    	Firstly, we allow weights to be arbitrary (sufficiently regular) characters of the maximal torus of $G$, rather than restricting to characters that factor through the cocenter of the the Levi subgroup $L$ of $P$. In particular, our modular forms are valued in finite-dimensional algebraic representations of $L$ and not necessarily scalar-valued. However, it is worth noting that weights within a given family still only vary in $P$-parallel directions. More precisely, our families are $r$-dimensional, where $r$ is the rank of the center of $L$.
    
    	Secondly, we allow cusp forms to have a nontrivial nebentypus at $p$, that is, we do not impose hyperspecial level structure at $p$. This allows deeper ramification properties at $p$ and introduces smooth finite-dimensional representations of $L(\ZZ_p)$ in the data of our Hida families. To the best of the author's knowledge, such representations only appear in the current literature on Hida theory as one-dimensional characters.
    
   	 In \cite{Mar26b}, the author uses the results of this paper to construct $p$-adic $L$-functions associated to such $P$-ordinary Hida families on $G$.
\end{abstract}

\maketitle

\setcounter{tocdepth}{2}
\tableofcontents

\section{Introduction}
Let $G = \GU(V)$ be the general unitary group associated to an $n$-dimensional Hermitian vector space $V$ over a CM field $\KK$ of degree $2d$ over $\QQ$. Throughout this article, we fix a rational prime $p$ and assume it satisfies Katz's ordinary splitting condition: all primes above $p$ in the maximal totally real subfield $\KK^+$ of $\KK$ split in $\KK$. In particular, the places above $p$ in $\KK$ admit a CM-type $\Sigma$ and $G$ splits above $p$. Let $P$ denote a standard upper triangular parabolic of $G(\QQ_p)$. The aim of the present paper is to establish $P$-ordinary Hida theory on $G$. Our approach follows the one of Pilloni \cite{Pil12}, where he constructs $P$-ordinary families for $G = \GSp_{2g}$. 

A natural example is $P = B$, the upper triangular Borel subgroup. In this case, our results recover exactly the ones of \cite{Hid02} for unitary groups to construct $nd$-dimensional ($B$-)ordinary Hida families. 

Another example is $P = P_{\Hodge}$, the Hodge parabolic whose Levi subgroup $H$ is the product $H = \prod_{w \in \Sigma} \GL(a_w) \times \GL(b_w)$, where $(a_w, b_w)$ is the signature of $V$ at $w$. The Levi $H$ is naturally identified with the Galois group of the Igusa tower associated to $G$.

The advantage of $P_{\Hodge}$ over $B$ is that $P_{\Hodge}$-ordinary families are significantly more general than $B$-ordinary families. Namely, a cusp form is $P_{\Hodge}$-ordinary if $2d$ Hecke operators at $p$ have slope 0, whereas it is $B$-ordinary if $dn$ Hecke operators at $p$ have slope 0. However, the disadvantage is that $P_{\Hodge}$-ordinary Hida families are $2d$-dimensional.

More generally, our only assumption on $P$ is that $B \subset P \subset P_{\Hodge}$. This allows us to consider the action of $P$ on the Igusa tower associated to $G$, a key feature used several times throughout our work. A similar assumption appears in \cite{Pil12} in the symplectic setting.

\begin{remark}
The results of \cite{Pil12} are used in \cite{LiuRos20} to construct $p$-adic $L$-functions for $P$-ordinary families on symplectic groups. Similarly, \cite{Hid02} is used in \cite{EHLS} to construct $p$-adic $L$-functions for $B$-ordinary families on unitary groups, and such applications of Hida families (in other settings) are abundant in the literature. In upcoming work \cite{Mar26b}, the author uses the results of the present work to construct $p$-adic $L$-functions for $P$-ordinary families on unitary groups.
\end{remark}

To achieve our goal, we construct a $P$-ordinary projection operator $e_P$ acting on the space $S_\kappa(K_r, \tau, R)$ (resp. $V^{\cusp}(\kappa_p, \tau; R)$) of classical (resp. $p$-adic) cusp forms of weight $\kappa$, $P$-nebentypus $\tau$ and level $K_r = K^pI_{P, r}$ with coefficients in some $p$-adic ring $R$. Here, $\kappa_p$ is the $p$-adic weight associated to $\kappa$, $K^p$ is a fixed tame level, $I_{P, r}$ is a pro-$p$ $P$-Iwahori subgroup of level $r$, and $\tau$ is an irreducible representation of $L(\ZZ_p/p^r\ZZ_p)$.

To the best of the author's knowledge, the literature in similar settings typically assumes:
\begin{enumerate}
	\item The weight $\kappa$, as an algebraic character of the maximal torus $T$ of $G$, extends to a character of the Levi $L$ of $P$. This simplifies certain proofs but is not required for the underlying geometry of Hida families. In the current paper, we allow $\kappa$ to be any weight in which case our proofs simply have to consider the induced representation of $\kappa$ from $T$ to $L$, hence require some additional bookkeeping.
	
	In particular, given a ($p$-adic) $P$-ordinary cusp form $f$ with any weight $\kappa$, we can construct a $P$-ordinary Hida family containing $f$. However, it is worth noting this naturally related to Hypothesisat in that family, weights are only allowed to vary $\kappa$ in ``$P$-parallel'' direction. More precisely, if $\kappa'$ is a weight of another cusp form in that family, $\kappa' - \kappa$ extends to a character of $L$. Therefore, families are $r$-dimensional, where $r$ is the rank of the center of $L$
	
	\item The level $K_r = K_0 = K^pG(\ZZ_p)$ is hyperspecial at $p$. By allowing more general level structure at $p$, we can therefore construct families for cusp forms that have a nontrivial $P$-nebentypus $\tau$ at $p$. Here, $\tau$ is a smooth finite-dimensional irreducible representation of $L(\ZZ_p)$. Therefore, geometrically, we consider twists of automorphic vector bundles by the space $\MMcal_\tau$ on which $\tau$ acts.
	
	Even Hida's original results in \cite{Hid02, Hid04} establish $B$-ordinary Hida theory with hyperspecial levels at $p$. Experts often use generalizations of these results with a nontrivial $B$-nebentypus $\tau$. However, in that case, $\tau$ is a 1-dimensional character since the Levi of $B$ is $T$, which is abelian, and Hida's arguments are relatively easy to adapt. Therefore, the details are often omitted. In the present work, the author takes the opportunity to write down these details by establishing the more general theory for any finite-dimensional $P$-nebentypus.
\end{enumerate} 

The construction of $P$-ordinary families therefore relies on our ability of $p$-adically interpolating the spaces $e_PV_{\Pord}^{\cusp}(\kappa_p, \tau; R)$ of $P$-ordinary $p$-adic cusp forms. This is done by establishing a vertical control theorem (Theorem \ref{thm:VCT over cocenter}) over the Iwasawa algebra associated to the cocenter of $L$. Furthermore, to relate the members of such $p$-adic families to classical $P$-ordinary cusp forms, we establish a classicality theorem (Theorem \ref{thm:Pord forms extend outside ord locus}, Proposition \ref{prop:Pord forms on Ig rig r} and Corollary \ref{cor:iso level r Igusa to level r ord locus}) to prove an isomorphism between $e_PV_{\Pord}^{\cusp}(\kappa_p, \tau; R)$ and $e_PS_{\kappa}(K_r, \tau; R)$ for sufficiently regular weights $\kappa$.

To accomplish the strategy above, we follow Pilloni's approach and obtain the unitary group analogue of \cite[Théorème 1.1]{Pil12}. 

To state our main results, let $X_{K_r}$ denote the toroidal compactification of the Shimura variety associated to $G$ over $\ZZ_p$. Let $\Sord_r$ denote its geometric ordinary locus and $\Ig_n \to \Sord_r$ be the Igusa cover of level $n \geq r$. Our assumptions imply that $\Sord_r$ is nonempty and that $P$ naturally acts on the Igusa tower $\Ig = \varprojlim \limits_n \Ig_n$. 

Classical cusp forms are global sections of a cuspidal automorphic vector bundle $\w = \w_{\tau}^{\kappa}$ associated to $\kappa$ and $\tau$. On the other hand, $p$-adic cusp forms are certain global sections over the Igusa tower. One can pullback $\w$ over the ordinary locus and over the Igusa tower to compare classical and $p$-adic forms.

Lastly, let $\Lambda_L$ (resp. $\Lambda_L^\circ$) denote the Iwasawa algebra associated to the cocenter $Z(L)$ (resp. connected cocenter $Z(L)^\circ$) of $L$.

\begin{theorem}[Main results] \label{thm:main results}
	Let $\kappa$ be a dominant weight, $\tau$ be a $P$-nebentypus of level $r$ and $R$ be a sufficiently large $p$-adic ring.
	\begin{enumerate}
		\item (Proposition \ref{prop:Pord forms on Ig rig r})
			Let $\omega = \omega_\tau^\kappa$ and $\kappa_p$ be the $p$-adic weight associated to $\kappa$. Then,
			\[
				e_PH^0(\Ig_r/P, \omega_{/R}) \xrightarrow{\sim} e_PV^{\cusp}(\kappa_p, \tau; R)
			\]
		\item (Corollary \ref{cor:iso level r Igusa to level r ord locus})
			If $\kappa$ is $P$-regular, then
			\[
				e_PH^0(\Sord_r, \omega_{/R}) \xrightarrow{\sim} e_PH^0(\Ig_r/P, \omega_{/R})
			\]
		\item (Theorem \ref{thm:Pord forms extend outside ord locus})
			Assume Conjecture \ref{conj:base change}. If $\kappa$ is sufficiently regular, then
			\[
				e_PS_\kappa(K_r, \tau; R) \xrightarrow{\sim} e_PH^0(\Sord_r, \omega_{/R})
			\]
		\item (Theorem \ref{thm:VCT over cocenter})
			There is a finite free module $\VVcal_{\kappa_p, \tau}^{\Pord, *}$ over $\Lambda_L^\circ$ such that, for all $p$-adic $P$-parallel character $\theta_p$,
			\[
				\VVcal_{\kappa_p, \tau}^{\Pord, *} \otimes_{\Lambda_L, \theta_p} R
					\simeq
				\hom(e_PV^{\cusp}(\kappa_p+\theta_p, \tau; R), R).
			\]
	\end{enumerate}
\end{theorem}

The content of Conjecture \ref{conj:base change} is closely related to Hypothesis (Hyp1) in \cite[Section 2.4]{Hid02} (see Remark \ref{rmk:conj vs Hyp 1} for more details). The latter is used by Hida (along a few other hypotheses) to prove an axiomatic density theorem and control theorem in a general setting. 

	Without this conjecture, our work still proves a version of (iii) in Theorem \ref{thm:main results} over the residue field of $R$. However, we use this conjecture to lift this result integrally over $R$. The author hopes to return to its proof in subsequent work.

\subsubsection*{Structure of this paper.} 

As mentioned above, this paper is greatly inspired by the work of Pilloni establishing $P$-ordinary Hida theory. Accordingly, much of the structure of the present paper follows that of \cite{Pil12}, and readers familiar with loc. cit. will undoubtedly recognize similarities. Nevertheless, all the results presented in this work are original.

In Section \ref{sec:geom and reps}, we recall the theory of Shimura varieties associated to unitary groups while adapting certain notions for our purposes. In particular, we adapt the approach of \cite[Section 2]{EHLS} to study the Shimura variety $X_{K_r}$ whose level $K_r$ is pro-$p$ $P$-Iwahoric at $p$ and its away-from-$p$ integral model over $p$-adic rings.

More precisely, we first discuss both the $p$-adic and the archimedean structure of $G$ and various maps to compare them. In particular, we establish conventions to associate a $p$-adic weight $\kappa_p$ to a classical weight $\kappa$. Furthermore, we introduce the parabolic subgroup $P \subset G(\QQ_p)$, namely the main actor in this article. As mentioned above, the only crucial assumption on $P$ in this article is that $B \subset P \subset P_{\Hodge}$, where $P_{\Hodge}$ is essentially the parabolic that ``respects'' the Hodge signature of $G$. Most importantly, the Levi subgroup $H$ of $P_{\Hodge}$ corresponds to the Galois group of the Igusa tower associated to $G$ and algebraic representations of $H$ correspond to weights of modular forms.

The relevant objects associated to $P$ are certain (pro-$p$) $P$-Iwahoric subgroups $I_{P, r} \subset I^0_{P,r}$, as well as certain matrices in the center of the Levi subgroup $L$ of $P$. The former then appear as level $p$ structures of cusp forms, and a $P$-nebentypus is defined as a smooth representation of $L(\ZZ_p/p^r\ZZ_p) \simeq I^0_{P,r} / I_{P,r}$, while the latter are used in other sections to define Hecke operators at $p$. Lastly, we define the notion of $P$-nebentypus as smooth irreducible representations of $L(\ZZ_p)$, where $L$ is the Levi subgroup of $P$.


In Section \ref{sec:Pord rep theory}, we establish various results to study $P$-ordinary components of algebraic representations. The underlying idea is that automorphic sheaves are locally isomorphic to such representations, therefore this section establishes local results that are later used globally over Shimura varieties. Furthermore, this section deals with both classical (algebraic) representations and $p$-adic (topological) representations of $H$ as they relate to classical and $p$-adic forms respectively.

The main technicalities in this section involve using the Levi $L$ as a middle ground between the maximal torus $T$ and the Levi $H$ of the Hodge parabolic $P_{\Hodge}$. More precisely, we use transitivity of induction to view algebraic representations of $H$ as spaces of functions valued in induced representations of $L$. This allows us to prove results about all dominant characters $\kappa$ of $T$ instead of restricting our attention to what we call ``$P$-parallel'' weights, i.e. characters that extend naturally to characters of $L$ (or equivalently, characters that factor through the cocenter of $L$).

Then, the main results of this section describe the behavior of these representations under the action of Hecke operators associated to the matrices introduced in the previous section.


In Section \ref{sec:classical and padic forms of level K P r}, we introduce classical modular forms of weight $\kappa$ and $P$-nebentypus $\tau$ of level $K_r$ as well as their $p$-adic analogues. The former are defined as global sections of automorphic sheaves $\omega = \omega_\tau^\kappa$ associated to $\kappa$ and $\tau$ over $X_{K_r}$, while the latter are defined as certain global sections over the Igusa tower $\Ig_\infty$, a pro-finite étale cover of the ordinary locus $\Sord_r$ of $X_{K_r}$. We introduce (equivalent) scalar-valued and vector-valued perspectives as both have their own advantages in later sections. 

More precisely, instead of taking $SP(\ZZ_p)$-invariant global section over the Igusa tower to define $p$-adic forms, we prefer studying the larger space of $P^u(\ZZ_p)$-invariant sections. Here, $SP$ is the subgroup of matrices in $P$ whose blocks along the diagonal all have determinant 1, while $P^u$ is the unipotent radical subgroup of $P$. When considering modular forms with hyperspecial level at $p$ and $P$-parallel weights, the cohomology of $\Ig_{\infty} / SP(\ZZ_p)$ is sufficient (as in \cite{Hid02, Pil12}). However, for our purposes of including non-trivial $P$-nebentypus in this theory, it is necessary to allow a non-trivial action of $L(\ZZ_p) \simeq P(\ZZ_p) / P^u(\ZZ_p)$. In particular, taking $P = P_{\Hodge}$, the action of $P^u_{\Hodge}$ is trivial and our space of $p$-adic forms corresponds to the full cohomology of the Igusa tower $\Ig_{\infty}/P^u_{\Hodge} = \Ig_{\infty}$.

One important result describes the natural \emph{$p$-adification} map sending classical forms to $p$-adic forms. The key observation is that the pullback of $\omega$ over the ordinary locus becomes a trivial vector bundle. This is a well-known fact to anyone studying $p$-adic modular forms. However, again due to the inclusion of a non-trivial $P$-nebentypus $\tau$, these vector bundles may not be the trivial structure sheaf of $\Ig_\infty$ and might have higher rank instead. This is one fact that justifies our interest in the vector-valued perspective mentioned above.

The other important result establishes a fundamental isomorphism between $p$-adic forms and differential objects over the Igusa tower. This map allows us to later obtain a classicality result for $p$-adic forms by studying the $P$-ordinary part of these differential objects.


In Section \ref{sec:classical Pord forms}, we study Hecke operators as correspondences to study classical $P$-ordinary modular forms. Following \cite{Hid02}, we introduce $T_p$-operators acting on ``true'' modular forms (global sections over $X_{K_r}$), as well as $U_p$-operators acting on ``false'' modular forms (global sections over the ordinary locus $X_{K_r}$).

The first results in this section mainly focus on the integrality of both $U_p$ and $T_p$ as well as their comparison modulo $p$. These are essentially direct analogues of the results in Appendice A of \cite{Pil12}. However, there are a few crucial differences:
\begin{enumerate}
	\item Our results deal with all such operators, as opposed to only the one associated to the Hodge parabolic. Nonetheless, we reduce our proofs to this Hodge parabolic case when possible.
	
	\item As mentioned earlier in this introduction, the results of \cite{Hid02, Hid04, Pil12} are stated for modular forms with hyperspecial level at $p$. Therefore, we spend some time to include the details to adapt the Hecke correspondences over level $r$. Fortunately, this does not significantly affect the proofs as all covers from level $r$ to level $0$ are étale. Nonetheless, the author prefers stating these more general statements. See Remarks \ref{rmk: Ur and Tr instead of U0 and T0} and \ref{rmk: U and T instead of just U} for more details.
\end{enumerate}

These results allow us to prove that the space of $P$-ordinary ``true'' modular forms is isomorphic to the space of $P$-ordinary ``false'' modular forms modulo $p$. As mentioned above, to obtain an integral version of this result over $p$-adic rings, we use Conjecture \ref{conj:base change} (related to \cite[Hypothesis (Hyp1)]{Hid02}).


In Section \ref{sec:classicality}, we study the action of the $U_p$-operators, associated to $P$, introduced in the previous section on $p$-adic modular forms. The goal is to establish an isomorphism between the space of $P$-ordinary $p$-adic cusp forms and the space of $P$-ordinary ``false'' cusp forms. This is a standard result in Hida theory. One of the novelties here is that we provide the necessary details to include finite-dimensional $P$-nebentypus.

This is done by first showing two fundamental facts. Firstly, these Hecke operators, locally on Igusa covers, are compatible with the representation theoretic Hecke operators from Section \ref{sec:Pord rep theory}. Secondly, the fundamental isomorphism Proposition \ref{prop:fundamental isomorphism} established is Hecke equivariant. Therefore, analyzing the $P$-ordinary part of $p$-adic cusp forms is equivalent to analyzing the $P$-ordinary part of the cohomology of some differential sheaves $\omega$, associated to a weight $\kappa$ and $P$-nebentypus $\tau$, on the Igusa tower and reducing statements to properties of induced representations. 

With this in hand, we show that the $U_p$-operators reduce the level of Igusa covers via their action on cohomology groups. In other words, the $P$-ordinary Hecke projector $e_P$ descend the cohomology of the infinite Igusa tower to its lowest level over the ordinary locus. One technicality arises when dealing with a non-trivial $P$-nebentypus $\tau$ of level $r$: The ``lowest level'' is not the first Igusa variety $\Ig_1$ over the ordinary locus $\Sord$ with hyperspecial level at $p$ but instead $\Ig_r$ over the ordinary locus $\Sord_r$ of $X_{K_r}$. This is due to the fact that modular forms with a ($P$-)nebentypus of level $r$ are only well-defined over Shimura varieties whose level at $p$ is ``at least $p^r$''. This fortunately does not introduce any significant difficulties in the theory.

Lastly, we show that $P$-ordinary global section of $\omega$ over this lowest tier of the Igusa tower all arise from $P$-ordinary global sections over the Igusa tower, provided $\kappa$ is sufficiently regular. This is due to a combination of Nakayama's lemma with the vanishing modulo $p$ of $P$-ordinary forms over the ``non-Igusa'' branches of $\Sord_r$.


In Section \ref{sec:VCT}, we interpolate the spaces of $P$-ordinary $p$-adic modular forms over weight space. The underlying strategy follows Hida's axiomatic approach from \cite[Section 2.5]{Hid02}.

Let $T = T(\ZZ_p)$ denote the maximal torus of $G(\ZZ_p)$ and let $\Lambda_T$ denote its associated $\ZZ_p$-Iwasawa algebra. In particular, a $\ZZ_p$-valued character $\kappa_p$ of $T$ corresponding to $\ZZ_p$-points of the weight space $\WWcal_T = \spec \Lambda_T$. One can easily define a $\Lambda_T$-module $\VVcal^{\Pord, *}$ whose pullback above $\kappa_p$  is canonically isomorphic to the Pontryagin dual of the space $e_P V(\kappa_p; \ZZ_p)$ of $P$-ordinary $p$-adic cusp forms of weight $\kappa_p$. In other words, $\VVcal^{\Pord, *}$ $p$-adically interpolates the spaces $e_P V(\kappa_p; \ZZ_p)$ over $\WWcal_T$. 

To construct and study $P$-ordinary Hida families, it is important to also show that $\VVcal^{\Pord, *}$ is well-behaved. Namely, we prove that it is finite free over $\Lambda_T^\circ$, the $\ZZ_p$-Iwasawa algebra associated to the maximal pro-$p$ subgroup $T^\circ(\ZZ_p)$ of $T(\ZZ_p)$. This is done by considering eigenspaces of the action of the quotient $\Delta_T = T(\ZZ_p) / T^\circ(\ZZ_p)$ (using Teichmüller lifts) and following a standard argument using Nakayama's lemma. This yields a vertical control theorem (see Theorem \ref{thm:VCT over torus}) over the weight space of $T(\ZZ_p)$.

However, we do not expect this statement over $\Lambda_T$ to have direct applications in $p$-adic Hodge theory or in the theory of $p$-adic $L$-functions. Instead, we reformulate Theorem \ref{thm:VCT over torus} over $\Lambda_L$, the $\ZZ_p$-Iwasawa algebra associated to the cocenter $T_L(\ZZ_p) = P(\ZZ_p) / SP(\ZZ_p)$ of $L(\ZZ_p)$. 

The main observation is that the space of $P$-parallel weights corresponds to the natural embedding of $\WWcal_L = \spec \Lambda_L \subset \WWcal_T$. Furthermore, given any $p$-adic weight $\kappa_p$, one can translate this embedding by $\kappa_p$ and, most importantly, the image of this $\kappa$-translated embedding $\iota_{L, \kappa_p}$ contains all $P$-parallel shifts $\kappa_p$. Therefore, we pullback $\VVcal^{\Pord, *}$ to a $\Lambda_L$-module via $\iota_{L, \kappa_p}$ and obtain a vertical control theorem that $p$-adically interpolates spaces of $P$-ordinary $p$-adic modular forms in $P$-parallel directions (starting at any weight $\kappa_p$). The analogous statement incorporating a non-trivial $P$-nebentypus $\tau$ follows immediately.

\begin{remark}
	This situation is similar to the one in \cite[Remark 4.7]{BR21} where the authors can obtain a vertical control theorem over a large weight space associated to some maximal torus. However, they prefer establishing the statement over ``the correct'' smaller weight space as the latter is the one with ties to $p$-adic Hodge theory.
	
	Furthermore, in \cite{Mar26b}, the author pairs an Eisenstein measure over $\Lambda_L$ (constructed in \cite{Mar26c}) with a $P$-ordinary Hida family and again, the formal statement uses this vertical control theorem over the smaller weight space $\WWcal_L$.
\end{remark}

Lastly, we conclude this section by reformulating this vertical control theorem in terms of $P$-ordinary Hecke algebras. This finally yields the desired construction of well-behaved $P$-ordinary Hida families for unitary groups as irreducible components of these $P$-ordinary Hecke algebras.


\subsubsection*{Acknowledgments} 

The author thanks Michael Harris for introducing him to the study $P$-ordinary automorphic representations, as well as his guidance and constant support. Furthermore, the author thanks Ellen Eischen, Andrew Graham, Yu-Sheng Li, Zheng Liu, Vincent Pilloni, Juan Esteban Rodríguez Camargo, Giovanni Rosso, Christopher Skinner, and Eric Urban for insightful discussions related to Hida theory over the years. Lastly, the author also thanks Elena Mantovan and Maria Fox for explaining various details on the Newton stratification of unitary Shimura varieties.

\subsection{Notation and conventions.} \label{subsec:notation and conventions}
Let $\bQQ \subset \CC$ be the algebraic closure of $\QQ$ in $\CC$. For any number field $F \subset \bQQ$, let $\Sigma_F$ denote its set of complex embeddings $\hom(F, \CC) = \hom(F, \bQQ)$.

Throughout this article, we fix a quadratic imaginary field $\KK \subset \bQQ$ with ring of integers $\OO = \OO_{\KK}$. Let $c \in \Gal(\KK/\QQ)$ denote complex conjugation, the unique nontrivial automorphism. Given a place $w$ of $\KK$, we denote its conjugate $c(w)$ as $\bar{w}$.

Given a representation $\rho$ of some group $G$, we always denote its contragredient representation by $\rho^\vee$. We write $\brktdotdot_\rho$ for the tautological pairing between $\rho$ and $\rho^\vee$.

We denote the kernel $\ZZ(2\pi i) \subset \CC$ of the exponential map $\exp : \CC \to \CC^\times$ by $\ZZ(1)$. Given any commutative ring $R$, we set $R(1) := R \otimes \ZZ(1)$.

Given a map $R \to R'$ of commutative rings and an $R$-module $M$, we write $M_{R'}$ for the base change $M \otimes_R R'$ of $M$ to $R'$. 

Let $M$ be an $R$-module endowed with an action of some group $G$. For any representation $\tau$ of $G$, we denote the $\tau$-isotypic component of $M$ by $M[\tau]$. We say that $\tau$ occurs in $M$ if $M[\tau] \neq 0$.

Fix an integer prime $p$ that is unramified in $\KK$. For the remainder of this article, we assume the following :

\begin{hypothesis}\label{hyp:above p split}
	Each place $v^+$ of $\KK^+$ above $p$ splits as $v^+ = w \bar{w}$ in $\KK$, for some place $w$ of $\KK$ such that $w \neq \bar w$.
\end{hypothesis}

\begin{remark} \label{rmk:identification K w and K bar w}
	Throughout this article, using the hypothesis above, we implicitly identify $\KK_w = \KK_{\bar w} = \KK^+_{v^+}$ for each place $v^+ = w \bar w$ of $\KK^+$ above $p$.
\end{remark}

We say that a commutative ring $R$ is a \emph{$p$-adic ring} if $R$ is a mixed characteristic complete discrete valuation ring which is finite flat over $\ZZ_p$. If $R$ is also an algebra over some other ring $S$, we say that $R$ is a \emph{$p$-adic $S$-algebra}.

Fix an algebraic closure $\bQQ_p$ of $\QQ_p$ and an embedding $\incl_p : \bQQ \hookrightarrow \bQQ_p$. Define
\[
	\bZZ_{(p)} = \{z \in \bQQ : \v_p(\incl_p(z)) \geq 0 \} \ ,
\]
where $\v_p$ is the canonical extension to $\bQQ_p$ of the normalized $p$-adic valuation on $\QQ_p$. 

Let $\CC_p$ be the completion of $\bQQ_p$. The map $\incl_p$ yields an isomorphism between its valuation ring $\OO_{\CC_p}$ and the completion of $\bZZ_{(p)}$ which extends to an isomorphism $\iota : \CC \xrightarrow{\sim} \CC_p$. In particular, $\CC$ is viewed as an algebra over $\ZZ_p$ (or even $\bZZ_{(p)}$) via $\iota$.

Fix an embedding $\iota_\infty : \bQQ \hookrightarrow \CC$ such that $\incl_p = \iota \circ \iota_\infty$. Identify $\bQQ$ with its images $\iota_\infty(\bQQ) \subset \CC$ and $\incl_p(\bQQ) \subset \CC_p$.

Given $\sigma \in \Sigma_{\KK}$, the embedding $\incl_p \circ \sigma$ determines a prime ideal $\p_\sigma$ of $\Sigma_\KK$. There may be several embeddings inducing the same prime ideal. Similarly, given a place $w$ of $\KK$, let $\p_w$ denote the corresponding prime ideal of $\OO$.

Under Hypothesis \ref{hyp:above p split}, for each place $v^+$ of $\KK^+$ above $p$, there are exactly two primes of $\OO$ above $v^+$. Fix a set $\Sigma_p$ containing exactly one of these prime ideals for each place $v^+ \mid p$. Moreover, let 
\begin{equation} \label{eq:def of Sigma wrt Sigma p}
    \Sigma = \{\sigma \in \Sigma_\KK \mid \p_\sigma \in \Sigma_p\}\,,
\end{equation}
a CM type of $\KK$, see \cite[p.202]{Kat78}. In particular, $\Sigma$ and $c \Sigma$ are disjoint, and $\Sigma_\KK = \Sigma \cup c\Sigma$. We often identify $\Sigma$ with $\Sigma_{\KK^+}$ via restriction from $\KK$ to $\KK^+$.


\section{Geometry and Representations} \label{sec:geom and reps}
\subsection{Unitary Groups} \label{subsec:unitary groups}

Let $V$ be an $n$-dimensional $\KK$-vector space, equipped with a non-degenerate Hermitian pairing $\brktdotdot_{V}$ with respect to the quadratic imaginary extension $\KK/\KK^+$ fixed in the previous section.

\subsubsection{Unitary PEL datum.} \label{subsec:unitary pel datum}
Let $\delta \in \OO$ be totally imaginary and prime to $p$. Define $\brktdotdot = \tr_{\KK / \QQ}(\delta \brktdotdot_{V})$. This choice of $\delta$ and Hypothesis \ref{hyp:above p split} ensure the existence of an $\OO$-lattice $\VV \subset V$ such that the restriction of $\brktdotdot$ to $\VV$ is integral and yields a perfect pairing on $\VV\otimes \ZZ_p$.

For each $\sigma \in \Sigma_{\KK}$, set $V_{\sigma} := V \otimes_{\KK, \sigma} \CC$ and fix a $\CC$-basis of $V_\sigma$ diagonalizing the pairing $\brktdotdot$. We assume that the basis is chosen so that the corresponding diagonal matrix is $\diag(1, \ldots, 1, -1, \ldots, -1)$ with $a_\sigma$ entries equal to $1$ and $b_\sigma = n - a_\sigma$ entries equal to $-1$. Fixing such a basis, let $h_{\sigma} : \CC \to \ehom_{\RR}(V_{\sigma})$ be $h_{\sigma} = \diag(z 1_{a_{\sigma}}, \bar{z} 1_{b_{\sigma}})$.

Let $h = \prod_{\sigma \in \Sigma} h_{\sigma} : \CC \to \ehom_{\KK^+ \otimes \RR}(V \otimes \RR)$, using the canonical identification
\[
    \prod_{\sigma \in \Sigma}
        \ehom_{\RR}(V_{\sigma}) 
    = 
        \ehom_{\KK^+ \otimes \RR}(V \otimes \RR)
\]
provided by our fixed choice of CM type $\Sigma$ of $\KK$. The \emph{signature} of $h$ is defined as the collection of pairs $\{(a_\sigma, b_\sigma)\}_{\sigma \in \Sigma_K}$.

The signature of $h$ is naturally related to the pure Hodge structure of weight $-1$ on $V_\CC = V \otimes \CC$ determined by $h$. Namely, we have $V_\CC = V^{-1, 0} \oplus V^{0,-1}$ where $h(z)$ acts as $z$ on $V^{-1,0}$ and as $\bar{z}$ on $V^{0,-1}$. By definition, the complex dimension of $V^{-1,0} \otimes_{\OO \otimes \CC, \sigma} \CC$ is equal to $a_\sigma$ if $\sigma \in \Sigma$ and $b_{\sigma}$ if $\sigma \in \Sigma_K \setminus \Sigma$. 

\begin{hypothesis}[Ordinary hypothesis] \label{hyp:ordinary hypothesis}
	For all embeddings $\sigma, \sigma' \in \Sigma_{\KK}$, if $\p_{\sigma} = \p_{\sigma'}$, then $a_{\sigma} = a_{\sigma'}$.
\end{hypothesis}

Using this hypothesis, given a place $w$ of $\KK$ above $p$, we can define $(a_{w}, b_{w}) := (a_{\sigma}, b_{\sigma})$, where $\sigma \in \Sigma_\KK$ is any embedding such that $\p_\sigma = \p_w$.

The tuple 
\[
    \PP = 
        (
            \KK, c, \OO, \VV, 
            2\pi\sqrt{-1}\brktdotdot, h
        )
\]
is a PEL datum of unitary type, as defined in \cite[Section 2.1-2.2]{EHLS}. We denote the reflex field of $\PP$, as defined in \cite[Section 1.2.5.4]{Lan13}, by $F_\PP$. 

\begin{remark} \label{rmk:p splits in reflex field}
	As discussed in \cite[Section 2.3]{EHLS}, it is known that $F_\PP$ is contained in the algebraic closure of $\KK$. Furthermore, Hypothesis \ref{hyp:ordinary hypothesis} implies that $p$ totally splits in $F_\PP$.
\end{remark}

One can associate a group scheme $G = G_\PP$ over $\ZZ$ to $\PP$ whose $R$-points are
\begin{equation} \label{eq:def sim uni gp}
	G(R) = \{ (g, \nu) \in \GL_{\OO \otimes R}(\VV \otimes R) \times R^\times \mid \brkt{gx}{gy} = \nu \brkt{x}{y}, \forall x, y \in L \otimes R \},
\end{equation}
for any commutative ring $R$. We define the signature of $G$ as the signature of the underlying homomorphism $h$.

Note that $G_{/\QQ}$ is a reductive group. Moreover, our assumptions on $p$ imply that $G_{/\ZZ_p}$ is smooth and $G(\ZZ_p)$ is a hyperspecial maximal compact of $G(\QQ_p)$.

\subsection{Structure of $G$ over $\ZZ_p$}\label{subsec:structure of G over Zp}
\subsubsection{Comparison to general linear groups.} \label{subsubsec:comp to gen linear groups}
For each prime $w$ of $\OO_\KK$ above $p$, denote the localization of $\KK$ at $w$ by $\KK_w$ and its ring of integers by $\OO_w$. As in Remark \ref{rmk:identification K w and K bar w}, we fix identifications $\KK_w = \KK_{\bar w}$ and $\OO_w = \OO_{\bar w}$.

The factorization $\OO \otimes \ZZ_p = \prod_{w \mid p} \OO_{w}$, over such primes $w$, yields a decomposition $\VV \otimes \ZZ_p = \prod_{w \mid p} \VV_w$. We consider both $\VV_w$ and $\VV_{\bar{w}}$ as $\OO_w$-lattices. 

The above factorization of $\VV \otimes \ZZ_p$ corresponds to 
\begin{equation} \label{eq:prod GL(L otimes Zp)}
    \GL_{
        \OO \otimes \ZZ_p
    }(\VV \otimes \ZZ_p) 
        \xrightarrow{\sim} 
    \prod_{w \mid p} 
        \GL_{\OO_w}(\VV_w), 
            \ \ \ \ g \mapsto (g_{w})_{w \mid p} \,,
\end{equation}
a canonical $\ZZ_p$-isomorphism. From the above, we see that $G$ splits at $p$ and obtain the identification
\begin{equation} \label{eq:prod G over Zp}
    G_{/\ZZ_p} 
        \xrightarrow{\sim} 
    \Gm \times 
    \prod_{w \in \Sigma_p} 
        \GL_{\OO_w}(\VV_w), 
            \ \ \ \ (g, \nu) \mapsto (\nu, (g_{w})_{w \in \Sigma_p}) \,.
\end{equation}

Furthermore, our assumption above on the pairing $\brkt{\cdot}{\cdot}$ implies that for each $w \mid p$, there is an $\OO_w$-decomposition of $\VV_w = \VV_w^+ \oplus \VV_w^-$ such that 
\begin{enumerate}
	\item $\rk_{\OO_w}{\VV_w^+} = a_{w}$ and $\rk_{\OO_w}{\VV_w^-} = b_{w}$;
	\item Upon restricting $\brkt{\cdot}{\cdot}$ to $\VV_w \times \VV_{\ol{w}}$, the annihilator of $\VV_w^\pm$ is $\VV_{\ol{w}}^{\pm}$. Hence, one has a perfect pairing $\VV_w^+ \oplus \VV_{\ol{w}}^- \to \ZZ_p(1)$, again denoted $\brktdotdot$.
\end{enumerate}

Fix dual $\OO_w$-bases (with respect to the perfect pairing above) for $\VV_w^+$ and $\VV_{\ol{w}}^-$. They yield isomorphisms
\begin{equation} \label{eq:GL(Lw pm) basis}
    \begin{tikzcd}
            \GL_{a_w}(\OO_w) 
                \arrow[r, "\sim"] 
        &
            \GL_{\OO_w}(\VV_w^+) 
                \arrow[r, "dual"] 
        &
            \GL_{\OO_w}(\VV_{\ol{w}}^-) 
                \arrow[r, "\sim"] 
        &
            \GL_{b_{\ol{w}}}(\OO_{w})
    \end{tikzcd}
\end{equation}
such that the composition is the adjoint map $A \mapsto A^* = \tp{\ol{A}}$ on $\GL_{a_w}(\OO_w) = \GL_{b_{\ol{w}}}(\OO_w)$. Furthermore, this induces an identification $\GL_{\OO_w}(\VV_w) = \GL_{n}(\OO_w)$ such that the obvious map
\begin{equation}\label{eq:GL(Lw) basis}
    \GL_{\OO_w}(\VV_w^+) 
        \times 
    \GL_{\OO_w}(\VV_w^-) 
        \hookrightarrow 
    \GL_{\OO_w}(\VV_w)
\end{equation}
is simply the diagonal embedding of block matrices.

Let $\VV^\pm = \prod_{w \mid p} \VV_w^\pm$ and let $H := \GL_{\OO \otimes \ZZ_p}(\VV^+)$. The identification \eqref{eq:GL(Lw pm) basis} above induces a canonical isomorphism
\begin{equation} \label{eq:def H}
    H \cong
    \prod_{w \mid p}
        \GL_{a_{w}}(\OO_w) = 
    \prod_{w \in \Sigma_p}
        \GL_{a_{w}}(\OO_w) \times 
        \GL_{b_{w}}(\OO_w).
\end{equation}

\begin{remark} \label{rmk:notation conv for algebraic groups}
    Here, we view $H$ as an algebraic group over $\OO \otimes \ZZ_p$. Namely, for any algebra $S$ over $\OO \otimes \ZZ_p$, we have $H(S) = \GL_S(\VV^+ \otimes_{\OO \otimes \ZZ_p} S)$. This technically leads to the confusion in notation since $H(\OO \otimes \ZZ_p)$ is equal to the set $\GL_{\OO \otimes \ZZ_p}(\VV^+)$ (also denoted $H$ above). However, we keep this convention of denoting an algebraic group by its set of points over its base ring, ignoring this minor abuse in notation.

    For instance, the algebraic group denoted $\GL_{a_w}(\OO_w)$ above technically stands for $\GL(a_w)_{/\OO_w}$. We use such a convention in many instances without comments.
\end{remark}

\subsubsection{Parabolic subgroups of $G$ over $\ZZ_p$.} \label{subsubsec:para subgp of G over Zp}
For $w \mid p$, let 
\begin{equation} \label{eq:def partitions dw}
	\d_{w} = \left( n_{w,1}, \ldots, n_{w, t_{w}} \right)
\end{equation}
be a partition of $a_{w} = b_{\ol{w}}$. Let $P_{\d_{w}} \subset \GL_{a_{w}}(\OO_w)$ denote the standard parabolic subgroup
\[
    P_{\d_{w}}
        =
    \left\{
        \begin{pmatrix}
            M_{t_w} & & * &  & * \\
              & \ddots & & & \\
            0 & &  M_i &  &* \\
              & & & \ddots &  \\
            0 & &  0 & & M_1 \\
        \end{pmatrix} \in \GL_{a_w}(\OO_w) 
            \;\Bigg\vert\;
        M_i \in \GL_{n_{w,i}}(\OO_w)
    \right\}
\]
corresponding to $\d_{w}$. Denote its unipotent radical subgroup by $P_{\d_w}^u$, its Levi by $L_{\d_w}$ and maximal subtorus by $T_w$. Note that $L_{\d_w} \simeq \GL_{n_{w,t_w}}(\OO_w) \times \ldots \GL_{n_{w,1}}(\OO_w)$.

Define the parabolic $P_H \subset H$ as the $\ZZ_p$-parabolic that corresponds to the products of all the $P_{\d_{w}}$ via the isomorphism \eqref{eq:def H}. Its unipotent radical $P_H^u$, Levi factor $L_H$ and maximal subtorus by $T_H$ are obtained similarly.

Let $P^+ \subset G_{/\ZZ_p}$ be the parabolic subgroup that stabilizes $\VV^+$ and such that
\begin{equation} \label{eq:def P+}
    P^+ 
        \twoheadrightarrow 
    \Gm \times P_H \subset \Gm \times H
\end{equation}
is surjective, where the map to the first factor is the similitude character $\nu$ and the map to the second factor is projection to $H$. 

For $w \in \Sigma_p$, let $P_{w}$ be the parabolic subgroup of $\GL_{\OO_w}(\VV_w)$ given by
\begin{equation} \label{eq:def of local parabolic Pw}
    P_w = 
    \left\{
        \begin{pmatrix}
		A & B \\
		0 & D
        \end{pmatrix} 
            \in \GL_{n}(\OO_w) \mid
                A \in P_{\d_w}, 
                D \in P^{\opp}_{\d_{\ol{w}}}
    \right\} \ ,
\end{equation}
via the isomorphisms \eqref{eq:GL(Lw pm) basis} and \eqref{eq:GL(Lw) basis}.

We identify $P = \prod_{w \in \Sigma_p} P_{w}$ as a subgroup of $G_{/\ZZ_p}$ via \eqref{eq:prod G over Zp}. Our choices of bases above imply that under the isomorphisms \eqref{eq:prod G over Zp} and \eqref{eq:GL(Lw pm) basis}, $P^+$ corresponds to
\begin{equation} \label{eq:iso P+ with Gm x P}
	P^+ \xlongrightarrow{\sim} \Gm \times P\,.
\end{equation}

This induces an isomorphism $L_H \cong L_P := P/P^u$, where $P^u$ is the unipotent radical of $P$. We again identify $L_P$ as the subgroup of $P$ consisting of collections of block-diagonal matrices (the sizes of the blocks are determined by the partitions $(\d_w)_{w \mid p}$). 

\begin{remark} \label{rmk:trivial partition}
    The trivial partition of $a_{w}$ is $(1, \ldots, 1)$ (of length $t_{w} = a_{w}$). If the partitions fixed above are all trivial, we write $B_w$, $B$ and $B^+$ instead of $P_w$, $P$ and $P^+$. In this case, $L_B = B/B^u$ is equal to $Z_{L_B}$ and identified with the maximal torus subgroup of $\prod_{w \in \Sigma_p} \GL_n(\OO_w)$
\end{remark}

\begin{remark} \label{rmk:Hodge partition}
    The Hodge partition of $a_{w}$ (equivalently, the \emph{other} trivial partition) is $a_w$ itself (of length $t_{w} = 1$). If all the partitions above are such we write $P_{a_w, b_w}$, $P_{\Hodge}$ and $P_{\Hodge}^+$ instead of $P_w$, $P$ and $P^+$. In this case, $L_{\Hodge} = P_{\Hodge}/P_{\Hodge}^u$ is simply $H$ as defined in \eqref{eq:def H}.
\end{remark}

\begin{definition} \label{def:def of PIwahori of level r}
    We define the $P$-Iwahori subgroup of $G$ of level $r \geq 0$ as
    \[
        I_r^0 = I_{P,r}^0 :=
        \left\{
            g \in G(\ZZ_p) \mid 
                g \text{ mod } p^r 
                \in P^+(\ZZ_p/p^r \ZZ_p)
        \right\}
    \]
    and the pro-$p$ $P$-Iwahori subgroup $I_r = I_{P,r}$ of $G$ of level $r$ as 
    \[
        I_r = I_{P,r} :=
        \left\{
            g \in G(\ZZ_p) \mid 
                g \text{ mod } p^r 
                \in (\ZZ_p/p^r\ZZ_p)^\times 
                \times P^u(\ZZ_p/p^r \ZZ_p)
        \right\}.
    \]
\end{definition}

\begin{remark} \label{rmk:not parahoric}
    We refrain from referring to $I_r^0$ as a \emph{parahoric} subgroup of $G$. This terminology is usually reserved for stabilizers of points in Bruhat-Tits building. We make no attempt here to introduce our construction from the point of view of these combinatorial and geometric structures.
\end{remark}

The inclusion of $L_P(\ZZ_p)$ in $I_r^0$ yields a canonical isomorphism 
\begin{equation} \label{eq:iso LP mod pr with Ir0 mod Ir}
    L_P(\ZZ_p/p^r\ZZ_p) \xrightarrow{\sim} I_r^0/I_r \ .
\end{equation}

We later consider (vector-valued) modular forms that are fixed under the action of $I_r$, for some $r \gg 0$, such that $I_r^0/I_r$ acts via an irreducible representation $\tau$. Considering the isomorphism above, such $\tau$ is simply a smooth irreducible representation of $L_P(\ZZ_p)$ and we refer to such representations as \emph{$P$-nebentypus} of level $r \gg 0$.

For each $w \in \Sigma_p$, one similarly defines $I_{w, r}^0$ and $I_{w, r}$ by replacing $P^+$ by $P_{w}$ and working in $\GL_{n}(\OO_w)$ instead of $G(\ZZ_p)$. Let
\begin{equation} \label{eq:facto PIwahori over Sigma p}
    I_r^{\GL} = 
    \prod_{w \in \Sigma_p}
        I_{w, r} 
        \ \ \ \text{and} \ \ \ 
    I_r^{0,\GL} = 
    \prod_{w \in \Sigma_p} 
        I_{w, r}^0 \,,
\end{equation}
so that $I_{r}$ and $I_{r}^0$ correspond to $\ZZ_p^\times \times I_{P,r}^{\GL}$ and $\ZZ_p^\times \times I_{P,r}^{0, \GL}$ respectively, via the isomorphisms \eqref{eq:prod G over Zp} and \eqref{eq:GL(Lw pm) basis}.

Lastly, using the identifications \eqref{eq:def H}, set 
\begin{equation} \label{eq:def of PIwahori in H}
    I^H_r = I_r^{\GL} \cap H
        \ \ \ \text{and} \ \ \ 
    I^H_{w,r} = I_{w,r} \cap (\GL_{a_w}(\OO_w) \times \GL_{b_w}(\OO_w)),
\end{equation}
and define both $I^{0,H}_r$ and $I^{0,H}_{w,r}$ similarly.

\subsubsection{Certain matrices at $p$} \label{subsubsec:certain matrices at p}
In subsequent sections, we study certain $P$-ordinary Hecke operators at $p$ associated to the parabolic subgroups introduced above. Therefore, let us define the following matrices :

Given $w \in \Sigma_p$ and $1 \leq j \leq n$, let $\beta_{w,j} \in \GL_{n}(\OO_w)$ denote the diagonal matrix
\begin{equation} \label{eq:def t w j}
    \beta_{w,j} = 
    \begin{cases}
        \diag(1_{a_w - j}, p1_j, 1_{b_w}),
            & 
        \text{if } j \leq a_w 
            \\
        \diag(p1_j, 1_{n-j}), 
            & 
        \text{if } j > a_w
    \end{cases}
\end{equation}

It corresponds to an element of $G(\QQ_p)$ under \eqref{eq:prod G over Zp} and \eqref{eq:GL(Lw) basis} (namely, all its other components are equal to 1), which we denote by $\beta_{w,j}$ again by abuse of notation.

Furthermore, let $r_w = t_w + t_{\ol{w}}$ and consider
\[
    \widetilde{\d}_w = 
    \left( 
        \widetilde{\d}_{w,1}, 
        \ldots,
        \widetilde{\d}_{w, t_w};
        \widetilde{\d}_{w,t_w+1}, 
        \ldots,
        \widetilde{\d}_{w, r_w}
    \right) :=
    \left( 
        n_{w, 1}, 
        \ldots, 
        n_{w, t_w} ; 
        n_{\ol{w}, t_{\ol{w}}}, 
        \ldots, 
        n_{\ol{w}, 1} 
    \right)\,,
\]
a partition of $n = a_w + b_w$. For $j=1, \ldots, r_w$, let $D_w(j)$ be the partial sum $\sum_{i=1}^j \widetilde{\d}_{w,i}$. We define
\begin{equation} \label{eq:definition of beta P}
    \beta_{P, p} =
    \prod_{w \in \Sigma_p}
    \prod_{j = 1}^{r_w-1}
        \beta_{w,D_w(j)}
\end{equation}

By construction, $\beta_{P,p}$ lies in the center $Z_{L_P}(\QQ_p)$ of $L_P(\QQ_p)$. More generally, we let $\HH_P \subset Z_{L_P}(\QQ_p)$ denote the submonoid generated by $\{\beta_{w, D_w(j)} : w \in \Sigma_p, 1 \leq j < r_w\}$.

\subsection{Structure of $G$ over $\CC$} \label{subsec:structure of G over C}
Consider the pure Hodge decomposition $V_\CC = \VV \otimes \CC = V^{-1, 0} \oplus V^{0, -1}$ of weight $-1$, as in Section \ref{subsec:unitary pel datum}, for the $\OO$-lattice $\VV$ associated to $\PP$. By definition of the reflex field $F = F_\PP$ of $\PP$, the graded piece $W = V/V^{0,-1}$ of the corresponding Hodge filtration is defined over $F$.

Let $S_p = \OO_F \otimes \ZZ_{(p)}$ and recall that $\OO$ denotes the ring of integers of $\KK$. Fix an $S_p$-submodule $\Lambda_0$ of $W$ that is stable under the $\OO$-action (induced by the action of $\OO$ on $\VV$) and such that $\Lambda_0 \otimes_{S_p} \CC = W$. The module $\Lambda_0^\vee = \hom_{\ZZ_{(p)}}(\Lambda_0, \ZZ_{(p)}(1))$ has a natural $\OO \otimes S_p$-action via
\[
    (b \otimes s)f(x) = f(\ol{b}sx)\,,
\]
for all $b \in \OO$ and $s \in S_p$.

Define $\Lambda = \Lambda_0 \oplus \Lambda_0^\vee$ and
\begin{align*}
    \brkt{\cdot}{\cdot}_{can} : \Lambda \times \Lambda &\to \ZZ_{(p)}(1) \\
    \brkt{(f_1,x_1)}{(f_2,x_2)}_{can} &= f_2(x_1) - f_1(x_2)
\end{align*}
so both $\Lambda_0$ and $\Lambda_0^\vee$ are isotropic submodules of $\Lambda$. Given any $b \in \OO$, we see that $\brkt{bx}{y}_{can} = \brkt{x}{\ol{b}y}_{can}$.

The pair $(\Lambda, \brkt{\cdot}{\cdot}_{can})$ induces an $S_p$-group scheme $G_0$ whose $R$-points are given by
\[
    G_0(R) = 
    \left\{ 
        (g, \nu) \in \GL_{R}(\Lambda \otimes_{S_p} R) \times R^\times \mid \brkt{gx}{gy}_{can} = \nu \brkt{x}{y}_{can}, x, y \in \Lambda \otimes R
    \right\} \ ,
\]
for any $S_p$-algebra $R$. Let $P_{h, 0} \subset G_0$ denote the parabolic subgroup that stabilizes $\Lambda_0$.

One readily checks that there is an isomorphism $V \cong \Lambda \otimes_{S_p} \CC$ of $\CC$-vector spaces that identifies $V^{-1,0}$ (resp. $V^{0, -1}$) with $\Lambda_0 \otimes_{S_p} \CC$ (resp. $\Lambda^\vee_0 \otimes_{S_p} \CC$) and the pairing $\brktdotdot$ with $\brktdotdot_{can}$. In other words, it yields an identification between $G_{/\CC}$ and $G_{0/\CC}$. Clearly, it identifies $P_{h, 0}(\CC)$ with $P_h(\CC)$, where $P_h$ is the stabilizer of the Hodge filtration on $L \otimes \RR$.

\begin{remark} \label{rmk:Lambda0 vs V -1 0}
    The advantage of introducing $\Lambda_0$ is that it is well-defined over $S_p$, as opposed to $V^{-1,0}$, allowing us to view classical algebraic weights $p$-adically, see Section \ref{subsubsec:padic weights}.
\end{remark}

Let $H_0 \subset G_0$ be the stabilizer of the polarization $\Lambda = \Lambda_0 \oplus \Lambda_0^\vee$. The natural projection
\begin{equation} \label{eq:iso H0 with Gm x GL(Lambda0vee)}
    H_0 \to \Gm \times \GL_{S_p} (\Lambda_0^\vee)
\end{equation}
is an isomorphism, and the isomorphism between $G_{/\CC}$ and $G_{0/\CC}$ above identifies $H_0(\CC)$ with $C(\CC)$, where $C_{/\RR}$ is the centralizer of $h$ under the conjugation action of $G_{/\RR}$. In what follows, we introduce an explicit relation between $H(\ZZ_p)$ and $H_0(S_p)$ over a common base ring.

Let $\KK'$ be the Galois closure of $\KK$ and $\p' \subset \OO_{\KK'}$ be the prime above $p$ determined by $\incl_p$. From \cite[Corollary 1.2.5.6]{Lan13}, $\KK'$ contains $F$. Therefore, we can view $S_0 := \OO_{\KK', (\p')}$ as an algebra over $S_p = \OO_{F, (p)}$.

By definition of $\KK'$, we have $\OO \otimes S_0 = \prod_{\sigma \in \Sigma_\KK} S_0$. This naturally induces decompositions $\Lambda_0 \otimes S_0 = \prod_{\sigma \in \Sigma_\KK} \Lambda_{0, \sigma}$ and $\Lambda_0^\vee \otimes S_0 = \prod_{\sigma \in \Sigma_\KK} \Lambda^\vee_{0, \sigma}$. Moreover, the identification \eqref{eq:iso H0 with Gm x GL(Lambda0vee)} yields an isomorphism
\begin{equation} \label{eq:prod H0 over S0}
    H_{0 /S_0} 
        \xrightarrow{\sim} 
    \Gm
        \times 
    \prod_{\sigma \in \Sigma_\KK}
        \GL_{\OO \otimes_{\OO, \sigma} S_0}(
            \Lambda_{0,\sigma}^\vee
        )
    \,.
\end{equation}

Since $S_0$ is a PID, one readily sees that $\Lambda_{0, \sigma}$ (resp. $\Lambda_{0,\sigma}^\vee$) is a free $S_0$-module of rank $a_\sigma$ (resp. $b_\sigma$). Furthermore, for each $\sigma \in \Sigma_\KK$, the pairing $\brktdotdot_{can}$ identifies $\Lambda^\vee_{0, \sigma c}$ with $\hom_{\ZZ_{(p)}}(\Lambda_{0, \sigma} ,\ZZ_{(p)}(1))$. Fix dual bases for $\Lambda_{0, \sigma}$ and $\Lambda^\vee_{0, \sigma c}$, so that \eqref{eq:prod H0 over S0} induces an identification
\begin{equation} \label{eq:H0 basis}
    H_{0\,/S_0} \xrightarrow{\sim} 
    \Gm \times 
    \prod_{\sigma \in \Sigma_\KK}
        \GL_{b_\sigma}(S_0) \ .
\end{equation}

Let $\OO'$ be the ring of integers of the smallest field $\LL' \subset \bQQ_p$ containing the image of all embeddings $\KK \hookrightarrow \bQQ_p$. In particular, $\LL'$ contains $\incl_p(\KK')$, hence $\incl_p$ identifies $\OO'$ as an $S_0$-algebra (and as an $S_p$-algebra).

Consider the factorization $\OO_{(p)} = \prod_{w \mid p} \OO_w$. Then, we have
\[
    \OO_{(p)} \otimes \OO' 
        = 
    \prod_{w \mid p} \OO_w \otimes \OO' 
        \xrightarrow{\sim}
    \prod_{w \mid p} 
        \prod_{
            \substack{
                \sigma \in \Sigma_\KK \\ 
                \p_\sigma = \p_w
            }
        } 
    \OO' 
        = 
    \prod_{\sigma \in \Sigma_\KK} \OO'\,,
\]
by definition of $\OO'$. This identification, together with the choice of basis for $\VV^+$ in Section \ref{subsubsec:comp to gen linear groups}, yields a decomposition
\[
    \VV^+ \otimes \OO' 
        = 
    \prod_{w \mid p} \VV_w \otimes \OO' 
        = 
    \prod_{\sigma \in \Sigma_\KK} (\OO')^{a_w}\,.
\]

Similarly, the choice of basis for $\Lambda_0$ in Section \ref{subsubsec:alg weights} induces
\[
    \Lambda_0 \otimes_{S_p} \OO' 
        = 
    \prod_{\sigma \in \Sigma_\KK} \Lambda_{0, \sigma} \otimes_{S_0} \OO'
        =
    \prod_{\sigma \in \Sigma_\KK} (\OO')^{a_\sigma}\,.
\]

From the above, we obtain an identification $\VV^+ \otimes \OO' = \Lambda_0 \otimes_{S_p} \OO'$ over $\OO \otimes \OO' = \OO_{(p)} \otimes \OO'$. Therefore, using the duality between $\Lambda_0$ and $\Lambda_0^\vee$, we have an isomorphism $H_{0 /\OO'} \xrightarrow{\sim} \Gm \times H_{/\OO'}$ given by
\begin{equation} \label{eq:iso H0 with Gm x H}
    (
        \nu, 
        (g_\sigma)_{\sigma \in \Sigma_\KK}
    ) 
        \mapsto
    \left(
        \nu, 
        (
            \prod_{
                \substack{
                    \sigma \in \Sigma_\KK \\
                    \p_\sigma = \p_w
                }
            }
                \nu \cdot
                \tp{g}_{\sigma c}^{-1}
        )_{w \mid p}
    \right)
\end{equation}
using the isomorphisms \eqref{eq:def H} and \eqref{eq:H0 basis}. Let $P_{H_0}$ denote the parabolic subgroup of $H_0$ corresponding to $\Gm \times P_H$ via \eqref{eq:iso H0 with Gm x H}. In other words, $P_{H_0}$ is the standard lower triangular parabolic subgroup of $H_{0 / \OO'}$ corresponding to the partitions $\{\d_\sigma\}_{\sigma \in \Sigma_\KK}$, where
\begin{equation} \label{eq:def partition d sigma}
	\d_\sigma = (n_{\sigma, 1}, \ldots, n_{\sigma, t_\sigma}) := (n_{\bar{w}, 1}, \ldots, n_{\bar{w}, t_{\bar w}}) = \d_{\bar w}
\end{equation}
is the partition of $b_\sigma = a_{\bar w}$ corresponding to the conjugate of the unique place $w$ of $\KK$ above $p$ such that $\p_\sigma = \p_w$.

\subsection{Unitary Shimura varieties and ramification at $p$}\label{subsec:unitary moduli space}
Let $K^p \subset G(\AA_f^p)$ be any open compact subgroup and set $K = G(\ZZ_p)K^p$. 

\subsubsection{Unitary moduli problem} \label{subsubsec:unitary moduli problem}
Define the moduli problem $\MM_{K} = \MM_{K}(\PP)$ as the functor that assigns, to any locally noetherian $S_p$-scheme $T$, the set of equivalence classes of quadruples $\ul{A} = (A, \lambda, \iota, \alpha K^p)$, where
\begin{enumerate}
    \item $A$ is an abelian scheme over $T$ of dimension $[\KK^+ : \QQ] n = \frac{1}{2}\rk_{\ZZ}(\VV)$;
    \item $\lambda : A \to A^\vee$ is a prime-to-$p$ polarization;
    \item $\iota : S_p \hookrightarrow \ehom_T A \otimes \ZZ_{(p)}$ such that $\iota(b)^\vee \circ \lambda = \lambda^\vee \circ \iota(\ol{b})$;
    \item $\alpha K^p$ is a $K^p$-level structure, in the sense of \cite[Section 2.1]{EHLS}. Namely, $\alpha$ is a rule that assigns, to each connected component $T^\circ$ of $T$, an isomorphism
    \[
        \alpha_t 
            : 
        \VV \otimes \AA_f^p 
            \xrightarrow{\sim}
        H^1(A_t, \AA_f^p)
    \]
    over $\OO_\KK \otimes \AA_f^p$ such that the $K^p$-orbit $\alpha K^p$ is $\pi_1(T, t)$-stable (where $t$ is an arbitrary geometric point of $T^\circ$). Furthermore, it identifies the pairing $\brktdotdot$ with a $\AA_f^{p, \times}$-multiple of the symplectic pairing on $H^1(A_t, \AA_f^p)$ induced by the Weil pairing and the polarization $\lambda$;
    \item $\Lie_T A$ satisfies the Kottwitz determinant condition defined by $(\VV \otimes \RR, \brkt{\cdot}{\cdot}, h)$, see \cite[Definition 1.3.4.1]{Lan13};
\end{enumerate}
and two quadruples $(A, \lambda, \iota, \alpha K^p)$ and $(A', \lambda', \iota', \alpha' K^p)$ are equivalent if there exists some prime-to-$p$ isogeny $f : A \to A'$ such that
\begin{enumerate}
    \item $\lambda$ and $f^\vee \circ \lambda' \circ f$ are equal, up to multiplication by some positive element in $\ZZ_{(p)}^\times$;
    \item $\iota'(b) \circ f = f \circ \iota(b)$, for all $b \in \OO_\KK$;
    \item $\alpha' K^p = f \circ \alpha K^p$.
\end{enumerate}


In this article, we always assume that $K$ is \emph{neat}, in the sense of \cite[Definition 1.4.1.8.]{Lan13}. Then, \cite[Corollary 7.2.3.10]{Lan13} implies that there is a smooth, quasi-projective $S_p$-scheme that represents this moduli problem $\MM_K$. By abuse of notation, we denote this scheme by $\MM_K$ again. If $K' = G(\ZZ_p)K'^{,p} \subset K$, there is a natural homomorphism $\MM_{K'} \to \MM_K$ induced by the ``forgetful map'' $\alpha K'^{,p} \mapsto \alpha K^p$. 
Similarly, given $g \in G(\AA_f^p)$, there is a canonical map $[g] : \MM_{gKg^{-1}} \to \MM_K$ induced by the functor $(A, \lambda, \iota, \alpha K^p) \mapsto (A, \lambda, \iota, \alpha g K^p g^{-1})$.

\subsubsection{Toroidal compactifications.} \label{subsubsec:toroidal compactification}
We now briefly recall the existence of toroidal compactifications of the moduli spaces above constructed in \cite{Lan13}. These are associated to \emph{smooth projective polyhedral cone decompositions}, a notion whose exact definition plays no role later in this article.

The only properties relevant for this thesis are that given such a polyhedral cone decomposition $\Omega$, there exists a smooth toroidal compactification $\MM^\tor_{K, \Omega}$ of $\MM_K$ over $S_p$, and that there exists a partial ordering on the set of such $\Omega$'s by \emph{refinements}. 

Given two polyhedral cone decompositions $\Omega$ and $\Omega'$, if $\Omega'$ refines $\Omega$, then there is a canonical proper surjective map $\pi_{\Omega', \Omega} : \MM_{K, \Omega'}^\tor \to \MM_{K, \Omega}^\tor$ which restricts to the identity on $\MM_K$. We view the inverse system $\MM_K^\tor := \{\MM_{K, \Omega}^\tor\}_\Omega$ as a tower.

\begin{remark} \label{rmk:towers as schemes}
    We often refer to the tower $\MM_K^\tor$ as if it were a single scheme and do not emphasize the specific compatible choices of $\Omega$ in some constructions. This is essentially justified by the Koecher's principle in many cases, see Remark \ref{rmk:Koecher principle}.
\end{remark}

Furthermore, if $K' \subset K$, the map $\MM_{K'} \to \MM_{K}$ extends canonically to maps $\MM_{K', \Omega}^\tor \to \MM_{K, \Omega}^\tor$, for each $\Omega$, and hence to a map $\MM_{K'}^\tor \to \MM_{K}^\tor$. This yields a tower (of towers) $\MM^\tor := \{\MM_{G(\ZZ_p)K^p}^\tor\}_{K^p \subset G(\AA_f^p)}$.

Similarly, the maps $[g] : \MM_{gKg^{-1}} \to \MM_K$ also extend canonically to maps $[g] : \MM_{gKg^{-1}}^\tor \to \MM_K^\tor$, for all $g \in G(\AA_f^p)$. Hence, $G(\AA_f^p)$ acts on $\MM^\tor$.

\subsubsection{Models of Shimura varieties over $p$-adic rings.} \label{subsubsec:Shi var of P Iwa level at p}

Let $\HHcal = \HHcal_\PP$ denote the conjugacy class of $h$ via the natural action of $G(\RR)$ on $\ehom_{\RR}(V \otimes \RR)$. The pair $(G, \HHcal)$ defines a \emph{Shimura datum} in the usual sense whose reflex field is again $F$.

Let $K = G(\ZZ_p)K^p$ be as in the beginning of Section \ref{subsec:unitary moduli space}. Let $\Sh_K(G,\HHcal)$ be the canonical model of the Shimura variety of level $K$ over $F$ associated to $(G,\HHcal)$. Then, the moduli space $\MM_{K\,/F}$ is the union of finitely many copies of $\Sh_K(G, \HHcal)$ (see \cite[Section 8]{Kot92}).

More precisely, let $V^{(1)}, \ldots, V^{(k)}$ be representatives for the isomorphism classes of all hermitian vector spaces that are locally isomorphic to $V$ at every place of $\QQ$. As explained in \cite[Section 2.3.2]{CEFMV}, there are finitely many such classes, in fact $k = \absv{\ker^1(\QQ, G)}$, where 
\[
    \ker^1(\QQ, G) = \ker\left( H^1(\QQ, G) \to \prod_v H^1(\QQ_v, G) \right).
\]

The base change of $\MM_{K}$ over $F$ is the disjoint union of $F$-schemes $\MM_{K, V^{(j)}}$, naturally indexed by the $V^{(j)}$ and all isomorphic to $\Sh_K(G, \HHcal)$. 

Assume that $V^{(1)} = V$. Over $S_p$, we denote the scheme-theoretic closure of $\MM_{K, V}$ in $\MM_{K}$ by $X_{K,V}$. Since the Hermitian vector space $V$ is fixed throughout this paper, we simply write $X_K$ for $X_{K,V}$. 

It is well-known that $X_K$ is a smooth, quasi-projective $S_p$-scheme. We refer to $X_K$ as a \emph{Shimura variety} of level $K$ (associated to $\PP$) and $\MM_K$ as a \emph{moduli space}. Denote the natural inclusion $X_K \hookrightarrow \MM_K$ over $S_p$ by $s_K$.

Furthermore, to work with compactified Shimura varieties, let $\Omega$ be a polyhedral cone decomposition, as in Section \ref{subsubsec:toroidal compactification}, and denote the scheme-theoretic closure of $X_K$ in $\MM_{K, \Omega}^{\tor}$ by $X_{K, \Omega}^{\tor}$. This is the natural smooth toroidal compactification of $X_K$ discussed in \cite[Sections 3-4]{Lan12} and, over $F$, it recovers the usual toroidal compactification of $\Sh_K(G, X)$. 

We often treat the tower $X_K^{\tor} := \{X_{K, \Omega}^{\tor}\}_\Omega$ as a single scheme, see Remark \ref{rmk:towers as schemes}, by implicitly taking a limit over all smooth projective polyhedral cone decompositions. We denote the natural inclusions $X_{K, \Omega}^{\tor} \hookrightarrow \MM_{K, \Omega}^{\tor}$ and $X_K^{\tor} \hookrightarrow \MM_{K}^{\tor}$ by $s_{K, \Omega}$ and $s_K$ respectively.

Given a neat compact open subgroup $K'^{,p} \subset K^p$, let $K' = G(\ZZ_p)K'^{,p}$. The map $\MM_{K'} \to \MM_K$ is compatible with the inclusions $s_K$ and $s_{K'}$, hence induces an analogous homomorphism $X_{K'} \to X_K$. The latter extends canonically to a map (of towers) $X_{K'}^\tor \to X_K^\tor$ on toroidal compactifications. 

A similar statement holds for $[g] : X_{gKg^{-1}} \to X_K$, for $g \in G(\AA_f^p)$. This induces an action of $G(\AA_f^p)$ on the profinite Shimura variety $X_{G(\ZZ_p)} := \varprojlim_{K^p} X_{G(\ZZ_p)K^p}$ of infinite tame level and its toroidal compactification $X_{G(\ZZ_p)}^\tor := \varprojlim_{K^p} X_{G(\ZZ_p)K^p}^\tor$.

\subsubsection{$P$-Iwahoric level subgroups.} \label{subsubsec:lvl subgp KPr}
We now introduce a more general level structure at $p$ via covers of $\MM_K$ and $\MM_K^{\tor}$.

Let $\ul{\AAcal} = (\AAcal, \lambda, \iota, \alpha)$ be the universal abelian scheme over $\MM_K$. Using \cite[Theorem 6.4.1.1]{Lan13}, $\AAcal$ can be extended to a semiabelian scheme over $\MM_K^\tor$ that is part of a degenerating family and which we still denote $\AAcal$. 

By \cite[Theorem 3.4.3.2]{Lan13}, there exists a dual semiabelian scheme $\AAcal^\vee$ together with homomorphisms $\AAcal \to \AAcal^\vee$, $S_p \to \ehom_{\MM_K^{\tor}} \AAcal$ and a $K^{(p)}$-level structure on $\AAcal$ that extend $\lambda$, $\iota$ and $\alpha$ respectively.

Define an $S_p$-scheme $\overline{\MM}_{K_r}$ over $\MM_K^{\tor}$ whose $S$-points is the set of $P^u_H(\ZZ_p)$-orbits of injections $\phi : \VV^+ \otimes \mu_{p^r} \hookrightarrow \AAcal[p^r]_{/S}$ of group schemes over $\OO \otimes \ZZ_p$ such that the image of $\phi$ is an isotropic subgroup scheme. 

\begin{remark} \label{rmk:Kr level structure on A}
	In other words, $\phi$ corresponds to a $P$-flag of an isotropic subgroup $\AAcal[p^r]_{/S}$ equipped with a choice of bases for each of the graded pieces of the $P$-flag. We refer to such objects as a \emph{$K_r$-level structure} on $\AAcal_{/S}$.
\end{remark}

The natural action of $\LL_r = L_H(\ZZ_p/p^r\ZZ_p)$ on $\VV^+ \otimes \mu_{p^r}$ induces an action of $P_H(\ZZ_p)$ on $\overline{\MM}_{K_r}$. Furthermore, the map $\overline{\MM}_{K_r}  \to \MM^\tor_K$ is étale and quasi-finite.

Let $\MM_{K_r}$ denote the pullback of $\overline{\MM}_{K_r}$ over $\MM_K$, i.e. we have the Cartesian commutative diagram 
\begin{equation} \label{eq:def pullback M Kr}
    \begin{tikzcd}
        \MM_{K_r}  
            \arrow[r, hook] \arrow[d] &
        \ol{\MM}_{K_r} 
            \arrow[d] \\
        \MM_K
            \arrow[r, hook] &
        \MM^{\tor}_K
    \end{tikzcd}
\end{equation}

\begin{remark} \label{rmk:moduli problem of level Kr over F}
    Recall that one can define an $F$-rational moduli problem  generalizing the one in Section \ref{subsec:unitary moduli space} for each neat open compact subgroup $K \subset G(\AA_f)$ (by essentially dropping all ``prime-to-$p$'' conditions). We again denote the corresponding moduli space by $\MM_K$. The $G(\AA_f^p)$-action on $\{\MM_K\}_{K^p}$ extends to an action of $G(\AA_f)$ on $\{\MM_K\}_K$. We do not include the exact details needed to modify the prior theory to $\MM_{K\,/F}$ and instead refer the reader to \cite[Section 2.1]{EHLS} or \cite[Corollary 7.2.3.10]{Lan13}.
    
    A choice of basis of $\ZZ_p(1)$ induces a natural isomorphism between the scheme $\MM_{K_r\, /F}$, defined as a pullback in \eqref{eq:def pullback M Kr}, and the moduli space $\MM_{I_r K^p\, /F}$ representing the $F$-rational moduli problem mentioned in the previous paragraph. Furthermore, this same choice identifies $\ol{\MM}_{K_r\, /F}$ with the normalization of $\MM_{K\, /F}^{\tor}$ in $\MM_{K_r\, /F}$. Therefore, we can think of $K_r$ as the level subgroup $K_{P,r} := I_{P,r}K^p$ without risk of confusion (when $P$ is clear from context).
\end{remark}

Over $S_p$, define $X_{K_r}$ (resp. $\ol X_{K_r}$) as the pullback of $\MM_{K_r}$ (resp. $\ol{\MM}_{K_r}$) via $s_K$. Hence, we have the commutative diagrams
\[
    \begin{tikzcd}
       X_{K_r}
            \arrow[r, hook] \arrow[d] &
        \MM_{K_r} 
            \arrow[d] & &
        \ol X_{K_r}
            \arrow[r, hook] \arrow[d] &
        \ol{\MM}_{K_r} 
            \arrow[d] \\
       	X_K
            \arrow[r, hook] &
        \MM_K & &
        X^{\tor}_K
            \arrow[r, hook] &
        \MM^\tor_K
    \end{tikzcd}\
\]

We denote the top two horizontal inclusions by $s_{K_r}$. All four vertical arrows are again $\LL_r$-torsors.

\begin{remark} \label{rmk:shi var of level Kr over F}
    As in Remark \ref{rmk:moduli problem of level Kr over F}, a choice of basis of $\ZZ_p(1)$ identifies $X_{K_r\, /F}$ with $\Sh_{I_rK^p}(G, X)_{/F}$ (the analogue of $\Sh_K(G, X)$ introduced in Section \ref{subsubsec:Shi var of P Iwa level at p} for $K = I_rK^p$), and identifies $\ol X_{K_r\, /F}$ with the normalization of $X_{K_r\, /F}^{\tor}$ in $X_{K_r\, /F}$.
\end{remark}

\subsubsection{Bad primes} \label{subsubsec:bad primes}
Let $l \neq p$ be any prime of $\QQ$ and consider the set $\PP_l$ of all primes of $\KK^+$ above $l$. Write $\PP_l = \PP_{l,1} \coprod \PP_{l,2}$, where $\PP_{l,1}$ is the subset of such primes that split in $\KK$ and $\PP_{l,2}$ is the complement. Therefore, one naturally has an identification
\[
    G(\QQ_l) = \prod_{v \in \PP_{l,1}} \GL_n(\KK_v^+) \times G_{l,2} \ ,
\]
where $G_{l,2}$ is the subgroup of elements $((x_w), t) \in \prod_{w \in \PP_{l,2}} \GL_n(\KK_w) \times \QQ_l^\times$ such that each $x_w$ preserve the Hermitian form on $V \times_{\KK} \KK_w$ with the same similitude factor $t$.

Let $S_l = S_l(K_l)$ be the subset of $\PP_l$ consisting of all places at which $K_l$ does not contain a hyperspecial subgroup. Let $S_{l, i} = S_l \cap \PP_{l, i}$ and define
\[
    G(\QQ_l)^{S_l} = 
    \begin{cases}
        \prod_{
            v \in 
                \PP_{l, 1} \backslash S_{l,1}
        } 
            \GL_n(\KK_v^+) \times G_{l, 2} \,, 
        & 
            \text{if } S_{l, 2} = \emptyset \\
        \prod_{
            v \in 
                \PP_{l, 1} \backslash S_{l,1}
        } 
            \GL_n(\KK_v^+) \,, 
        & 
            \text{otherwise.}
    \end{cases}
\]

In particular, we simply have $G(\QQ_l)^{S_l} = G(\QQ_l)$ if $S_l$ is empty. Then, let $S = S(K^p)$ be the set of primes $l \neq p$ such that $S_l$ is nonempty. We define 
\begin{equation} \label{eq:def G(A f S)}
    G(\AA_f^S)  = \prod_{l \notin S} G(\QQ_l) \times \prod_{l \in S} G(\QQ_l)^{S_l}\,,
\end{equation}


\section{$P$-ordinary representation theory} \label{sec:Pord rep theory}

\subsection{Weights and induced representations} \label{subsec:weights}
In later sections, modular forms are sometimes viewed as vector-valued or as scalar-valued (via their projection on the highest weight vector) depending on the context. Both perspectives have their advantages in different situations. 

In what follows, we discuss the standard topics of algebraic weights, their $p$-adic analogues as well as the highest weight representations they induce. In other words, we introduce notation to describe and compare both perspectives. 

Furthermore, for the purpose of studying $P$-ordinary modular forms, it is particularly convenient to study the relevant induced representations at the level of the Levi of $P$, see Propositions \ref{prop:Pord projection to L rep} and \ref{prop:padic Pord projection to L rep} as well as Propositions \ref{prop:Pord forms on Ig rig r} and \ref{prop:difference of Hecke operators and vanishing mod p}, their geometric consequences.

\begin{remark}
	In the following section, we strictly work with the groups $H$ and $H_0$, as opposed  to the bigger groups $G$ and $G_0$. Hence, we typically drop the subscripts ``$H$'' and ``$H_0$'' in what follows without comments. For instance, we write $P$ and $P_0$ for the parabolic subgroups $P_{H}$ and $P_{H_0}$ introduced in Sections \ref{subsec:structure of G over Zp} and Section \ref{subsec:structure of G over C} respectively. A similar convention holds for all objects related to $P$ and $P_0$.
\end{remark}

\subsubsection{Algebraic weights} \label{subsubsec:alg weights}
Let $B_0 = B_{H_0} \subset H_{0\,/S_0}$ be the Borel subgroup that corresponds to the product of the lower-triangular Borel subgroups via the isomorphism \eqref{eq:H0 basis}. In other words, $B_0$ is the (minimal) parabolic described at the end of Section \ref{subsec:structure of G over C} corresponding to the trivial partitions, see Remark \ref{rmk:trivial partition}. Let $T_{0} \subset B_{0}$ denote its maximal subtorus and let $B^u_{0}$ denote its unipotent radical subgroup.

Given an $S_0$-algebra $R$, a character $\kappa$ of $T_{0}$ over $R$ is identified via the isomorphism \eqref{eq:H0 basis} with a tuple
\[
    \kappa = 
        (
            \kappa_0, 
            (
                \kappa_{\sigma}
            )_{
                \sigma \in \Sigma_\KK 
            }
        ) \,,
\]
where $\kappa_0 \in \ZZ$ and $\kappa_{\sigma} = (\kappa_{\sigma, i}) \in \ZZ^{b_{\sigma}}$. For 
\[
    t = 
        (
            t_0, 
            ( 
                \diag(
                    t_{\sigma, b_{\sigma}}, 
                    \ldots, 
                    t_{\sigma, 1}
                )
            )_{
                \sigma \in \Sigma_\KK
            }
        ) \in T_{H_0} \,,
\]
one has
\begin{equation} \label{eq:def kappa(t) formula}
    \kappa(t) = 
    t_0^{\kappa_0} 
    \prod_{\sigma \in \Sigma_\KK} 
    \prod_{j=1}^{b_{\sigma}}
        t_{\sigma, j}^{\kappa_{\sigma, j}},
\end{equation}
and we refer to $\kappa$ as a \emph{weight}.

We say that $\kappa$ is \emph{dominant} if $\kappa_{\sigma, i} \geq \kappa_{\sigma, i+1}$ for all $\sigma \in \Sigma_\KK$, $1 \leq i < b_{\sigma}$, or equivalently if it is dominant with respect to $B_0$. Let $X^+(T_0)$ denote the set of dominant weights.

We say that $\kappa$ is \emph{$P_{H_0}$-regular} if $\kappa$ is dominant and $\kappa_{\sigma, N_{\sigma, j}} > \kappa_{\sigma, N_{\sigma, j+1}}$ for all $\sigma \in \Sigma_\KK$, $1 \leq j < t_\sigma$, where $N_{\sigma, j} = \sum_{i=1}^j n_{\sigma, i}$ and the integers $n_{\sigma, i}$ are as in Equation \eqref{eq:def partition d sigma}.

Lastly, we say that $\kappa$ is \emph{very $P_{H_0}$-regurlar} if $\kappa$ is $P_{H_0}$-regular and $\kappa_{\sigma, b_\sigma} \geq C$ for each $\sigma$. Here $C$ is a fixed (unspecified) constant depending only on the Shimura datum fixed in Section \ref{subsec:unitary pel datum}. 

\begin{remark}
	Note that $\kappa$ being (very) $B_{0}$-regular recovers the usual notion of $\kappa$ being regular. On the other hand, the condition of being $H_0$-regular is vacuous. In other words, all dominant weights are $H_0$-regular.
\end{remark}

Naturally, any integer $k \in \ZZ$ defines a constant weight $\kappa = \ul{k}$ by setting $\kappa_0 = \kappa_{\sigma, i} = k$ for all $\sigma \in \Sigma_\KK$, and $1 \leq i \leq b_\sigma$.

\subsubsection{$p$-adic weights}\label{subsubsec:padic weights}
The identification \eqref{eq:iso H0 with Gm x H} induces an embedding $T_H(\ZZ_p) \hookrightarrow T_0(\OO')$. Given $t = (\diag(t_{w, a_w}, \ldots, t_{w, 1})_{w \mid p}) \in T_H(\ZZ_p)$, its image in $T_0(\OO')$ is naturally identified with $x = (1, t^{-1})$ and we have
\begin{equation} \label{eq:relation kappa kappa p}
    \kappa(x) = \kappa_p(t)\,,
\end{equation}
where
\[
    \kappa_p(t) 
        = 
    \prod_{w \mid p}
    \prod_{
        \substack{
            \sigma \in \Sigma_\KK \\
            \p_\sigma = \p_w
        }
    }
    \prod_{j=1}^{a_\sigma}
        \sigma(t_{w,j})^{\kappa_{\sigma c, j}}\,.   
\]

We sometimes write
\begin{equation} \label{eq:tuple definition of kappa p}
    \kappa_p 
        = 
    (\kappa_{\sigma c})_{\sigma \in \Sigma_\KK} 
        \in 
    \prod_{\sigma \in \Sigma_\KK} \ZZ^{a_\sigma}\,,
\end{equation}
for convenience and refer to $\kappa_p$ as a \emph{$p$-adic weight} or as the \emph{$p$-adic weight associated to} $\kappa$. We say that $\kappa_p$ is dominant (resp. $P_{H}$-regular, very $P_{H}$-regular) if $\kappa$ is dominant (resp. $P_{H_0}$-regular, very $P_{H_0}$-regular). 

\subsubsection{Algebraic induction} \label{subsubsec:alg induction}
Let $L_0$ denote the Levi of the parabolic subgroup $P_0 \subset H_0$, $B_{L_0} = B \cap L_0$ denote the (lower-triangular) Borel subgroup of $L_0$ and $B^{u}_{L_0}$ denote its unipotent radical. 

Fix $\kappa \in X^+(T_0)$ and identify it with a character of $B_{L_0}$ by letting $B^{u}_{L_0}$ act trivially. Let $(\rho_{L_0,\kappa}, V_{L_0,\kappa})$ denote the algebraic representation $\Ind_{B_{L_0}}^{L_0} \kappa^{-1}$. Concretely, we view it as follows: For any $S_0$-algebra $R$, we have
\begin{align*}
    V_{L_0, \kappa, R}
        &:= 
    (V_{L_0, \kappa})_{/R} \\
        &\;= 
    \left\{
        f : {L_0}_{/R} \to \AA^1_{/R} 
            \;\vert\; 
        f(lb) = \kappa(b)f(l), \forall b \in B^\opp_{L_0}, l \in L_0
    \right\},
\end{align*}
and $L_0$ acts on $V_{L_0, \kappa, R}$ via $(\rho_{L_0,\kappa}(l)f)(l') = f(l^{-1} l')$, for all $l, l' \in L_0$. We implicitly extend this to an action of $P_0$ by letting its unipotent radical $P^{u}_0$ act trivially.

Similarly, we define
\begin{align*}
    W_{R}[\kappa]
        &:= 
    (W[\kappa])_{/R}
        = 
    \Ind_{P_0^\opp}^{H_0} (V_{L_0, \kappa, R}) \\
        &\;= 
    \left\{
        F : {H_0}_{/R} \to V_{L_0, \kappa, R} 
            \;\vert\; 
        F(p_0 h) = \rho_{L_0, \kappa}(p_0 )F(h), \forall p_0 \in P_0
    \right\},
\end{align*}
where $H_0$ acts on $W_{R}[\kappa]$ via $(h \cdot F)(h') = F(h'h)$, for all $h, h' \in H_0$. 

There is a natural $P_0$-equivariant linear map
\begin{align*}
    l_{\can} : W_{R}[\kappa] &\to V_{L_0,\kappa, R} \\
    F &\mapsto F(1).
\end{align*}

Furthermore, there is a natural restriction functor 
\begin{equation} \label{eq:res W to V}
    \res : W_{R}[\kappa] \to \hom(P_0^\opp/P^{\opp,u}_0, V_{L_0, \kappa, R})
\end{equation}
and we denote its kernel by $W^0_R[\kappa]$. In fact, we have
\begin{equation} \label{eq:SES W and V}
    0 \to W^0_R[\kappa] \to W_R[\kappa] \xrightarrow{l_\can} V_{L_0, \kappa, R} \to 0,
\end{equation}
for all $\kappa \in X^+(T_0)$.

\subsubsection{Topological induction} \label{subsubsec:top induction}
Let $\RRcal$ be a $p$-adic $S_0$-algebra and let $K = \RRcal[1/p]$ (not to be confused with the level $K$ of Shimura varieties). 

Let $L$ denote the Levi subgroup of $P$, $B$ denote the standard upper-triangular Borel subgroup of $H$. Fix a $p$-adic weight $\kappa_p$ and view it as a character of $B_L = B \cap L$ implicitly.

Define
\begin{align*}
    \Vscr_{L, \kappa_p, K}
        = 
    \left\{
        f : L(\QQ_p) \to K 
            \;\vert\; 
        f(lb) = \kappa_p(b)f(l), \forall b \in B_L(\QQ_p), l \in L(\QQ_p)
    \right\},
\end{align*}
where $L(\QQ_p)$ acts on $\Vscr_{L, \kappa_p, K}$ via $(\rho_{L,\kappa_p}(l) f)(l') := f(l^{-1}l')$, for all $l, l' \in L$. We implicitly extend this to an action of $P$ by letting $P^{u}$ act trivially. 

\begin{remark}
	Throughout this article, we identify $\Vscr_{L, \kappa_p, K}$ as the dual of the $L(\QQ_p)$-representation obtained on $V_{L_0, \kappa, K}$ via the embedding $L(\QQ_p) \hookrightarrow L_0(K)$ induced from the identification \eqref{eq:iso H0 with Gm x H}.
\end{remark}

Observe that all $f \in \Vscr_{L, \kappa_p, K}$ is uniquely determined by its restriction on $L(\ZZ_p)$. Conversely, any function $f_0 : L(\ZZ_p) \to K$ satisfying $f_0(gb) = \kappa_p(b)f_0(g), \forall b \in B_L(\ZZ_p)$ uniquely extends to an element of $\Vscr_{L, \kappa_p, K}$. This is an easy consequence of the Iwasawa decomposition $L(\QQ_p) = L(\ZZ_p)B_L(\QQ_p)$.

In what follows, we implicitly identify an element of $\Vscr_{L, \kappa_p, K}$ with its restriction on $L(\ZZ_p)$. Let $\Vscr_{L, \kappa_p, \RRcal}$ denote the $\RRcal$-submodule of functions $f \in \Vscr_{L, \kappa_p, K}$ such that $f(l) \in \RRcal$ for all $l \in L(\ZZ_p)$.

Similarly, we define
\begin{align*}
    \Wscr_{K}[\kappa_p]
        = 
    \left\{
        F : H(\QQ_p) \to \Vscr_{L, \kappa_p, K} 
            \;\vert\;
        F(ph) = \rho_{L, \kappa_p}(p)(F(h)), \forall p \in P(\QQ_p)
    \right\},
\end{align*}
where $H$ acts on $\Wscr_K[\kappa_p]$ via $(h \cdot F)(h') = F(h'h)$, for all $h, h' \in H$. Again, one can identify an element of $\Wscr_K[\kappa_p]$ with its restriction on $H(\ZZ_p)$. Let $\Wscr_\RRcal[\kappa_p]$ denote the $\RRcal$-submodule of functions $F \in \Wscr_K[\kappa_p]$ such that $F(h) \in \Vscr_{L, \kappa, \RRcal}$ for all $h \in H(\ZZ_p)$.

In this case, we have a $P$-equivariant linear map
\begin{align*}
    l_{\can} : \Wscr_K[\kappa_p] &\to \Vscr_{L,\kappa_p,K} \\
    F &\mapsto F(1)
\end{align*}
and a restriction map $\res : \Wscr_K[\kappa_p] \to \hom(P(\QQ_p)/P^{u}(\QQ_p), \Vscr_{L, \kappa_p, K})$. Let $\Wscr^0_K[\kappa_p]$ denote the kernel of $\res$ and $\Wscr^0_\RRcal[\kappa_p] = \Wscr^0_K[\kappa_p] \cap \Wscr_\RRcal[\kappa_p]$. This fits into the short exact sequence
\[
    0 \to \Wscr^0_\RRcal[\kappa_p] \to \Wscr_\RRcal[\kappa_p] \to \Vscr_{L, \kappa_p, \RRcal} \to 0
\]
of $L(\ZZ_p)$-representations.

\subsubsection{Comparisons} \label{subsubsec:comparisons}
Suppose furthermore that $\RRcal$ contains the ring $\OO'$ introduced in Section \ref{subsec:structure of G over C}, so that $H_0(K)$ is well-defined. Denote the map $H(\QQ_p) \hookrightarrow H_0(K)$ induced from the identification \eqref{eq:iso H0 with Gm x H} by $\varphi$. It yields natural embeddings
\begin{align*}
    i_L 
        : 
    V_{L_0, \kappa, K}
        &\to 
    \Vscr_{L, \kappa_p, K}
        \\
    f 
        &\mapsto 
    [
        L(\QQ_p) \xhookrightarrow{\varphi} L_0(K) \xrightarrow{f} \AA^1(K)
    ]
\end{align*}
and
\begin{align*}
    i_H 
        : 
    W_K[\kappa] 
        &\to 
    \Wscr_K[\kappa_p]
        \\
    F 
        &\mapsto 
    [
        H(\QQ_p) \xhookrightarrow{\varphi} H(K) \xrightarrow{F} V_{L_0, \kappa, K}
    ]
\end{align*}

At the level of group actions, given $l \in L_H(\ZZ_p)$, $i_L$ can be viewed as the identity
\begin{equation}\label{eq:relation kappa vs kappa p on L H ZZp}
    \rho_{L_0, \kappa}(\tp{l}^{-1}) = \rho_{L, \kappa_p}(l)\,,
\end{equation}
where we abuse notation to denote the element of $L_{H_0}(K)$ corresponding to $l$ under the isomorphism \eqref{eq:iso H0 with Gm x H} by $\tp{l}^{-1}$. A similar statement holds for $i_H$.

\begin{remark}
    As we will see later from \eqref{eq:Theta P vector}, the map $i_H$ is the local analogue of mapping classical modular forms to $p$-adic modular forms.
\end{remark}

This yields the commutative diagram
\begin{center}
\begin{tikzcd}
    0
        \arrow[r] &
    W^0_\RRcal[\kappa]
        \arrow[r] \arrow[d] &
    W_\RRcal[\kappa]
        \arrow[r] \arrow[d] &
    V_{L_0, \kappa, \RRcal}
        \arrow[r] \arrow[d] &
    0
        \\
    0
        \arrow[r] &
    \Wscr^0_\RRcal[\kappa_p]
        \arrow[r] &
    \Wscr_\RRcal[\kappa_p]
        \arrow[r] &
    \Vscr_{L, \kappa_p, \RRcal}
        \arrow[r] &
    0
\end{tikzcd}
\end{center}

For later purposes, it is important to modify the integral structure in $W_K[\kappa]$. More precisely, using the diagram
\begin{equation} \label{eq:Zp into Qp padification of forms}
\begin{tikzcd}
    W_\RRcal[\kappa]
        \arrow[r, "i_H"]
        \arrow[d] &
    \Wscr_\RRcal[\kappa_p]
        \arrow[d] \\
    W_K[\kappa]
        \arrow[r, "i_H"] &
    \Wscr_K[\kappa_p]
\end{tikzcd},
\end{equation}
we define $\tilde{V}_{L, \kappa, \RRcal} := i_L^{-1}(\Vscr_{L, -\kappa, \RRcal})$ as well as $\tilde{W}_\RRcal[\kappa] := i_H^{-1}(\Wscr_\RRcal[-\kappa])$.

In what follows, let $R$ be an $S_0$-algebra as in Section \ref{subsubsec:alg induction} and let $\RRcal$ be a $p$-adic $S_0$-algebra as in Section \ref{subsubsec:top induction}. Furthermore, let $\kappa \in X^+(T_0)$ be a dominant weight and $\kappa_p$ denote the corresponding $p$-adic weight.

\subsection{$P$-ordinary Hecke operators on representations} \label{subsec:Pord Hecke op on reps}
For all $\beta \in \HH_P \subset Z(L(\QQ_p))$ as in Section \ref{subsubsec:certain matrices at p}, we have
\begin{align*}
    T_\beta^{\alg} : W_K[\kappa] &\to W_K[\kappa] \\
    F &\mapsto [g \mapsto F(\beta^{-1} g \beta)]
\end{align*}
and
\begin{align*}
    T_\beta^{\top} : \Wscr_K[\kappa_p] &\to \Wscr_K[\kappa_p] \\
    F &\mapsto [g \mapsto F(\beta g \beta^{-1})]
\end{align*}

\begin{proposition} \label{prop:Hecke stable lattice}
    Let $\beta \in \HH_P$. The operator $T^{\alg}(\beta)$ stabilizes the submodule $\tilde{W}_\RRcal[\kappa]$ of $W_K[\kappa]$. Similarly, the operator $T^{\top}(\beta)$ stabilizes $\Wscr_\RRcal[\kappa]$ in $\Wscr_K[\kappa]$. 
\end{proposition}

\begin{proof}
    It suffices to prove it for $\beta = \beta_{w, D_w(j)} \in \HH_P$, for any $w \in \Sigma_p$, $j = 1, \ldots, r_w$. Consider the Iwahori decompositions
    \[
        H(\ZZ_p) = \prod_{\omega \in \WWcal_H / \WWcal_L} P^{\opp, u}(\ZZ_p) \omega I_P,
    \]
    where $I_P = I^{0, H}_1$ as in \eqref{eq:def of PIwahori in H}, and $\WWcal_H$ (resp. $\WWcal_L$) is the Weyl group of $H$ (resp. $L$). Given $h \in H(\ZZ_p)$ and $F \in \tilde{W}_\RRcal[\kappa]$, we mush show $T_\beta^{\alg}F(h) \in \tilde{V}_{L, \kappa, \RRcal}$. 
    
    Write $h = \omega i$ mod $P^{\opp, u}(\ZZ_p)$. We first have
    \begin{align*}
        (T_\beta^{\alg}F(h))
            &=
        F(\beta^{-1} \omega i \beta) \\
            &=
        F(\beta^{-1} \omega \beta \omega^{-1} \omega \beta^{-1} i \beta) \\
            &=
        \rho_\kappa(\beta^{-1} \omega \beta \omega^{-1}) F(\omega \beta^{-1} i \beta).
    \end{align*}

    In particular, for all $l \in L(\ZZ_p)$, we obtain
    \begin{align*}
        (T_\beta^{\alg}F(h))(l)
            &=
        F(\omega \beta^{-1} i \beta)(\omega \beta^{-1} \omega^{-1} \beta l) \\
            &=
        \kappa(\omega \beta^{-1} \omega^{-1} \beta)F(\omega \beta^{-1} i \beta)(l),
    \end{align*}
    where the second equality holds as $\omega \beta^{-1} \omega^{-1} \beta \in Z(L(\QQ_p))$. Lastly, the above is in $\RRcal$ since $\beta^{-1} i \beta \in H(\ZZ_p)$ and $\kappa$ is dominant.
\end{proof}

For $\beta_P = \beta_{P,p} \in \HH_P$ defined in \eqref{eq:definition of beta P}, let 
\[
    e_P^{\alg} := \varinjlim_n (T_{\beta_P}^{\alg})^{n!}
    \ \ \ \text{and} \ \ \ 
    e_P^{\top} := \varinjlim_n (T_{\beta_P}^{\top})^{n!}.
\]
\begin{proposition} \label{prop:Pord projection to L rep}
    For any $\kappa \in X^+(T)$, we have isomorphisms
    \begin{center}
    \begin{tikzcd}
        e_P^{\alg} W_K[\kappa] 
            \arrow[r, "\simeq"] & 
        V_{L_0, \kappa, K} 
            \\
        e_P^{\alg} W_\RRcal[\kappa] 
            \arrow[r, "\simeq"]
            \arrow[u] & 
        V_{L_0, \kappa, \RRcal} 
            \arrow[u] 
    \end{tikzcd}
    \end{center}
\end{proposition}

\begin{proof}
    On $W_K[\kappa]$, restriction to $P^\opp.P$ is injective. Since $\beta_P^{-n}(-)\beta_P^n$ contracts $P$ into $P^0$, as $n \to \infty$, it follows that $W^0_K[\kappa]$ vanishes under $e_P$.
\end{proof}

\begin{proposition} \label{prop:padic Pord projection to L rep}
    For any $P$-regular $\kappa \in X^+(T)$, we have isomorphisms
    \begin{center}
    \begin{tikzcd}
        e_P^{\top} \Wscr_K[\kappa_p] 
            \arrow[r, "\simeq"] & 
        \Vscr_{L, \kappa_p, K} 
            \\
        e_P^{\top} \Wscr_\RRcal[\kappa_p] 
            \arrow[r, "\simeq"]
            \arrow[u] & 
        \Vscr_{L, \kappa_p, \RRcal} 
            \arrow[u] 
    \end{tikzcd}
    \end{center}
\end{proposition}

\begin{proof}
    As in Proposition \ref{prop:Hecke stable lattice}, consider the Iwahori decomposition
    \[
        H(\ZZ_p) = \prod_{\omega \in \WWcal_H / \WWcal_L} P^{u}(\ZZ_p) \omega I_{P^\opp},
    \]
    but reversing the roles of $P$ and $P^\opp$. Now, fix $F \in \Wscr_\RRcal^0[\kappa]$ and $h = p \omega i \in H(\ZZ_p)$.

    If $\omega \neq 1$, then for all $l \in L(\ZZ_p)$, we have
    \begin{align*}
        T^{\top}_{\beta_P}F(h)(l)
            &=
        F(\beta_P \omega i \beta_P^{-1})(l) \\
            &=
        F(\beta_P \omega \beta_P^{-1} \omega^{-1} \omega \beta_P i \beta_P^{-1})(l) \\
            &=
        \rho_{\kappa_p}(\beta_P \omega \beta_P^{-1} \omega^{-1})F(\omega \beta_P i \beta_P^{-1})(l) \\
            &=
        F(\beta_P i \beta_P^{-1} \omega)(\omega \beta_P \omega^{-1} \beta_P^{-1} l) \\
            &=
        \kappa_p(\omega \beta_P \omega^{-1} \beta_P^{-1})F(\beta_P i \beta_P^{-1} \omega)(l) \\
            &=
        \kappa(\beta_P \omega \beta_P^{-1} \omega^{-1})F(\beta_P i \beta_P^{-1} \omega)(l)
    \end{align*}

    Since $\beta_P i \beta_P^{-1} \in H(\ZZ_P)$ and $\kappa$ is $P$-regular, the above is divisible by $p$. Therefore, $e_PF(iw) = 0$.

    Otherwise, if $\omega = 1$, then $h \in I_{P^\opp}$ mod $P^{u}(\ZZ_p)$. If $h \in P^{\opp}(\ZZ_p)$ mod $P^{u}(\ZZ_p)$, then $e_PF(h) = 0$ since $\beta_P^n(-)\beta_P^{-n}$ contracts $P^\opp$ into $P$, as $n \to \infty$, and $F$ vanishes on $P(\ZZ_p)$. 
    
    Lastly, if $h \notin P^{\opp}(\ZZ_p)$ mod $P^{u}(\ZZ_p)$, then there exists some $N \in \mathbb{N}$ such that $\beta_P^N h \beta_P^{-N}$ is in $\GL_g(\ZZ_p)$ but no longer in $I_{P^\opp}$. Then, we are back to the case $\omega \neq 1$ for $T^{\top}_{\beta_P^N}F$.
\end{proof}

Given $\omega \in \WWcal_H$ and $\beta \in \HH_P$, we also define the operator
\begin{align*}
    T_{\omega, \beta}^{\alg} : W_K[\kappa] &\to W_K[\kappa] \\
    F &\mapsto [g \mapsto F(\beta^{-1} \omega^{-1} g \beta)]
\end{align*}

\begin{lemma} \label{lma:T omega is 0 mod p on Pord forms}
    Let $\kappa \in X^+(T)$ be $P$-regular and $\omega \notin \WWcal_L$, then for all $F \in 
    W_\RRcal[\kappa]$, we have
    \[
        		T_{\omega, \beta_P}^{\alg} \circ e_P^\alg F \in p \tilde{W}_\RRcal[\kappa].
    \]
\end{lemma}

\begin{proof}
	We must show that
	\[
		i_H( T_{\omega, \beta_P}^{\alg} \circ e_P^\alg F ) \in p \Wscr_\RRcal[\kappa],
	\]
	or equivalently, that for all $h \in H(\ZZ_p)$ and $l \in L(\ZZ_p)$,
	\[
		(T_{\omega, \beta_P}^{\alg} \circ e_P^\alg F)(h)(l) \in p \RRcal.
	\]
	
	Since $\beta_P^{-n} (-) \beta_P^n$ contracts $P$ into $P^\opp$, as $n \to \infty$, it suffices to show this for all $h \in P^\opp(\ZZ_p)$ and $l \in L(\ZZ_p)$. We can also replace $F$ by its $P$-ordinary projection and assume $F = e_P^\alg F$.

    	Given $h \in P^\opp(\ZZ_p)$, let $h' = \beta_P^{-1} h \beta_P$. We have
    	\begin{align*}
        		T_{\omega, \beta_P}^{\alg} F(h)
            		&=
        		F(\beta_P^{-1} \omega^{-1} \beta_P h') \\
            		&=
        		F(\beta_P^{-1} \omega^{-1} \beta_P \omega \omega^{-1} h') \\
            		&=
        		\rho_\kappa(\beta_P^{-1} \omega^{-1} \beta_P \omega)F(\omega^{-1} h').
    	\end{align*}
    
    	Then, given $l \in L(\ZZ_p)$, we see that
    	\begin{align*}
        		T_{\omega, \beta_P}^{\alg} F(h)(l)
            		&=
        		F(\omega^{-1} h')(\omega^{-1} \beta_P^{-1} \omega \beta_P l) \\
			&=
        		F(\omega^{-1} h')(l \omega^{-1} \beta_P^{-1} \omega \beta_P) \\
            		&=
        		\kappa(\omega^{-1} \beta_P^{-1} \omega \beta_P) F(\omega^{-1} h')(l).
    	\end{align*}
    
	This yields our result as $\kappa(\omega^{-1} \beta_P^{-1} \omega \beta_P) \in p\RRcal$ since $\kappa$ is $P$-regular and $\omega \notin \WWcal_L$.
\end{proof}


\section{Classical and $p$-adic modular forms with pro-$P$-Iwahoric level at $p$} \label{sec:classical and padic forms of level K P r}

\subsection{Classical modular forms} \label{subsec:classical modular forms}
The following section recalls some of the material of \cite[Sections 2.6 and 6.1]{EHLS} to study unitary modular forms. We adapt the theory to include $P$-Iwahoric levels at $p$. 

\subsubsection{Canonical automorphic vector bundle}\label{subsubsec:canonical bundle}
Let $e : \MM_K^{\tor} \to  \AAcal$ denote the identity section of the universal abelian variety over $S_p$. The Kottwitz determinant condition from Section \ref{subsec:unitary moduli space} implies that $e^* \Omega^1_{\AAcal/\MM_K^{\tor}}$, the $\OO_{\MM_K^{\tor}}$-dual of $\Lie_{\MM_K^{\tor}} \AAcal$, is locally isomorphic to $\Lambda_0^\vee \otimes_{S_p} \OO_{\MM_K^\tor}$ over $\OO \otimes \OO_{\MM_K^\tor}$. 

Define the canonical bundle $\EEcal$ as the scheme
\[
    \isom_{\OO_\KK \otimes \OO_{\MM_K^\tor}}
    ( 
        \OO_{\MM_K^\tor}(1),
        \OO_{\MM_K^\tor}(1)
    )
        \times
    \isom_{\OO_\KK \otimes \OO_{\MM_K^\tor}}
    ( 
        e^* \Omega^1_{\AAcal/\MM_K^{\tor}},
        \Lambda_0^\vee \otimes_{S_p} \OO_{\MM_K^\tor}
    )\,,
\]
over $\MM_K^\tor$.

The natural structure map $\pi : \EEcal \to \MM_K^\tor$ is an $H_0$-torsor and is defined over $S_p$ when the level $K$ is a neat open compact subgroup of $G(\AA_f)$ of the form $G(\ZZ_p)K^p$. Note that the first factor in the definition of $\EEcal$ is included to keep track of the action of the (similitude) $\Gm$-factor of $H_0$ but it only plays a minor role throughout this article.

Lastly, let $\EEcal_r = \EEcal \times_{\MM_K^\tor} \ol{\MM}_{K_r}$, so
\[
    \begin{tikzcd} 
        \EEcal_r 
            \arrow[r, "H_0"] \arrow[d] &
        \ol{\MM}_{K_r}
            \arrow[d] \\
        \EEcal
            \arrow[r, "H_0"] &
        \MM_K^\tor
    \end{tikzcd}
\]
is a Cartesian diagram. Denote the structure map $\EEcal_r \to \ol{\MM}_{K_r}$ by $\pi_r$.

\subsubsection{Scalar-valued modular forms of weight $\kappa$} \label{subsubsec:mod forms of weight kappa}
Consider the involution $X^+(T_0) \to X^+(T_0)$ defined as
\begin{align} \label{eq:involution on dominant weights}
	\kappa := (\kappa_0, (\kappa_{\sigma, 1}, \ldots, \kappa_{\sigma, b_\sigma})_{\sigma \in \Sigma_\KK})
       		 \mapsto
    	\kappa' := (\kappa_0, (-\kappa_{\sigma, b_\sigma}, \ldots,-\kappa_{\sigma, 1})_{\sigma \in \Sigma_\KK})
\end{align}
via the isomorphism \eqref{eq:prod H0 over S0}.

Let $R$ be an algebra over $S_0 = \OO_{\KK', (\p')}$ and let $\kappa$ be a dominant weight of $T_0$ over $R$ as in Section \ref{subsubsec:alg weights}. Consider its image $\kappa'$ under the involution above and extend the latter to an algebraic character of $B_{0}$ trivially.

To study modular forms, we consider the vector bundle
\[
    \w_r^\kappa := s_{K}^* (\pi_r)_* (\OO_{\EEcal_r}[\kappa']) \ ,
\]
above $\ol X_{K_r}$ defined over $S_0$, where $\OO_{\EEcal_r}[\kappa']$ denotes the $\kappa'$-isotypic part of $\OO_{\EEcal_r}$

\begin{definition}
The $R$-module $M_\kappa(K_r; R)$ of modular forms of weight $\kappa$ and level $K_r = I_rK^p$ is defined as
\[
	M_\kappa(K_r; R) 
        		:= 
    	H^0(X_{K_r /R}, \w_r^\kappa)
    		=
	\varinjlim_{\Omega} 
        		H^0(X_{K_r, \Omega}^\tor, \w_r^\kappa),
\]
where the limit is over all polyhedral cone decompositions, as in Section \ref{subsubsec:toroidal compactification}.
\end{definition}

\begin{remark} \label{rmk:Koecher principle}
    If the reflex field $F$ is different from $\QQ$ or the derived group $G^{\mathrm{der}}$ of $G$ (over $\QQ$) has no irreducible factor isomorphic to $\SU(1,1)$, then we can invoke the Koecher principle, namely 
    \[
        H^0(X_{K, \Omega}^{\tor}, \w^\kappa)
            =
        H^0(X_K, \w^\kappa)\,,    
    \]
    see \cite{Lan16}. Therefore, in that case, we can ignore the toroidal compactification and omit the limit over $\Omega$ in the definitions above.
    
    Otherwise, the toroidal compactifications are canonical; they are simply the minimal compactification. We ignore the details needed to treat this case and implicitly view the tower $X_K^{\tor}$ as a single scheme, see Remark \ref{rmk:towers as schemes} (or \cite[Section 2.6.5]{EHLS} for more details and a similar treatment).
\end{remark}

Via the moduli interpretation of $\MM_{K_r}$, we view a modular form $f \in M_\kappa(K_r; R)$ as a rule on the set of tuples $(\ul{A}, \phi, \varepsilon) \in \EEcal_r(S)$, for any $R$-algebra $S$, such that $f(\ul{A}, \phi, \varepsilon) \in S$, the rule is functorial in $S$, and
\[
    f(\ul{A}, \phi, \varepsilon \circ b_0)
        =
    (\kappa')^ {-1}(b_0^{-1})
    f(\ul{A}, \phi, \varepsilon)
        =
    \kappa'(b_0)
    f(\ul{A}, \phi, \varepsilon),
\]
for all $b_0 \in B_0(S)$.

One defines cusp forms similarly. Namely, for each polyhedral cone decomposition $\Omega$, let $D_\Omega$ be the Cartier divisor $X_{K_r, \Omega}^\tor - X_{K_r}$ equipped with its structure of a reduced closed subscheme. Implicitly, we restrict our attention to choices of $\Omega$ for which this complement $D_\Omega$ is a divisor with normal crossing. Let $\w_r^\kappa(-D_\Omega)$ be the twist of $\w_r^\kappa$ by the ideal sheaf of the boundaries corresponding to $D_\Omega$.

Then, we define the $R$-submodule $S_\kappa(K_r,  R) \subset M_\kappa(K_r, R)$ of cuspidal modular forms of level $K_r$ and weight $\kappa$ as
\[
    	S_\kappa(K_r; R) 
        		:= 
    	H_!^0(X_{K_r /R}, \w_r^\kappa)
    		=
	\varinjlim_{\Omega} 
        		H^0_!(X_{K_r,\Omega}^\tor, \w_r^\kappa),
    \,,
\]
where the limit is again over all polyhedral cone decompositions. Here, $H_!^0$ denotes cuspidal cohomology, namely
\[
    H_!^0(X_{K_r,\Omega}^{\tor}, \w_r^\kappa)
        :=
    \mathrm{Im}
    \left(
        H^i(X_{K_r,\Omega}^{\tor}, \w_r^\kappa(-D_\Omega)) \to H^i(X_{K_r,\Omega}^{\tor}, \w_r^\kappa)
    \right).
\]

\subsubsection{Example: Hasse invariant} \label{subsubsec:hasse inv}
Our assumptions on $p$ imply that the closure of $\incl(S_p)$ in $\bar{\ZZ}_p$ is $\ZZ_p$, see Remark \ref{rmk:p splits in reflex field}. Therefore, we can view $\ZZ_p$ as an $S_p$-algebra and, in what follows, we view $\MM_K^{\tor}$ as a scheme over $\ZZ_p$. 

An important example of a modular form over $\FF_p$ is the Hasse invariant $H \in M_{\ul{p-1}}(K_r, \FF_p)$, given any (neat) level $K = G(\ZZ_p)K^p$. It corresponds locally on an abelian variety $e : A \to S$, over some $\FF_p$-scheme $S$, to the action of the pullback along the Verschiebung isogeny on $\det(e^* \Omega^1_{A/S})^{\otimes (p-1)}$ (see \cite[Section 6.2]{Hid02}). 

Most importantly, $H(A,\omega_{A})$ vanishes (for any trivialization $\omega_{A}$ of $e^* \Omega^1_{A/S}$) if and only if $A$ is not an ordinary abelian variety. Moreover, if $\hhfrak \subset A[p^\infty]$ is an étale subgroup, then $H(A,\omega) = H(A/\hhfrak,\omega')$ for trivializations $\omega$ and $\omega'$ compatible with the isogeny $A \to A/\hhfrak$.


The line bundle $\omega^{\ul 1} = \det \omega$ is ample on the minimal compactification $X_K^*$ of $X_K$. Therefore, for some sufficiently large integer $N \gg 0$, the line bundle $\omega^{\ul{N(p-1)}}$ is very ample and, using the Koecher principle, one can lift $H^C$ to a modular form $E \in M_{\ul{N(p-1)}}(K, \ZZ_p)$. One can also refer to see \cite[Section 6.3.1]{Lan18} for a definition of $H$ on the toroidal compactification.

Let $\Sord_K = X_K^\tor[\frac{1}{E}]$ denote the locus on which $E$ is invertible in $X_K^\tor$. Let $\Sord_K^{\nc}$ and $\Sord_K^*$ denote the restriction of $\Sord_K$ in $X_K$ and $X_K^*$ respectively. Clearly, $\Sord_K$ depends on the choice of $E$. However, for any $m \geq 1$, its reduction $\Sord_{K,m}$ modulo $p^m$ in $X_K^\tor$ over $\ZZ/p^m\ZZ$ is canonical. From \cite[Section 1.6]{Wed99}, we know that Hypothesis \ref{hyp:ordinary hypothesis} implies that $\Sord_m$ is non-empty and that $\Sord_1$ is dense in the special fiber $X_{K, \FF_p}^\tor$ of $X_K^\tor$. Let $\Sord_{K,\infty}$ denote the formal completion of $\Sord$ along $\Sord_1$.

We define $\Sord_K^{\nc}$, $\Sord^{\nc}_{K,m}$, $\Sord_{K,\infty}^{\nc}$, $\Sord_K^*$, $\Sord_{K,m}^*$ and $\Sord_{K,\infty}^*$ similarly. It follows from the argument at the end of \cite[Section 3.2]{Hid02} (see the beginning of \cite[Section 7]{Hid02} as well) that $\Sord_K^*$ and $\Sord_{K,m}^*$ are affine. 

By abuse of notation, for any dominant weight $\kappa$ of $T_0$, we denote the pullback of $\omega^\kappa$ to $\Sord_{K,m}$ by $\omega^\kappa$ again. By definition, we know $H^0(\Sord_{K,m}, \omega^\kappa) = H^0(\Sord_K, \omega^\kappa \otimes_\ZZ \ZZ/p^m\ZZ)$ and
\begin{equation} \label{eq:Hasse mult on cohomology}
	H^0(\Sord_{K,1}, \omega^\kappa)
		=
	\varinjlim \limits_{k}
	\frac{
		M_{\kappa + \ul{k(p-1)}}(K, \FF_p)
	}{
		H^k
	},
\end{equation}
and the same holds true for cusp forms. See \cite[Section 8.1.4]{Hid04} for more details.

For any $r \geq 0$, we can restrict the level $K = G(\ZZ_p)$ of $H$ to $K_r = I_r K^p$ and define the ordinary locus $\Sord_{K_r}$ of $\ol X_{K_r}$ by proceeding as above. All the spaces mentioned above also exist at level $K_r$.

\subsubsection{Modular forms with $P$-nebentypus} \label{subsubsec:P nebentypus forms}
Let $\tau$ be a $P$-nebentypus of level $r$, as in Section \ref{subsubsec:para subgp of G over Zp}. Le $\MMcal_\tau$ be the module over some finite $S_p$-algebra $S_p[\tau] \subset \bQQ$ on which $\tau$ acts.

Define $\EEcal_{r, \tau}$ as the $S_p[\tau]$-scheme over $\EEcal_r$ whose $R$-points are given by
\begin{equation} \label{eq:twist canonical sheaf by tau}
    \EEcal_{r, \tau}(R) 
        = 
    \EEcal_r(R) \times^{\tau} \MMcal_{\tau, R}
        := 
    (
        \EEcal_r(R) \times \MMcal_{\tau, R}
    )/{\sim^\tau}
\end{equation}
for any $S_p[\tau]$-algebra $R$, where the equivalence relation $\sim^\tau$ is
\[
    ( (\varepsilon, \phi), m) 
        \sim^\tau
    ( (\varepsilon, \phi \circ l), \tau(l)m) \ ,
\]
for all $(\varepsilon, \phi) \in \EEcal_r$, $m \in \MMcal_{\tau, R}$ and $l \in L(\ZZ_p)$. We denote the structure map $\EEcal_{r, \tau} \to \ol{\MM}_{K_r}$ by $\pi_{r, \tau}$.

Let $S_0[\tau] \subset \bQQ$ be the compositum of $S_p[\tau]$ and $S_0 = \OO_{\KK', (\p')}$. Given a dominant weight $\kappa$ of $T_{H_0}$ over an $S_0[\tau]$-algebra $R$, we define
\[
    \w^\kappa_{r, \tau} = 
        s_{K}^* (\pi_{r, \tau})_*
        (
            \OO_{\EEcal_{r, \tau}}[\kappa]
        )
\]
as a sheaf on $\ol X_{K_r}$ over $R$.

\begin{definition} \label{def:M kappa(Kr, tau, R)}
    We define the space of modular forms on $G$ over $R$, level $K_r$, weight $\kappa$ and $P$-nebentypus $\tau$ as
    \[
        M_\kappa(K_r, \tau; R) 
            := 
        H^0(
            \ol{\Sh}_{K_r}, 
            \w^\kappa_{r, \tau}
        )
    \]
    and its subspace of cusp forms as
    \[
        S_\kappa(K_r, \tau; R) 
            := 
        H^0_!(
            \ol{\Sh}_{K_r},
            \w^\kappa_{r, \tau}
        )\,,
    \]
    where $H^0_!$ again denotes cuspidal cohomology as in Section \ref{subsubsec:mod forms of weight kappa}.
\end{definition}

\begin{remark} \label{rmk:B-nebentypus is nebentypus}
    Classically, the nebentypus of a modular form is a finite-order character of the maximal torus $T_H(\ZZ_p)$ of $H$. In our terminology, see Remark \ref{rmk:trivial partition}, this is equivalent to a $B$-nebentypus.
\end{remark}

A modular form $f \in M_{\kappa}(K_r, \tau; R)$ can be interpreted as a functorial rule that assigns to a tuple $(\ul{A}, \phi, \varepsilon) \in \EEcal_r(S)$, over an $R$-algebra $S$, an element 
\[
    f(\ul{A}, \phi, \epsilon) 
        \in 
    \hom_{S}(
        \MMcal_{\tau, S},
        S
    )
        =
    \MMcal_{\tau, S}^\vee
\]
    such that
\[
    f(\ul{A}, \phi \circ l, \epsilon \circ b_0)
        = 
    \kappa'(b_0)
    \tau^\vee(l^{-1})
        f(\ul{A}, \phi, \epsilon)
\]
for all $b_0 \in B_0(S)$ and $l \in L(\ZZ_p)$.

\subsubsection{Vector-valued modular forms of weight $\rho_\kappa$} \label{subsubsec:vec valued forms}
In Section \ref{sec:classicality}, we prove results related to the classicality of $P$-ordinary $p$-adic modular forms (defined later) under standard hypothesis. To do so, it is more natural to view both classical and $p$-adic modular forms as vector-valued instead of scalar-valued. Therefore, in what follows, we introduce an equivalent definition for the spaces $M_\kappa(K_r, R)$ and $S_\kappa(K_r, R)$ using Section \ref{subsubsec:alg induction}.

\begin{remark}
	Obviously, a modular form with a $P$-nebentypus $\tau$ as in Section \ref{subsubsec:P nebentypus forms} are vector-valued if $\tau$ has  dimension greater than 1. However, here, our distinction between \emph{scalar} and \emph{vector} valued forms refers to the underlying perspective imposed on the weight.
\end{remark}

Fix a level subgroup $K_r = I_rK^p$ and a dominant weight $\kappa$ of $T_0$. Using the same notation as in of Section \ref{subsubsec:alg induction}, consider

\[
    \EEcal_r^{\rho_{L_0,\kappa}} := (\EEcal_r \times V_{L_0, \kappa'}) / \sim^{\rho_{L_0, \kappa'}},
\]
over $\ol \MM_{K_r}$, where the above is the sheaf whose $S$-points are given by
\[
    (\EEcal_r(S) \times V_{L_0, \kappa', S} ) / \sim^{\rho_{L_0, \kappa', S}}
        \ \ \ \text{and} \ \ \
    (\epsilon, f) \sim^{\rho_{L_0, \kappa', S}} (\epsilon \circ l_0, \rho_{L_0, \kappa', S}(l_0^{-1})(f))
\]
for any $R$-algebra $S$ and $l_0 \in L_0(S)$. Here, $\kappa'$ is related to $\kappa$ as in Equation \eqref{eq:involution on dominant weights}.

Then, define the vector bundle 
\[
	\w_r^{\rho_{L_0, \kappa}} := s_{K_r}^* (\pi_r)_* \OO_{\EEcal_r^{\rho_{L_0,\kappa}}}
\]
over $\ol X_{K_r}$.

We define the $R$-module of vector-valued modular forms of level $K_r$ and weight $\rho_{L_0, \kappa}$ as
\begin{equation} \label{eq:def vector-valued forms}
	M(K_r, \rho_{L_0, \kappa}; R) 
    		:= 
	H^0(X_{K_r /R}, \w_r^{\rho_{L_0, \kappa}}) 
\end{equation}
and define its submodule $S(K_r, \rho_{L_0, \kappa}; R)$ of cusp forms similarly.

Via the moduli interpretation of $\MM_{K_r}$, a modular form $F \in M(K_r, \rho_{L_0, \kappa}; R)$ is a rule on the set of triples $(\ul{A}, \phi, \varepsilon) \in \EEcal_r(S)$, for any $R$-algebra $S$, such that $F(\ul{A}, \phi, \varepsilon) \in V_{L_0, \kappa', S}$, functorial in $S$, and
\[
    F(\ul{A}, \phi, \varepsilon \circ p_0)
        =
    \rho_{\kappa'}(p_0^{-1})
    F(\ul{A}, \phi, \varepsilon)\,,
\]
for all $p_0 \in P_0(S)$.

As one expects, Frobenius reciprocity induces an isomorphism
\begin{equation} \label{eq:iso scalar to vector-valued}
    M(K_r, \rho_{L_0, \kappa}; R)  \simeq  M_\kappa(K_r; R).
\end{equation}

Namely this space of vector-valued forms is isomorphic to the one of scalar-valued forms introduced in Section \ref{subsubsec:mod forms of weight kappa}. The correspondence is given by 
\[
	F \mapsto f :=[(\ul{A}, \phi, \varepsilon) \mapsto F(\ul{A}, \phi, \varepsilon)(1)]
\]
and 
\[
	f \mapsto F :=[(\ul{A}, \phi, \varepsilon) \mapsto [l_0 \mapsto f(\ul{A}, \phi, \varepsilon \circ l_0)]],
\]
and naturally, the above sends cuspidal forms to cuspidal forms. 

Similarly, let $\tau$ denote a $P$-nebentypus of level $r$ acting on $\MMcal_\tau$, as in Section \ref{subsubsec:P nebentypus forms}. As in Equation \eqref{eq:twist canonical sheaf by tau}, we can define $\EEcal_{r, \tau}^{\rho_{L_0, \kappa}}$ by twisting $\EEcal_r^{\rho_{L_0, \kappa}}$ with $\tau$, as well as the vector bundle $\omega_{r, \tau}^{\rho_{L_0, \kappa}}$ over $\ol X_{K_r}$.

Then, we define the space of modular forms of level $K_r$, weight $\rho_{L_0, \kappa}$, and $P$-nebentypus $\tau$ over $R$ as
\[
	M(K, \rho_{L_0, \kappa}, \tau; R) = H^0(X_{K_r}, \omega_{r, \tau}^{\rho_{L_0, \kappa}})
\]
and its cuspidal subspace as
\[
	S(K, \rho_{L_0, \kappa}, \tau; R) = H^0_!(X_{K_r}, \omega_{r, \tau}^{\rho_{L_0, \kappa}}).
\]

As above, there are natural isomorphisms $M(K, \rho_{L_0, \kappa}, \tau; R) \simeq M_\kappa(K, \tau; R)$ and
$S(K, \rho_{L_0, \kappa}, \tau; R) \simeq S_\kappa(K, \tau; R)$ via Frobenius reciprocity.

\subsection{$p$-adic modular forms} \label{subsec:padic mod forms}
In what follows, the level $K = G(\ZZ_p)K^p$ remains fixed, so we omit it from our notation. In particular, let $X^\tor$ (resp. $X^*$) denote the toroidal (resp. minimal) compactification of the Shimura variety $X = X_K$ of level $K$. Let $\pi : X^\tor \to X^*$ be the projection onto the minimal compacitfication. Similarly, $\Sord$ (resp. $\Sord^*$, $\Sord^{\nc}$) denotes the ordinary locus of $X^\tor$ (resp. $X^*$, $X$).

\subsubsection{Igusa Tower} \label{subsubsec:Igusa tower}
Let $\AAcal$ be the universal semiabelian scheme (with extra structure) over $X^\tor$. Let $\WW$ denote the Witt ring of $\bar \FF_p$ in $\bar \ZZ_p$ (namely, the maximal unramified extension of $\ZZ_p$). Fix a point $x \in \Sord^{\nc}_\infty(\WW)$ and let $\AAcal_x$ denote the fiber of $\AAcal$ above $x$.

It is well-known that the $p$-adic Tate module $T_p\AAcal_x$ of the $p$-divisible group $\AAcal_x[p^\infty]$ can be identified with the $\ZZ_p$-lattice $\VV_p = \VV \otimes \ZZ_p$ from Section \ref{subsubsec:comp to gen linear groups} in a way that is compatible to both the $\OO$-action and the Weil pairing. We fix such an identification and obtain similar identities $\AAcal_x[p^n] \cong \VV_p/p^n \VV_p$ for all $n \geq 1$.

It follows from the determinant condition of Section \ref{subsubsec:unitary moduli problem} that the connected component component $\AAcal_x[p^n]^\circ$ of the identity in $\AAcal_x[p^n]$ is then identified with $\VV^+ \otimes \mu_{p^n}$. 

Furthermore, the decomposition $\AAcal_x[p^n] = \prod_{w \in \Sigma_p} \AAcal[\p_w^n] \times \AAcal_x[\ol \p_w^n]$ obtained from the factorization $\OO \otimes {\ZZ_p} = \prod_{w \in \Sigma_p} \OO_w \times \OO_w$ is compatible with the above. Namely, we have an $(\OO \otimes \ZZ_p)$-equivariant identification
\begin{equation} \label{eq:facto tate module}
	\AAcal_x[p^n]
		= 
	\prod_{w \in \Sigma_p} \AAcal_x[\p_w^n] \times \AAcal_x[\ol \p_w^n]
		\simeq
	\prod_{w \in \Sigma_p} \VV_w/\p_w \times \VV_{\bar w}/\p_{\bar w}
		=
	\VV_p/p^n\VV_p.
\end{equation}
Similarly, the above induces a decomposition
\begin{equation} \label{eq:facto connected tate module}
	\AAcal_x[p^n]^\circ 
		= 
	\prod_{w \in \Sigma_p} \AAcal_x[\p_w^n]^\circ \times \AAcal_x[\ol \p_w^n]^\circ
		\simeq
	\prod_{w \in \Sigma_p} (\VV_w^+ \otimes \mu_{p^n}) \times (\VV_{\bar w}^+  \otimes \mu_{p^n})
		=
	\VV^+ \otimes \mu_{p^n}
\end{equation}
compatible with the action of $\OO \otimes \ZZ_p$.

More generally, forgetting the point $x$, we let $\Ig_{m,n}$ denote the finite étale cover of $\Sord_m$ such that for any $\Sord_m$-scheme $S$ 
\begin{equation} \label{eq:def level n Igusa cover}
    	\Ig_{m,n}(S) 
        		= 
    	\isom_S(
        		\VV^+ \otimes \mu_{p^n}, 
        		\AAcal_{/S}[p^n]^\circ
    	)
\end{equation}
where $n \geq 0$ and the isomorphisms are of finite flat group schemes over $S$ endowed with $\OO \otimes \ZZ_p$-actions. 

The cover $\Ig_{m,n}$ of $\Sord_m$ is Galois and its Galois group is canonically isomorphic to $H(\ZZ/p^n\ZZ)$. In this article, we are particularly interested in the sections of sheaves over $\Ig_{m,n}$ that are fixed under the action of $P^u(\ZZ/p^n\ZZ)$ or have a prescribed behavior under the action of $P(\ZZ/p^n\ZZ)$. We typically write $\Ig_{m,n}/P^u$ and $\Ig_{m,n}/P$ for $\Ig_{m,n}/P^u(\ZZ/p^n\ZZ)$ and $\Ig_{m,n}/P(\ZZ/p^n\ZZ)$ respectively. 

One readily sees that $\Ig_{m,n}/P^u$ embeds as a closed subscheme of the ordinary locus $\Sord_{m,n}$ of $(\ol X_{K_n})_{/\ZZ/p^m\ZZ}$. In particular, it projects onto a closed subscheme of $\Sord_{m,r}$, for all $1 \leq r \leq n$.

We refer to $\Ig_{m, \infty} = \varprojlim_n \Ig_{m,n}$ as the \emph{Igusa tower over $\Sord_m$}. The \emph{Igusa tower} $\Ig_{\infty, \infty} = \varinjlim_m \Ig_{m, \infty}$ is a pro-étale cover of $\Sord_\infty$ with Galois group $H(\ZZ_p)$.


\subsubsection{Vector-valued $p$-adic modular forms} \label{subsubsec:vec valued padic mod forms}
Fix a $p$-adic ring $\RRcal$, i.e. $\RRcal = \varprojlim_m \RRcal_m$ where $\RRcal_m = \RRcal/ p^m \RRcal$. Assume that $\RRcal$ contains the ring $\OO'$ introduced in Section \ref{subsubsec:padic weights}.

For each $n \geq m \geq 0$, let $D_{m,r}$ be the preimage of $D_m = \Sord_m - \Sord_m^{\nc}$ (with its reduced closed subscheme structure) in $\Ig_{m,r}$.

Lastly, let $\Vscr$ be any $\RRcal$-module and denote the corresponding trivial vector bundle over $\ul{\Vscr}$ denote the trivial vector bundle over $\Ig_{m,n}/P^u$ associated to $\Vscr$ and define
\[
    V_{m,n}(\Vscr; \RRcal) 
        := 
    H^0(\Ig_{m,n}/P^u, \ul{\Vscr})
        = 
    H^0(\Ig_{m,n_{/\RRcal}}, \ul{\Vscr})^{P^u(\ZZ/p^n\ZZ)}
\]
and
\[
    V^{\cusp}_{m,n}(\Vscr, \RRcal) 
        := 
    H^0(\Ig_{m,n}/P^u, \ul{\Vscr}(-D_{m,r}))
        = 
    H^0(\Ig_{m,n_{/\RRcal}}, \ul{\Vscr}(-D_{m,r}))^{P^u(\ZZ/p^n\ZZ)},
\]
where $\ul{\Vscr}(-D_{m,r})$ is the twist by the boundary ideal sheaf, as in Section \ref{subsubsec:mod forms of weight kappa}. Clearly, there is a natural action of $L(\ZZ_p/p^n\ZZ_p)$ on each of these $\RRcal$-modules. 

We define the space of $\Vscr$-valued $p$-adic modular forms (for $G$) of level $K^p$ over $\RRcal$ as
\begin{equation} \label{eq:def of scalar valued padic mod forms}
    	V(\Vscr; \RRcal)
		=
	H^0(
		\Ig_{\infty, \infty}/P^u, \Vscr
	)
        		:=
    	\varprojlim_m
    	\varinjlim_n
        		V_{m,n}(\Vscr, \RRcal)
\end{equation}
and its submodule of $p$-adic cuspidal forms as
\begin{equation} \label{eq:def of scalar valued padic cusp forms}
    V^\cusp(\Vscr; \RRcal)
        =
    \varprojlim_m
    \varinjlim_n
        V^\cusp_{m,n}(\Vscr, \RRcal),
\end{equation}
endowed with a canonical action by $L(\ZZ_p) = P(\ZZ_p)/P^u(\ZZ_p)$.

\begin{remark}
	The cases of interest for this article is when $\Vscr$ is $\RRcal$, the space $\Vscr_{L, \kappa'_p, \RRcal}$ from Section \ref{subsubsec:top induction} or $\Vscr_{L, \kappa'_p, \RRcal} \otimes \MMcal_{\tau, \RRcal}^\vee$ for some $P$-nebentypus $\tau$.
\end{remark}

\begin{remark}
    If $\Vscr = \RRcal$, then $\ul{\Vscr} = \OO_{\Ig_{m,r}}$. In this case, we suppress $\Vscr$ from our notation. write $V_{m,n}(\RRcal)$,  $V^{\cusp}_{m,n}(\RRcal)$, $V(\RRcal)$ and $V^{\cusp}(\RRcal)$ and obtain spaces of $p$-adic modular forms similar to Hida's \cite{Hid04}. The main difference is that we take the bigger space of global sections that are invariant under the action of $P^u(\ZZ_p)$ instead of invariant under the upper triangular Borel $B^u(\ZZ_p)$.
\end{remark}

Given a $p$-adic weight $\kappa_p$, we define (scalar-valued) $p$-adic modular forms of weight $\kappa_p$ as
\[
    	V(\kappa_p; \RRcal) 
        		=
    	\varprojlim_m
    	\varinjlim_n
        		V_{m,n}(\kappa_p; \RRcal)
		:= 
    	\varprojlim_m
    	\varinjlim_n
		V_{m,n}(\RRcal)[\kappa'_p]
\]
and (vector-valued) $p$-adic modular forms of weight $\rho_{L, \kappa_p}$ as
\begin{align*}
    	V(\rho_{L,\kappa_p}; \RRcal) 
        		=
    	\varprojlim_m
    	\varinjlim_n
        		V_{m,n}(\rho_{L,\kappa_p}; \RRcal)
		&:= 
    	\varprojlim_m
    	\varinjlim_n
		\hom_L(
			\rho_{L, \kappa_p}, 
			V_{m,n}(\RRcal)
		) \\
		&\simeq
    	\varprojlim_m
    	\varinjlim_n
		V_{m,n}(\RRcal) \otimes_L \rho_{L, \kappa'_p} 
\end{align*}

As in Section \ref{subsubsec:vec valued forms}, there is a natural isomorphism $V_{m,n}(\kappa_p; \RRcal) \simeq V_{m,n}(\rho_{L, \kappa_p}; \RRcal)$ by Frobenius reciprocity.

Lastly, given a $P$-nebentypus $\tau$ of level $r \leq n$, we set
\begin{align*}
    	V(\rho_{L,\kappa_p}, \tau; \RRcal)
        		&=
    	\varprojlim_m
    	\varinjlim_n
        		V_{m,n}(\rho_{L,\kappa_p}, \tau; \RRcal) \\
		&:= 
    	\varprojlim_m
    	\varinjlim_n
		\hom_L(
			\rho_{L, \kappa_p} \otimes \tau, 
			V_{m,n}(\RRcal)
		)\\
		&\simeq
    	\varprojlim_m
    	\varinjlim_n
		V_{m,n}(\RRcal) \otimes_L (\rho_{L, \kappa'_p} \otimes \tau^\vee)
\end{align*}

One defines their respectival cuspidal subspaces $V^{\cusp}(\kappa_p; \RRcal)$, $V^{\cusp}(\rho_{L,\kappa_p}; \RRcal)$ and $V^{\cusp}(\rho_{L,\kappa_p}, \tau; \RRcal)$ in the obvious manner.

\subsubsection{Classical to $p$-adic modular forms} \label{subsubsec:classical to padic forms}
It is well-known that the pullback of $\omega_r^\kappa$ over the ordinary locus is trivial. We recall the argument below and adapt it to $\omega_{r, \tau}^{\rho_{L_0, \kappa}}$.

For all $n \geq 1$, write $\mu_{p^n} = \spec(\ZZ[x, x^{-1}])/(x^{p^n} - 1)$ and identify $\Lie_{\ZZ_p}(\mu_{p^n})$ with a free $\ZZ$-module of rank 1 generated by $x \frac{d}{dx}$. Given any $m \geq 1$ and any $\ZZ/p^m\ZZ$-scheme $S_m$, this allows us to view $\Lie_{S_m}(\mu_{p^n})$ as the structure sheaf $\OO_{S_m}$ of $S_m$ (compatibly as $n$ varies).

Fix a test object $(\ul{A}_m, \phi_{m,n}) \in \Ig_{m,n}(S)$ over a $p$-adic $\RRcal$-algebra $S$. Using the discussion above, it also induces an isomorphism
\[
    \Lie(\phi_{m,n}) 
        : 
    \VV^+ \otimes \OO_S 
        = 
    \VV^+ \otimes \Lie_S(\mu_{p^n})
        \xrightarrow{\sim}
    \Lie_S(A_m[p^n]^\circ)
        =
    \Lie_S A_m.
\]

Therefore, using the identification $\Lambda_0 \otimes \ZZ_p = \VV^+$ from Section \ref{subsec:structure of G over C}, we obtain a map $\Theta_{m,n} : \Ig_{m,n} \to \EEcal$ via
\[
	\Theta_{m,n}(\ul A_m, \phi_{m,n}) = (\ul A_m, (\id, (\Lie \phi_{m,n})^\vee)
\]

Similarly, given $1 \leq r \leq n$, restriction to $p^r$-torsion determines an isomorphism
\[
    \phi_{m,r} 
        : 
    \VV^+ \otimes \mu_{p^r} 
        \xrightarrow{\sim}
    A_m[p^r]^\circ,
\] 
which in turn yields a map from $\Ig_{m,n}$ to the ordinary locus $\Sord_{m,r}$ of $(\ol X_{K_r})_{\ZZ/p^m\ZZ}$ via $(\ul A_m, \phi_{m,n}) \mapsto (\ul A_m, \phi_{m,r}$ mod $P^u(\ZZ_p))$. The latter obviously factors through $\Ig_{m,r}/P^u$.

In other words, the above can be summarized with the commutative diagram
\begin{equation} \label{eq:diag Theta m r}
    	\begin{tikzcd}
        		\Ig_{m, n} 
			\arrow[r, "\Theta_{m,n,r}"] 
        			\arrow[d] & 
		\EEcal_r|_{\Sord_{m,r}} 
			\arrow[r]
			\arrow[d, "\pi_r"] & 
		\EEcal|_{\Sord_m} 
			\arrow[d, "\pi_r"] 
			\\
        		\Ig_{m, n}/P^u 
			\arrow[r] & 
       		\Sord_{m,r} 
        			\arrow[r] & 
		\Sord_m 
    \end{tikzcd}
\end{equation}
where $\Theta_{m,n,r}$ is the pullback of the maps $\Theta_{m,n}$ and $\Ig_{m,n} \to \Sord_{m,r}$.

\begin{remark}
	As the map $\Sord_{m,r} \to \Sord_m$ is surjective, the restriction of $\EEcal_r \to \ol X_{K_r}$ over $\Sord_{m,r}$ is the same as the restriction of $\EEcal_r  \to \ol X_{K_r} \to \ol X_{G(\ZZ_p)K^p}$ over $\Sord_{m}$. So by abuse of notation, we write $\EEcal_r|_{\Sord_m}$ instead of $\EEcal_r|_{\Sord_{m,r}}$ in what follows.
\end{remark}

Upon taking the limits as $n \to \infty$ and $m \to \infty$, we similarly have the commutative diagrams
\begin{center}
\begin{tikzcd}
    \Ig_{m, \infty} \arrow[r, "\Theta_{m,r}"] \arrow[d] & 
    \EEcal_r|_{\Sord_m} \arrow[ld] & &
    \Ig_{\infty, \infty} \arrow[r, "\Theta_r"] \arrow[d] & 
    \EEcal_r|_{\Sord_\infty} \arrow[ld]
        \\
    \Sord_m & 
        & &
    \Sord_\infty & 
\end{tikzcd}
\end{center}

The diagram \eqref{eq:diag Theta m r} shows that the pullback of $\EEcal_r|_{\Sord_m}$ to $\Ig_{m,n}$ is trivial and, therefore, so is the pullback $\omega^\kappa$.

Concretely, for $r = 0$, given $f \in H^0({\Sord_m}_{/\RRcal}, \omega^\kappa)$, we have
\[
    \Theta_{m,n}^*(f)(\ul{A}_m, \phi_{m,n})
        =
    f(\ul{A}_m, (\id, \Lie(\phi_{m,n})^\vee)) \in \RRcal.
\]

One readily sees that
\begin{align*}
    \Theta_{m,n}^*(f)(\ul{A}_m, b\phi_{m,n})
        &=
    f(\ul{A}_m, (\id, \Lie(\phi_{m,n})^\vee \circ \tp{b}^{-1})) \\
        &=
    \kappa_p'(b) f(\ul{A}_m, \phi_{m,n}, (\id, \Lie(\phi_{m,n})^\vee)),
\end{align*}
for all $b \in B(\ZZ_p)$. In other words, we have a map
\[
	\Theta_{m,n}^* : H^0(\Sord_m, \omega^\kappa) \to V_{m,n}(\kappa_p, \RRcal)
\]
which obviously respects cuspidal subspaces. Taking limits over $m$ and $n$, we similarly obtain maps
\[
    	\Theta_{m, P}^* : H^0({\Sord_m}_{/\RRcal}, \omega^\kappa) \to V_{m, \infty}(\kappa_p;\RRcal)
    		\;\;\;\text{and}\;\;\;
	 \Theta_{P}^* : H^0({\Sord_\infty}_{/\RRcal}, \omega^\kappa) \to V(\kappa_p;\RRcal)
\]

By Frobenius reciprocity, we similarly have
\[
	\Theta_{m,n}^* : H^0(\Sord_m, \omega^{\rho_{L_0, \kappa}}) \to V_{m,n}(\rho_{L, \kappa_p}, \RRcal)
\]
and analogues of $\Theta_{m,P}^*$ and $\Theta_{P}^*$. This can also be argued as above, using the diagram \eqref{eq:diag Theta m r}, to deduce that a twist of $\EEcal$ by $\rho_{L_0, \kappa'}$ over $\Ig_{m,n}$ becomes isomorphic to $\rho_{L, \kappa'_p}$.

Similarly, at level $K_r$, for $F \in H^0(\Sord_{m,r}, \omega^{\rho_{L_0,\kappa}}_{r, \tau})$, we have
\[
    	\Theta_{m, n, r}^*(F)(\ul{A}_m, \phi_{m,n})
        		=
    	F(\ul{A}_m, \phi_{m,n}, (\id, \Lie(\phi_{m,n})^\vee))
		\in 
	\Vscr_{L, \kappa_p', \RRcal} \otimes \MMcal_\tau^\vee.
\]

In particular, for all $l \in P(\ZZ_p)$, we have
\begin{align*}
    	\Theta_{m, n, r}^*(F)(\ul{A}_m, l\phi_{m,n})
        		&=
    	F(\ul{A}_m, \phi_{m, n} \circ l, (\id, \Lie(\phi_{m, n})^\vee \circ \tp{l}^{-1})) \\
        		&=
    	(\rho_{L, \kappa'_p}(l) \otimes \tau^\vee(l^{-1})) F(\ul{A}_m, \phi_{m, n}, (\id, \Lie(\phi_{m, n})^\vee)),
\end{align*}
hence, we have a map
\[
	\Theta_{m, n, r}^* : H^0(\Sord_{m,r}, \omega_{r, \tau}^{\rho_{L_0, \kappa}}) \to V_{m,n}(\rho_{L, \kappa_p}, \tau; \RRcal)
\]
which obviously respects cuspidal subspaces. Finally, taking limits as $m, n \to \infty$, we obtain maps
\[
    \Theta_{m, r, P}^* : H^0(\Sord_{m,r}, \omega_{r, \tau}^{\rho_{L_0, \kappa}}) \to V_{m, \infty}(\rho_{L, \kappa_p}, \tau; \RRcal).
\]
and
\begin{equation} \label{eq:Theta P vector}
    \Theta_{r, P}^* : H^0(\Sord_{\infty,r}, \omega_{r, \tau}^{\rho_{L_0, \kappa}}) \to V(\rho_{L, \kappa_p}, \tau; \RRcal),
\end{equation}
which again respect cuspidal subspaces.

\subsection{Fundamental isomorphism}
The map $\Theta_{m,n} : \Ig_{m,n} \to \EEcal$ is equivariant under the action of $H$ with respect to the isomorphism \eqref{eq:iso H0 with Gm x H}. We therefore obtain the involution
\begin{center}
\begin{tikzcd}
    \Ig_{m,n} \arrow[r] \arrow[d] &
    \EEcal \arrow[r] \arrow[d] &
    \EEcal/P_0^{u} \arrow[ld]
        \\
    \Ig_{m,n}/P \arrow[r] &
    \EEcal/P_0 &
\end{tikzcd}
\end{center}

We define 
\begin{equation} \label{eq:def Omega P}
    \Omega_P = \Ig_{m,n}/P \times_{\EEcal / P_0} \EEcal/P_0^{u}
\end{equation}
and note that the natural projection map $g : \Omega_P \to \Ig_{m,r}/P$ is an $L_0$-torsor. Furthermore, there is a map $\Lambda_{m,n} : \Ig_{m,n}/P^u \to \Omega_P$ induced from $\Theta_{m,n} : \Ig_{m,n}/P^u \to \EEcal/P_0^{u}$. Consider the diagram
\begin{center}
\begin{tikzcd}
    &
    \Omega_P\arrow[d, "g"]
        \\
    \Ig_{m,n}/P^u 
    	\arrow[r, "h"] 
	\arrow[ur, "\Lambda_{m,n}"] &
    \Ig_{m,n}/P
\end{tikzcd}
\end{center}
where $h$ is the natural quotient map.

Given any dominant weight $\kappa \in X^+(T)$, we define the vector bundle
\begin{equation} \label{eq:def Omega rho L0 kappa}
    \Omega^{\rho_{L_0,\kappa}} 
        := 
    g_*((\Omega_P \times V_{L_0, \kappa'}) / \sim^{\rho_{L_0, \kappa'}})
\end{equation}
on $\Ig_{m,n}/P$. Similarly, given a $P$-nebentypus $\tau$ of level $1 \leq r \leq n$, we define $\Omega_{r, \tau}^{\rho_{L_0,\kappa}}$ on $\Ig_{m,n}/P$ by twisting $ \Omega^{\rho_{L_0,\kappa}}$ with $\tau$ as in Equation \eqref{eq:twist canonical sheaf by tau}.

\begin{proposition} \label{prop:fundamental isomorphism}
    The map $\Lambda_{m,n}$ induces isomorphisms
    \[
        H^0(\Ig_{m,n}/P, \Omega^{\rho_{L_0, \kappa}})
            \xrightarrow{\sim}
        V_{m,n}(\rho_{L, \kappa_p}; \RRcal)
    \]
    and
    \[
        H^0(\Ig_{m,n}/P, \Omega_{r, \tau}^{\rho_{L_0, \kappa}})
            \xrightarrow{\sim}
        V_{m,n}(\rho_{L, \kappa_p}, \tau; \RRcal).
    \]
\end{proposition}

\begin{proof}
    The map $h$ expresses $\Ig_{m,n}/P^u$ as an étale $L(\ZZ/p^n\ZZ)$-cover of $\Ig_{m,n}/P$. Similarly, by definition, the map $g$ expresses $\Omega_P$ as an $L_0$-torsor over $\Ig_{m, n}/P$.

    Locally over $\Ig_{m,n}/P$, the map $\Lambda_{m,r}$ is exactly the map $\varphi : H(\QQ_p) \hookrightarrow H_0(K)$ induced from \eqref{eq:iso H0 with Gm x H}, see Section \ref{subsubsec:comparisons}. 
    
    In other words, it transfers $\rho_{L_0, \kappa'} \otimes \tau^\vee$-equivariant functions (locally) valued in $V_{L_0, \kappa'} \otimes \MMcal_\tau^\vee$ to $\rho_{L, \kappa_p'} \otimes \tau^\vee$-equivariant functions (locally) valued in $\Vscr_{L, \kappa'_p} \otimes \MMcal_\tau^\vee$. This yields the second isomorphism and taking $\tau$ to be the identity, the first isomorphism follows.
\end{proof}

By abuse of notation, we again denote the pullback of $\omega^{\rho_{L_0, \kappa}}$ with respect to $\Ig_{m,n}/P \to \Sord_m$ by $\omega^{\rho_{L_0, \kappa}}$. We have a restriction map
\begin{equation} \label{eq:res omega to Omega}
    \res : \omega^{\rho_{L_0, \kappa}} \to \Omega^{\rho_{L_0, \kappa}}
\end{equation}
on $\Ig_{m,n}/P$, induced by the $L$-equivariant closed immersion
\[
    \Omega_P \hookrightarrow \Ig_{m,n} \times_{\Sord_m} \EEcal/P_0^{u} 
\]
which is given locally by $P_0 / P_0^{u} \hookrightarrow H_0 / P_0^{u}$. The map \eqref{eq:res omega to Omega} is the geometric analogue of \eqref{eq:res W to V}.

It is surjective as $\kappa$ is dominant and we denote its kernel by $\omega^{\rho_{L_0, \kappa}}_0$, so that the short exact sequence
\begin{equation} \label{eq:SES omega and Omega}
    0 \to \omega_0^{\rho_{L_0, \kappa}} \to \omega^{\rho_{L_0, \kappa}} \xrightarrow{\res} \Omega^{\rho_{L_0, \kappa}} \to 0
\end{equation}
of coherent sheaves on $\Ig_{m,n}/P$ is the geometric analogue of \eqref{eq:SES W and V}. We similarly have a sshort exact sequence
\begin{equation} \label{eq:SES omega and Omega of level r}
    0 \to \omega_{r, \tau, 0}^{\rho_{L_0, \kappa}} \to \omega_{r, \tau}^{\rho_{L_0, \kappa}} \xrightarrow{\res} \Omega_{r, \tau}^{\rho_{L_0, \kappa}} \to 0
\end{equation}
on $\Ig_{m,n}/P$ for any $P$-nebentypus of level $r \leq n$.


\section{Classical $P$-ordinary modular forms} \label{sec:classical Pord forms}
In this section, we study Hecke operators (at $p$) on classical cusp forms with $P$-Iwahoric level. These are related to correspondences on the Shimura variety $X_{K_r}$ and its ordinary locus, and denoted $T_j(\p)$ and $U_j(\p)$ respectively in \cite[Section 6.4]{Hid02}. In what follows, we generalize Hida's results (such as optimal integral normalizations and congruences between $T_j(\p)$ and $U_j(\p)$) from the $B$-ordinary case to the $P$-ordinary case. However, our approach is closer to Pilloni's work in \cite{Pil12} by adapting the Siegel setting to the unitary setting.

In Section \ref{sec:classicality}, we then study these operators on $p$-adic cusp forms instead, as correspondences on the Igusa tower, and combine results from both sections to obtain a $P$-ordinary Hida classicality theorem.

In the following section, we fix a dominant weight $\kappa$ and a $P$-nebentypus $\tau$ of level $r$. Let $R$ be a $p$-adic ring with uniformizer $\varpi_R$. Assume $R$ is an $S_p[\tau]$-algebra as in Section \ref{subsubsec:P nebentypus forms}.

\subsection{$P$-ordinary Hecke correspondences}
\subsubsection{The operators $T_r(\beta)$ on $X_r$} \label{subsubsec:Hecke operators T r beta}
Fix $\beta \in \HH_P$, a linear automorphism of $\VV^+$, as in Section \ref{subsubsec:certain matrices at p}. We start with a level $K_r = I_{P, r}K^p$, and let $X_r = X_{K_r}$ be the (non-compactified) Shimura variety of level $K_r$.

We define $X_r(\beta)$ as the correspondence whose $R$-points are given quintuples 
\[
	(\ul{A}, \phi_r, \ul{A}', \phi_r', \pi),
\]
 where
\begin{enumerate}
    	\item $\ul{A} = (A, \lambda, \iota, \alpha K^p)$ and $\ul{A}' = (A', \lambda', \iota', \alpha' K^p)$ are abelian varieties in $X_K(R)$, where $K = G(\ZZ_p)K^p$ is hyperspecial at $p$;
    	\item $\phi_r$ is a $K_r$-level structure on $A$ (see Remark \ref{rmk:Kr level structure on A}). Namely, $(\ul{A}, \phi_r) \in X_{K_r}(R)$;
    	\item $\phi_r'$ is a $K_r$-level structure on $A'$. Namely, $(\ul{A}', \phi'_r) \in X_{K_r}(R)$;
   	 \item $\pi : A \to A'$ is a $p$-isogeny whose similitude factor equals $\nu(\beta)$ for which there exists, étale locally, trivialisations
    	\[
        		\phi_\infty : \VV \otimes \ZZ_p \simeq \gr_{\fil}T_p(A)
            		\ \ \ \text{and} \ \ \
       	 	\phi'_\infty : \VV \otimes \ZZ_p \simeq \gr_{\fil} T_p(A'),
    	\]
    	for some filtrations such that
    	\[
        		(\phi_\infty')^{-1} \circ \pi \circ \phi_\infty = (\beta, \nu(\beta)\tp \beta^{-1}),
    	\]
	where we identify $(\beta, \nu(\beta)\tp \beta^{-1})$ as an endomorphism of $\VV \otimes \ZZ_p = \VV^+ \oplus \VV^-$. Furthermore, $\phi_\infty|_{\VV^+ \otimes \mu_{p^r}}$ mod $P$ respects $\phi_r$ and $\phi'_\infty|_{\VV^+ \otimes \mu_{p^r}}$ mod $P$ respects $\phi_r$. 
\end{enumerate}

\begin{remark}
	Condition (iv) is a lengthy way of saying that $\pi$ is a $p$-isogeny of type $K_r \beta K_r$, see \cite[VII, 3]{FC90}.
\end{remark}

\begin{remark}
	When $r = 0$, we drop the subscript $r$ from our notation. In this case, conditions (ii) and (iii) are vacuous. We maintain this convention for objects defined similarly below. 
\end{remark}

By definition, we have two projections
\begin{center}
\begin{tikzcd}
    &
    X_r(\beta)
        \arrow[dl, "p_1"] \arrow[dr, "p_2"] &
        \\
    X_r &
    &
    X_r
\end{tikzcd}
\end{center}
where $p_1$ (resp. $p_2$) forgets $\ul{A}'$ and $\phi_r'$ (resp. $\ul{A}$ and $\phi_r$) and $\pi$. These projections are étale and finite away from $p$ and the finite set $S(K^p)$ of bad primes from \ref{subsubsec:bad primes}.

Now, let $(\ul{A}, \phi_r, \ul{A}', \phi_r', \pi)$ be the universal point over $X_r(\beta)$ and consider the map
\[
    \pi^* : e^* \Omega^1_{A' / X_r(\beta)} \to e^* \Omega^1_{A / X_r(\beta)}.
\]

We define $\pi^\kappa_{r, \tau}(\beta) : p_2^* \omega^\kappa_{r, \tau} \to p_1^* \omega^\kappa_{r, \tau}$ above $X^0_r(\beta)$ as follows. For any $K$-point of $X^0_r(\beta)$, we set
\begin{align*}
    \pi_r^0(\beta, \kappa)
        : 
    p_2^* \omega^\kappa_{r, \tau}(K)
        &\to 
    p_1^* \omega^\kappa_{r, \tau}(K)
        \\
    F
        &\mapsto
    [
        \omega \mapsto F(\omega' \circ \beta)
    ]
\end{align*}
where $\omega : \Lambda_0^\vee \otimes K \simeq e^* \Omega^1_{A/K}$ and $\omega' : \Lambda_0^\vee \otimes K \simeq e^* \Omega^1_{A'/K}$ are trivializations as in \ref{subsubsec:canonical bundle} which satisfy $\pi^* \omega' = \omega$. 

Using the trace morphism $\tr_{p_1} : (p_1)_* X_r^0(\beta) \to X_r^0$, we can therefore define the Hecke operator
\begin{align*}
    	\mathbf{t}_r^0(\beta)
        		: 
    	H^0(X_{r/K}, \omega^\kappa_{r, \tau}) 
        		&\to 
    	H^0(X_r(\beta)_{/K}, p_2^*\omega^\kappa_{r, \tau}) \\
        		&\xrightarrow{\pi^\kappa_{r, \tau}(\beta)}
    	H^0(X_r(\beta)_{/K}, p_1^* \omega^\kappa_{r, \tau}) \\
        		&\xrightarrow{\tr_{p_1}}
    	H^0(X_{r/K}, \omega^\kappa_{r, \tau}),
\end{align*}
and using the Koecher principle, this extends to an operator on $M_\kappa(K_r, \tau; K)$.

\subsubsection{The operators $U_r(\beta)$ on $\Sord_{\infty, r}$} \label{subsubsec:Hecke operators U r beta}
Denote the restriction over the ordinary locus of the base change of $X_r(\beta)$ to $\ZZ/p^m\ZZ$ by $\Sord_{m, r}(\beta)$.  Over the ordinary locus, the multiplicative rank of the kernel of the universal $p$-isogeny is locally constant. Let $\Sord_{m, r}^{\et}(\beta)$ denote the union of the connected component of multiplicative rank 0. 

Upon formal completion, we similarly obtain $\Sord_{\infty, r}^{\et}(\beta)$. It is itself a correspondence whose $R$-points are given quintuples $(\ul{A}, \phi_r, \ul{A}', \phi'_r, \pi)$, where
\begin{enumerate}
    	\item $\ul{A} = (A, \lambda, \iota, \alpha K^p)$ and $\ul{A}' = (A', \lambda', \iota', \alpha' K^p)$ are ordinary abelian varieties in $\Sord_\infty(R)$;
    	\item $\phi_r$ is a $P^u(\ZZ_p)$-orbit of an isomorphism $\VV^+ \otimes \mu_{p_r} \xrightarrow{\sim} A[p^r]^{\et}$. In other words, $\phi_r$ is an étale $K_r$-level structure on $A$.
    	\item $\phi'_r$ is a $P^u(\ZZ_p)$-orbit of an isomorphism $\VV^+ \otimes \mu_{p_r} \xrightarrow{\sim} A'[p^r]^{\et}$. In other words, $\phi'_r$ is an étale $K_r$-level structure on $A'$;
   	 \item $\pi : \ul{A} \to \ul{A}'$ is a $p$-isogeny whose similitude factor equals $\nu(\beta)$ for which there exists, étale locally, trivialisations
    	\[
        		\phi_\infty : \VV^+ \otimes \mu_{p^\infty} \simeq T_p(A)^{\et}
            		\ \ \ \text{and} \ \ \
       	 	\phi'_\infty : \VV^+ \otimes \mu_{p^\infty}  \simeq T_p(A')^{\et},
    	\]
    	such that $\phi_\infty|_{\VV^+ \otimes \mu_{p^r}}$ mod $P$ is equal to $\phi_r$, $\phi'_\infty|_{\VV^+ \otimes \mu_{p^r}}$ mod $P$ is equal to $\phi'_r$,  and
    	\[
        		(\phi'_\infty)^{-1} \circ \pi \circ \phi_\infty = \beta.
    	\]
\end{enumerate}

By definition, we have two projections
\begin{center}
\begin{tikzcd}
    &
    \Sord_{\infty, r}^{\et}(\beta)
        \arrow[dl, "p_1"] \arrow[dr, "p_2"] &
        \\
    \Sord_{\infty, r} &
    &
    \Sord_{\infty, r}
\end{tikzcd}
\end{center}
where $p_1$ (resp. $p_2$) forgets $\ul{A}'$ and $\phi'_r$ (resp. $\ul{A}$ and $\phi_r$), and $\pi$. These projections are étale and finite away from $p$ and a finite set of bad primes $S$ depending on the tame level $K^p$.

Now, let $(\ul{A}, \phi_r, \ul{A}', \phi'_r, \pi)$ be the universal point over $\Sord_{\infty, r}^{\et}(\beta)$ and consider the map
\[
    \pi^* : e^* \Omega^1_{A' / \Sord_{\infty, r}^{\et}(\beta)} \to e^* \Omega^1_{A / \Sord_{\infty, r}^{\et}(\beta)}.
\]

Assume $p$ is non-zero in $R$ and all bad primes in $S$ are invertible in $R$. We define $\pi^\kappa_{r, \tau}(\beta) : p_2^* \omega^\kappa_{r, \tau} \to p_1^* \omega^\kappa_{r, \tau}$ above $\Sord_{\infty, r}^{\et}(\beta)_{/R[1/p]}$ as follows. For any $R[1/p]$-point of $\Sord_{\infty, r}^{\et}(\beta)$, we set
\begin{align*}
    \pi_r(\beta, \kappa)
        : 
    p_2^* \omega^\kappa_{r, \tau}(R[1/p])
        &\to 
    p_1^* \omega^\kappa_{r, \tau}(R[1/p])
        \\
    F
        &\mapsto
    [
        \omega \mapsto F(\omega' \circ \beta)
    ]
\end{align*}
where $\omega : \Lambda_0^\vee \otimes R[1/p] \simeq e^* \Omega^1_{A/R[1/p]}$ and $\omega' : \Lambda_0^\vee \otimes R[1/p] \simeq e^* \Omega^1_{A'/R[1/p]}$ are trivializations as in \ref{subsubsec:canonical bundle} which satisfy $\pi^* \omega' = \omega$. 

Using the trace morphism $\tr_{p_1} : (p_1)_* \Sord_{\infty, r}^{\et}(\beta) \to \Sord_{\infty, r}$, we can therefore define the Hecke operator
\begin{align*}
    \mathbf{u}_r(\beta)
        : 
    H^0(\Sord_{\infty, r /R[1/p]}, \omega^\kappa_{r, \tau}) 
        &\to 
    H^0(\Sord_{\infty, r}^{\et}(\beta)_{/R[1/p]}, p_2^*\omega^\kappa_{r, \tau}) \\
        &\xrightarrow{\pi^\kappa_{r, \tau}(\beta)}
    H^0(\Sord_{\infty, r}^{\et}(\beta)_{/R[1/p]}, p_1^*\omega^\kappa_{r, \tau}) \\
        &\xrightarrow{\tr_{p_1}}
    H^0(\Sord_{\infty, r /R[1/p]}, \omega^\kappa_{r, \tau}).
\end{align*}

\begin{remark} \label{rmk: Ur and Tr instead of U0 and T0}
	In \cite[Section 8.3.1]{Hid04}, Hida proves that for $r = 0$ (namely, when $K_r$ is hyperspecial at $p$), the operator $\mathbf{u}_r(\beta)$ is well-defined over $R$ and divisible by 
	\[
		\mu(\beta) 
			= 
		[P^u(\ZZ_p) : \beta^{-1} P^u(\ZZ_p) \beta],
	\]
	and that the same is true for $\mathbf{t}_r^0(\beta)$ if $\kappa_{\sigma, b_\sigma} \geq b_\sigma$, for all $\sigma \in \Sigma_\KK$.
	
	Similar results are often used or implied in the literature (for different reductive groups or different level structure at $p$) without proofs. This is typically valid as Hida's original argument can be adapted to many different setting without ``too much'' work. 
	
	For instance, in our case, going from level $r = 0$ to any level $r \geq 1$ is an immediate consequence of étaleness. Nonetheless, we find it particularly valuable to have an explicit statement for all levels $r \geq 1$. Then, with all the notation already introduced above, it is only natural to include proofs of analoguous statements (Proposition \ref{prop:integrality of Tp operator} and \ref{cor:integrality of Up operator}) for the sake of being self-contained.
\end{remark}

\begin{remark} \label{rmk: U and T instead of just U}
	At the risk of being too verbose, let us point out that technically, the original argument of loc. cit only works out the explicit details for $\mathbf{u}(\beta) = \mathbf{u}_0(\beta)$ and leaves the argument for $\mathbf{t}(\beta) = \mathbf{t}_0(\beta)$ to the reader (with hints pointing to similarities with the Hilbert case). Therefore, we take the opportunity here to include all details for both types of operators, for the interested readers. We follow Pilloni's approach from \cite[Appendice A]{Pil12} in the symplectic setting. 
	
	The inclusion of these details has the additional advantage of helping in the proof of Lemma \ref{lma:Tp f mod p vanishess on non-ordinary locus} as many concepts are repeated.
\end{remark}

\subsubsection{Local geometry of $X_r(\beta)$ near ordinary points} \label{subsubsec:Local geometry of X r beta}
In what follows, given an $\bar \FF_p$-scheme $S$ and a point $s \in S(\bar \FF_p)$, we denote the completion of the strict henselization of $S$ at $s$ by $\hat S_{(s)}$ or $S^\wedge_{(s)}$.

Now, consider the case $r = 0$ when $X_r = X$. Let $x \in \Sord_\infty(\bar \FF_p)$ be an ordinary point, corresponding to an ordinary abelian variety $A = A_x$ (with extra structure). By Serre-Tate deformation theory (\cite{Katz81}, Theorem 2.1), we know that $\hat X_{(x)}$ is isomorphic to $\spec \Wst$, where
\[
	\Wst =  \WW(\FF_p)[[Z_{w, i, j} : w \in \Sigma_p, 1 \leq i \leq a_w, 1 \leq j \leq b_w]],
\]
see \cite[Proposition 5.10]{CEFMV}. More generally, for any $r \geq 0$, the map $X_r \to X$ is finite étale. Therefore, for any point $x_r \in X_r(\bar \FF_p)$ above $x$, $(X_r)^\wedge_{(x_r)}$ is again isomorphic to $\spec \Wst$.

Now, let $y \in X_r(\beta)(\bar \FF_p)$ denote a point in the fiber of $x_r$ via $p_1 : X_r(\beta) \to X_r$. Let $\pi = \pi_y$ denote the $p$-isogeny on $A$ of type $K_r\beta K_r$ associated to $y$. Since $p_1$ is étale, we again have
\[
	(X_r(\beta))^\wedge_{(y)} \simeq (X_r)^\wedge_{(x_r)} \simeq \hat X_{(x)} \simeq \spec \Wst.
\]

Furthermore, when $\beta = \beta_{w^\circ, D_{w^\circ}(k)}$ for some $w^\circ \in \Sigma_p$ and $1 \leq k < r_{w^\circ}$, the map $p_1 : X_r(\beta) \to X_r$ near $y$ is easy to describe in terms of $\Wst$. For convenience, we write $D^\circ$ for $D_{w^\circ(k)}$ in what follows.
	
More precisely, let $\hhfrak = \hhfrak_y \subset A[p]$ denote the kernel of $\pi$. As in Section \ref{subsubsec:Igusa tower}, the $(\OO \otimes \ZZ_p)$-action on $\hhfrak$ induces a decomposition
\[
	\hhfrak = \prod_{w \in \Sigma_p} \hhfrak_w \times \hhfrak_{\bar w}
\]
where $\hhfrak_w \subset A[\p_w]$ and $\hhfrak_{\bar w} \subset A[\p_{\bar w}]$. By definition of $\beta_{w^\circ, D^\circ}$, $\hhfrak_w = \hhfrak_{\bar w} = 0$ if $w \neq w^\circ$ and $\hhfrak_{w^\circ} \times \hhfrak_{\bar w^\circ}$ has order $p^{D^\circ}$.

More pricely, since $A$ is ordinary, we must have
\[
	\hhfrak_{w^\circ} = \mu_p^{i^{\mult}_y(w^\circ)} \times (\ZZ/p\ZZ)^{i^{\et}_y(w^\circ)} 
		\;\;\; \text{ and } \;\;\;
	\hhfrak_{\bar w^\circ} = \mu_p^{i^{\mult}_y(\bar w^\circ)} \times (\ZZ/p\ZZ)^{i^{\et}_y(\bar w^\circ)}
\]	
where
\[
	i^{\mult}_y(w^\circ) + i^{\et}_y(w^\circ)= \min(a_{w^\circ}, D^\circ)
		\;\;\; \text{ and } \;\;\; 
	i^{\mult}_y(\bar w^\circ) + i^{\et}_y(\bar w^\circ) = \max(D^\circ - a_{w^\circ}, 0)
\]

Then, as explained in \cite[Section 8.3.1 (above Lemma 8.12)]{Hid02}, we know that locally near $y$, the map $p_1$ is $f_{\beta, y} : \Wst \to \Wst$ given by
\begin{align*}
	Z_{w, i, j} &\to (1 + Z_{w,i,j})^p - 1, \text{ if } w = w^\circ, a_{w^\circ} - i^{\et}_y(w^\circ) < i, j \leq b_{w^\circ} - i^{\et}_y(\bar w^\circ) \\
	Z_{w, i, j} &\to Z_{w,i,j}, \text{ otherwise.}
\end{align*}

\begin{remark}
	In loc. cit, Hida uses additive/logarithmic notation to state this fact while we use multiplicative/exponential notation. 
\end{remark}
	
Then, it follows from \cite[Lemme A.1]{Pil12} that
\begin{equation} \label{eq:p-divisibility trace p1 at y}
	\operatorname{Im}\tr_{f_y} \Wst
		\subset
	 \left(
	 	p^{i^{\et}_y(w^\circ)(b_w- i^{\et}_y(\bar w^\circ)}
	\right) \Wst
\end{equation}

\subsubsection{Integrality and properties modulo $p$} \label{subsubsec:integrality and prop mod p}

Recall that a weight $\kappa$, as in Section \ref{subsec:weights}, corresponds to a tuple $\kappa =  (\kappa_0, (\kappa_\sigma)_{\sigma \in \Sigma_{\KK}})$ such that $\kappa_0 \in \ZZ$ and $\kappa_\sigma \in \ZZ^{b_\sigma}$.

\begin{proposition} \label{prop:integrality of Tp operator}
	Let $\kappa$ be a dominant weight such that $\kappa_{\sigma, b_\sigma} \geq b_\sigma$, for all $\sigma \in \Sigma_\KK$. With notation as in Section \ref{subsubsec:Hecke operators T r beta}, the operator $T_r(\beta) := \mu(\beta)^{-1} \mathbf{t}_r(\beta)$ is well-defined on $M_\kappa(K_r, \tau; R)$.
\end{proposition}

\begin{remark}
Explicitly, given  $f \in M_\kappa(K_r, \tau; R)$, we have the usual formula
\[
    	f|_{T_r(\beta)}(\ul{A}, \phi_r \text{ mod } P^u, \omega)
        		=
    	\kappa'(\beta)\mu(\beta)^{-1}
   	\sum \limits_{\pi : \ul{A} \to \ul{A}'}
        		f(\ul{A}', \phi'_r \text{ mod } P^u, \omega').
\]
as the sum runs over all $p$-isogenies $\pi : \ul{A} \to \ul{A}'$ of type $K_r \beta K_r$ and the relation between $\phi_r$ (resp. $\omega$) and $\phi'_r$ (resp. $\omega'$) is as in the definition of $X_r(\beta)$ (resp. $\pi^\kappa_{r, \tau}(\beta)$).
\end{remark}

\begin{proof}
	Our proof is similar to the one \cite[Proposition A.4]{Pil12}. 
	
	It suffices to prove the statement for $\beta = \beta_{w^\circ, D_{w^\circ}(k)}$ for some $w^\circ \in \Sigma_p$ and $1 \leq k < r_{w^\circ}$, as in Section \ref{subsubsec:para subgp of G over Zp}.
	
	Let us first forcus on the case $r = 0$, namely when $X_r = X$. Using the same notation as above, fix an ordinary point $x \in X(\bar \FF_p)$ and a point $y \in X(\beta)(\bar \FF_p)$ above $x$. Let us analyze $\pi_\beta^\kappa$ locally at $y$. 
	
	Write $\kappa = (\kappa_0, (\kappa_\sigma)_{\sigma \in \Sigma_{\KK}})$ as in Section \ref{subsec:weights}. For convenience, let
	\[
		\varkappa^\circ 
			= 
		\sum_{
			\substack{
				\sigma \in \Sigma_\KK \\
				\p_\sigma = \p_{w^\circ}
			}
		}
		\kappa_{\sigma c, a_\sigma}
			\;\;\; \text{ and } \;\;\;
		\varkappa_c^\circ
			= 
		\sum_{
			\substack{
				\sigma \in \Sigma_\KK \\
				\p_\sigma = \p_{w^\circ}
			}
		}
		\kappa_{\sigma, b_\sigma}
	\]
	
	We claim that
	\begin{align*}
    		\pi_\beta^\kappa (p_2^*\omega^{\rho_{L_0, \kappa}} |_{\hat X(\beta)_{(y)}})
			\subset
    		p^{
			\varkappa^\circ i^{\mult}_y(w^\circ) + 
			\varkappa_c^\circ i^{\mult}_y(\bar w^\circ)
		} (
			p_1^*\omega^{\rho_{L_0, \kappa}} |_{\hat X(\beta)_{(y)}}
		)
	\end{align*}
	
	Let $\pi_y : A_y \to A'_y = A_y/\hhfrak_y$ denote the $p$-isogeny associated to $y$ from Condition (iv) in the definition of $X(\beta)$. By Serre-Tate deformation theory, there exists a bases for $A_y[\p_w^\infty]^\circ$, $A_y[\bar \p_w^\infty]^\circ$, $A'_y[\p_w^\infty]^\circ$ and $A'_y[\bar \p_w^\infty]^\circ$, for $w \in \Sigma_p$, such that the induced map $\pi_y : A_y[p^\infty]^\circ \to A'_y[p^\infty]$ is given by the matrix $M_y = (M_{y, w})_{w \in \Sigma_p}$, where
	\[
		M_{y, w^\circ}
			=
		\begin{pmatrix}
			p1_{i_y^{\mult}(w^\circ)} & \\
			& 1_{a_{w^\circ} - i_y^{\mult}}
		\end{pmatrix}
			\times
		\begin{pmatrix}
			p1_{i^{\mult}_y(\bar w^\circ)} & \\
			& 1_{b_{\bar w^\circ} - i^{\mult}_y(\bar w^\circ)}
		\end{pmatrix},
	\]
	and $M_{y,w} = 1_{a_w} \times 1_{b_w}, \text{ if } w \neq w^\circ$, with respect to the factorization $A_y[p^\infty]^\circ = \prod_{w \in \Sigma_p} A_y[\p_w^\infty]^\circ \times A_y[\bar \p_w^\infty]^\circ$ and $A'[p^\infty] = \prod_{w \in \Sigma_p} A'_y[\p_w^\infty]^\circ \times A'_y[\bar \p_w^\infty]^\circ$.
	
	Here, $M_y$ is naturally viewed as an element of $H(R)$. In what follows, we view it as an element of $H_0(R)$ via the embedding is the one from \eqref{eq:iso H0 with Gm x H}. 
	
	Looking at the induced action of $M_y$ on Lie algebras, using the same logic as in Section \ref{subsubsec:classical to padic forms}, it follows that there exists a commutative diagram
	\begin{center}
	\begin{tikzcd}
		e^* \Omega^1_{A'_y, R}
			\arrow[r, "\pi_y^*"]&
		e^* \Omega^1_{A_y, R} \\
		\Lambda_0^\vee \otimes R
			\arrow[r, "M_y"]
			\arrow[u, "\omega'"]  &
		\Lambda_0^\vee \otimes R
			\arrow[u, "\omega"]
	\end{tikzcd}
	\end{center}
	for some appropriate trivializations $\omega$ and $\omega'$.
	
	To conclude, let $f \in p_2^*\omega_{\kappa}|_{\hat X(\beta)_{(y)}}$. For all $h \in H_0(R)$, we have
	\[
		(\pi_{\kappa}(\beta) f)(\omega \circ h) = f(\omega' \circ M_y^{-1} \circ h) = f(\omega' \circ k) \kappa'(t),
	\]
	where $M_y^{-1} \circ h = k.t.n$ such that $k \in H_0(R)$, $t \in T_{H_0}(R[1/p])$, and $n \in B_{H_0}^{\opp}(R[1/p])$.
	
	More precisely, we have $t = (t_\sigma)_{\sigma \in \Sigma_\KK}$ such that
	\[
		\nu_p(\det(t_{\sigma}))
			= 
		\begin{cases}
			i_y^{\mult}(w^\circ), & \text{if } \p_\sigma = \p_{w^\circ}, \\
			i_y^{\mult}(\bar w^\circ), & \text{if } \p_\sigma = \p_{\bar w^\circ}, \\
			0, & \text{otherwise.} 
		\end{cases}
	\]
	
	Therefore, the image of $p_2^*\omega_{\kappa} |_{\hat X(\beta)_{(y)}}$ under $\pi_{\kappa}(\beta)$ is divisible by
	\[
		\left(
			\prod_{
				\substack{
					\sigma \in \Sigma_\KK \\ 
					\p_\sigma = \p_{w^\circ}
				}
			}
			p^{\kappa_{\sigma c, a_\sigma} i_y^{\mult}(w^\circ)}
		\right)
		\left(
			\prod_{
				\substack{
					\sigma \in \Sigma_\KK \\ 
					\p_\sigma = \p_{w^\circ}
				}
			}
			p^{\kappa_{\sigma, b_\sigma} i_y^{\mult}(\bar w^\circ)}
		\right) 
	\]	
    	inside $p_1^*\omega_{\kappa} |_{\hat X(\beta)_{(y)}}$, as claimed.
	
	Now, one readily checks that 
	\[
		\nu_p(\mu(\beta))
			=
		\begin{cases}
			D_{w^\circ}(k) b_{w^\circ}, & \text{if } D_{w^\circ}(k) \leq a_{w^\circ} \\
			a_{w^\circ} (n - D_{w^\circ}(k)), & \text{if } D_{w^\circ}(k) > a_{w^\circ}
		\end{cases}
	\]
	is at most equal to
	\begin{equation} \label{eq:p-factor in beta Hecke operator}
		i^{\et}_y(w^\circ)(b_{w^\circ}- i^{\et}_y(\bar w^\circ)) + 
		\varkappa^\circ i^{\mult}_y(w^\circ) + 
		\varkappa_c^\circ i^{\mult}_y(\bar w^\circ),
	\end{equation}
	if
	\[
		\kappa_{\sigma} \geq b_\sigma
			\;\;\; \text{ and } \;\;\;
		\kappa_{\sigma c} \geq a_\sigma
	\]
	for all $\sigma \in \Sigma_\KK$ such that $\p_\sigma = \p_{w^\circ}$. Therefore, combining the work above with \eqref{eq:p-divisibility trace p1 at y}, our theorem follows for $r = 0$. 
	
	Lastly, since $X_r \to X$ is a finite étale cover, the local geometry is identical for all $r \geq 0$. In other words, all of the above works verbatim if one carries the datum of the $P$-flags $\phi_r$ and $\phi'_r$ associated to $y$ (when $r \geq 1$) and a type $\tau$ for the automorphic vector bundle in the notation. Therefore, the full statement follows.
\end{proof}

\begin{corollary} \label{cor:integrality of Up operator}
	With notation as in Section \ref{subsubsec:Hecke operators U r beta}, the operator $U_r(\beta) := \mu(\beta)^{-1} \mathbf{u}_r(\beta)$ is well-defined on $H^0(\Sord_{\infty, r /R}, \omega^\kappa_{r, \tau})$.
	
	Furthermore, if $\kappa_{\sigma, b_\sigma} > b_\sigma$ for all $\sigma \in \Sigma_\KK$, then $U_r(\beta) \equiv T_r(\beta)$ mod $\varpi_R$ on $\Sord_{\infty, r}$.
\end{corollary}

\begin{proof}
	If one replaces $\mathbf{t}_r(\beta)$ by $\mathbf{u}_r(\beta)$ in the proof of Proposition \ref{prop:integrality of Tp operator}, one readily sees that everything remains true. 
	
	However, the situation is simpler as the points $y$ (for the correspondence $\Sord_{\infty, r}(\beta)$) that appear are all étale, i.e. $i_y^{\mult}(w) = 0$ for all places $w$ above $p$. In that case, \eqref{eq:p-factor  in beta Hecke operator} simply becomes equal to the $p$-adic valuation of $\mu(\beta)$, without needing any assuming that $\kappa$ is sufficiently large.
	
	Furthermore, the difference between $\mathbf{t}_r(\beta)$ and $\mathbf{u}_r(\beta)$ is a sum of terms whose $p$-adic valuation is equal to
	\[
		i^{\et}_y(w^\circ)(b_{w^\circ}- i^{\et}_y(\bar w^\circ)) +
		\varkappa^\circ i^{\mult}_y(w^\circ) + 
		\varkappa_c^\circ i^{\mult}_y(\bar w^\circ)
	\]
	over a finite set of non-étale points $y$ (using the same notation as in the previous proof). Each one of these valuation is greater than 0 if $\kappa_{b_\sigma} > b_\sigma$, for all $\sigma \in \Sigma_\KK$.
\end{proof}

Now, recall that we associated a matrix $\beta_P = \beta_{P, p} \in \HH_P$ in Section \ref{subsubsec:certain matrices at p} to our fixed parabolic subgroup $P$. By construction, $\beta_{\Hodge} = \prod_{w \in \Sigma_p} \beta_{w, a_w}$ is a factor of $\beta_P$, therefore $T_r(\beta_{\Hodge})$ divides $T_r(\beta_P)$.

\begin{lemma}\label{lma:Tp f mod p vanishess on non-ordinary locus}
	Let $f \in M_\kappa(K_r, \tau; R)$. If $\kappa$ is sufficiently large, the reduction of $T_r(\beta_P) f$ modulo $\varpi_R$ in $M_\kappa(K_r, \tau; R/\varpi_R R)$ vanishes on the non-ordinary locus of $X_r$.
\end{lemma}

\begin{remark}
	The following proof is inspired by the one for the analogous statement \cite[Proposition A.5]{Pil12} in the Siegel case. However, the exact same proof does not hold since the Newton stratum $X^{1/2}$ in loc. cit is empty (hence, not dense) in the unitary case. This is because for a unitary group $G$ that splits at $p$, the Newton polygon defining $X^{1/2}$ does not correspond to an admissible element of the Kottwitz set $B(G)$ with respect to the Hodge cocharacter of $G$ (see \cite{Kot97, VW13}). 
	
	However, we can adapt the argument by working on each non-ordinary Newton stratum separately. In that sense, our approach is similar to the one of \cite[Proposition 4.2]{BR21} but instead of looking at the union of the Newton strata that are ``almost'' ($\mu$-)ordinary (i.e. 1 slope away from being ($\mu$-)ordinary), we perform our argument on any non-ordinary stratum.
	
	 The disadvantage is that, as in loc. cit, we do not obtain an explicit lower bound on the ``sufficiently large'' condition for $\kappa$ while the argument of \cite{Pil12} provides one.
\end{remark}

\begin{proof}
	From the comments above, we see that it suffices to prove that $T_r(\beta_{\Hodge}) f$ vanishes modulo $p$ on the non-ordinary locus. Furthermore, as in the proof of Proposition \ref{prop:integrality of Tp operator}, it suffices to prove this for $r=0$ when $X_r = X$. In what follows, we write $T_p$ for $T_0(\beta_{\Hodge})$ and $X_0(p)$ for $X(\beta_{\Hodge})$.
	
	Fix any $x \in X(\bar \FF_p)  - \Sord_\infty^{\nc}(\bar \FF_p)$ and choose a (non-ordinary) lift $\tilde x \in X(\WW)$, where $\WW = W(\bar \FF_p)$ is the Witt ring of $\bar \FF_p$. Let $\ul A_{\tilde x}$ denote the abelian variety (with extra structure) over $\WW$ associated to $\tilde x$ and fix a trivialization
	$
		\omega 
			: 
		\Lambda_0^\vee \otimes \WW
			\to
		e^*\Omega^1_{A_{\tilde x} / \WW}
	$.
	
	By definition of $T_p$, we have
	
	\begin{equation} \label{eq:f Tp on supersingular point}
 		f|_{T_p}(\ul A_{\tilde x}, \omega)
			=
		\kappa'(\beta_{\Hodge})p^{-D}
		\sum_{\hhfrak_{\tilde x} \subset \ul A_{\tilde x}}
		f(
			\ul A_{\tilde x} /\hhfrak_{\tilde x}, \omega'
		),
	\end{equation}
	where $D = \sum_{w \in \Sigma_p} a_w b_w$ and the sum ranges over all Lagragian subgroups of $\ul A_{\tilde x}[p](\bar \QQ_p)$. We must show that the right-hand side of this expression vanishes modulo $p$.
	
	Fix one such Lagrangian subgroup $\hhfrak_{\tilde x} \subset \ul A_{\tilde x}[p](\bar \QQ_p)$. Then, using the same arguments as in Section \ref{subsubsec:Igusa tower}, we know $\hhfrak_{\tilde x}$ can be factored as $\prod_{w \in \Sigma_p} \hhfrak_{\tilde x, w} \times \hhfrak_{\tilde x, \bar w}$ such that $\hhfrak_{\tilde x, w}$ (resp. $\hhfrak_{\tilde x, \bar w}$) is a Lagrangian subgroup of $A_{\tilde x}[\p_w]$ (resp. $A_{\tilde x}[\p_{\bar w}]$).
	
	For each place $w$ above $p$, $\hhfrak_{\tilde x, w}$ admits a filtration
	\[
		0 = \hhfrak_{\tilde x, w,0} \subset \hhfrak_{\tilde x, w,1} \subset \ldots \subset \hhfrak_{\tilde x, w, a_w} = \hhfrak_{\tilde x, w}
	\]
	such that $\hhfrak_{\tilde x, w,i}/\hhfrak_{\tilde x, w,i-1}$ is a finite flat group scheme of order $p$, for $1 \leq i \leq a_w$.

	From \cite[Theorem 2]{TO70}, we know $\hhfrak_{\tilde x, w,i}/\hhfrak_{\tilde x, w,i-1}$ is isomorphic to an Oort-Tate group scheme
	\[
		G_{r_{\tilde x,w,i}, s_{\tilde x, w,i}} = \spec \bar \ZZ_p[X]/(X^p - r_{\tilde x, w,i}X)
	\]
	for some $r_{\tilde x, w,i}, s_{\tilde x, w,i} \in \bar \ZZ_p$ such that $r_{\tilde x, w,i}s_{\tilde x, w,i} = p$. The isomophism classes of such an Oort-Tate group is determined by the valuation $0 \leq \nu_p(r_{\tilde x, w,i}) = 1 - \nu_p(s_{\tilde x, w,i})  \leq 1$. 
	
	In fact, these valuations $\{\nu_p(r_{\tilde x, w, i})\}_{w, i}$ are determined by the slopes of the Newton polygon $\beta$ of $x$. In other words, there exists a finite set $S(\beta) \subset [0,1]$ such that given any other point $x_0 \in X(\bar \FF_p)$ in the Newton stratum determined by $\beta$, the valuation $\nu_p(r_{\tilde{x}_0, w, i})$ must lie in $S(\beta)$ for all $w \mid p$ and $1 \leq i \leq a_w$ (but the valuations can occur with different multiplicities).
	
	Let $\pi_{\tilde x, \hhfrak_{\tilde x}} : A_{\tilde x} \to A_{\tilde x}/\hhfrak_{\tilde x}$ denote the corresponding quotient map.  Then, the discussion above implies that action of $\pi_{\tilde x, \hhfrak_{\tilde x}}$ on $p$-adic Tate modules is given by
	\[
		M_{\tilde x, \hhfrak_{\tilde x}}
			=
		\begin{pmatrix}
			\diag(
				p^{\nu_p(r_{\tilde x, w, 1})},
				\ldots,
				p^{\nu_p(r_{\tilde x, w, a_w})}
			)
		\end{pmatrix}_{w \vert p}
			\in
		H(\bar \QQ_p)
	\]
	
	As $\tilde x$ is non-ordinary, these valuations are not all-zero (since $G_{1, p} \cong \ZZ/p\ZZ$ is étale). In other words, $M_{\tilde x, \hhfrak_{\tilde x}}$ is not the identity.

	By Serre-Tate theory (\cite{Katz81}, Theorem 2.1), it follows that there exists a commutative diagram
	\begin{center}
	\begin{tikzcd}
		e^* \Omega^1_{A_{\tilde x}/\hhfrak_{\tilde x}, \bar \ZZ_p}
			\arrow[r, "\pi_{\tilde x, \hhfrak_{\tilde x}}^*"]
			\arrow[d, "\omega'"] &
		e^* \Omega^1_{A_{\tilde x}, \bar \ZZ_p}
			\arrow[d, "\omega"] \\
		\Lambda_0^\vee \otimes \bar \ZZ_p
			\arrow[r, "M_{\tilde x, \hhfrak_{\tilde x}}"] &
		\Lambda_0^\vee \otimes \bar \ZZ_p
	\end{tikzcd}
	\end{center}
	
	Let $y = (\tilde x, \hhfrak_{\tilde x}) \in X_0(p)$ and $f \in p_2^* \omega^\kappa|_{\hat{X}_0(p)_{(y)}}$. Then, for all $h \in H_0(\bar \ZZ_p)$, we have
	\[
		(\pi^\kappa f)(\omega \circ h) = f(\omega' \circ M_{\tilde x, \hhfrak_{\tilde x}}^{-1} \circ h) = f(\omega' \circ k) \kappa'(a),
	\]
	where $M_{\tilde x, \hhfrak_{\tilde x}}^{-1} \circ h = k.a.n$ such that $k \in H_0(\bar \ZZ_p)$, $t \in T_{H_0}(\bar \QQ_p)$, $n \in B_{H_0}^{\opp}(\bar \QQ_p)$, and $\det(t)$ has $p$-adic valuation 
	\[
		\sum_{w \mid p} \sum_{i=1}^{a_w} \nu_p(r_{\tilde x, w, i}).
	\]
	
	For each $w \mid p$, set $N_{\tilde x, w} := \sum_{i=1}^{a_w} \nu_p(r_{\tilde x, w, i}) > 0$. It follows that 
	\[
		\pi^\kappa p_2^*  \omega^\kappa 
			\subset
		\left(
			\prod_{w\mid p} 
			p^{\kappa_{w, a_w} N_{\tilde x, w}}
		 \right)
		 p_1^* \omega^\kappa
	\]
	
	By definition of $S(\beta)$ above, the integers $N_{\tilde x_0, w}$ are bounded below, for all $w$ above $p$ and $x_0$ in the Newton stratum of $X(\bar \FF_p)$ determined by $\beta$. Therefore, there exists an integer $N(\beta) \gg 0$ such that the above is divisible by $p^D$ for all weights satisfying $\kappa_{w, a_w} > N(\beta)$ for all $w \mid p$.
	
	Since there are only finitely many Newton polygons for which such a Newton stratum is non-empty, we find that there exists an integer $N \gg 0$ such that	
	\[
		T_pf(\ul{A}_{\tilde x}, \omega) \in p\WW,
	\]
	on all of $X(\bar \FF_p) - \Sord^{\nc}(\bar \FF_p)$, provided $\kappa_{w, a_w} > N$ for all $w \mid p$.
\end{proof}

\begin{corollary} \label{cor:iso Hasse mult on Pord parts}
	Assume $\kappa$ is sufficiently large and let $\FF = R/\varpi_R R$. Then, multiplication by the Hasse invariant
	\[
		H : S_{\kappa}(K_r, \tau; \FF) \to S_{\kappa + \ul{p-1}}(K_r, \tau; \FF)
	\]
	induces an isomorphism 
	\[
		S_{\kappa}^{\Pord}(K_r, \tau; \FF) \xrightarrow{\sim} S_{\kappa + \ul{p-1}}^{\Pord}(K_r, \tau; \FF)
	\]
	on $P$-ordinary parts.
\end{corollary}

\begin{proof}
	Firstly, since the Hasse invariant $H$ is insensitive to étale isogeny (by definition), it is clear that it commutes with $e_P$, hence the map on $P$-ordinary parts is well-defined. Furthermore, the map on $P$-ordinary parts is injective as multiplication-by-$H$ is already injective on the space of all modular forms.
	
	For surjectivity, note that any cusp form $f \in  S^{\Pord}_{\kappa +  \ul{p+1}}(K_r, \tau; R/\varpi_R)$ vanish on the non-ordinary locus by Lemma \ref{lma:Tp f mod p vanishess on non-ordinary locus}. It follows from \cite[Theorem A.2]{BR21} that the vanishing locus of the Hasse invariant $H$ is a reduced subscheme of the non-ordinary locus of $X_{K_r /\FF_p}$. In other words, these last two statements imply $f$ is divisible by $H$ which concludes our proof.
\end{proof}

\subsection{$P$-ordinary cusp forms on the ordinary locus}

The main result of this section is that for sufficiently large weights, $P$-ordinary cusp forms on the ordinary locus always extend to $P$-ordinary cusp forms on the entire Shimura variety. The tools developed above allow us to prove this statement in characteristic $p$. To obtain a statement in characteristic $0$, we conjecture a certain ``integrality lifting'' result.

More precisely, we state a conjecture to control the base change of automorphic vector bundles between the toroidal and minimal compactifications of the unitary Shimura varieties.

Recall, that we have the following commutative diagram
\begin{center}
	\begin{tikzcd}
		X_{K_r}^\tor \mid_{\RRcal/\varpi_{\RRcal}^m}
			\arrow[r, "i_m"]
			\arrow[d, "\pi"] &
		X_{K_r}^\tor
			\arrow[d, "\pi"] \\
		X_{K_r}^* \mid_{\RRcal/\varpi_{\RRcal}^m}
			\arrow[r, "i_m"] &
		X_{K_r}^*
	\end{tikzcd}
\end{center}

\begin{conjecture}\label{conj:base change}
	Over $X_{K_r}^\tor$, the base change map
	\[
		i_m^* \pi_* 
		\omega_{r, \tau, \cusp}^{\kappa} 
			\to 
		\pi_* i_m^*
		\omega_{r, \tau, \cusp}^{ \kappa}
	\]
	is an isomorphism.
\end{conjecture}

\begin{theorem} \label{thm:integrality lift thm}
	Assume Conjecture \ref{conj:base change}. Let $\kappa$ be a weight and $\tau$ be a $P$-nebentypus of level $r$. Then, for all $m \geq 1$, the map
    \begin{equation*}
    	H^0_{\cusp}(\Sord_{\infty, r /\RRcal}, \omega_{r, \tau}^{\kappa})
		\to
	H^0_{\cusp}(\Sord_{m, r}, \omega_{r, \tau}^{\kappa})
    \end{equation*}
    is surjective. Moreover, there is an integer $N(\kappa) \geq 0$ such that for all $k \geq N(\kappa)$, the map
    \begin{equation*}
    	S_{\kappa+\ul k}(K_r, \tau; \RRcal) \to S_{\kappa+\ul k}(K_r, \tau; \RRcal/\varpi_\RRcal^m \RRcal)
    \end{equation*}
    is surjective.
\end{theorem}

\begin{remark} \label{rmk:conj vs Hyp 1}
	The content of (the first part of) this Theorem \ref{thm:integrality lift thm} is exactly the analogue of Hypothesis (Hyp1) in \cite[Section 2.4]{Hid02}. The latter plays a crucial role in the proof of an axiomatic density theorem and control theorem in a general setting. 
	
	Then, in \cite[Section 6.5]{Hid02}, Hida proves this hypothesis (Hyp1) rather easily in the unitary case over the non-compactified Shimura variety. Indeed, in that case, the non-compactified ordinary locus is affine, hence the base change modulo $p^m$ is trivially surjective. Therefore, the difficult part in our setting is to extend the result at cusps (hence, the relevance of discussing minimal and toroidal compactification).
	
	As is demonstrated by the proof of \cite[Théorème 6.2]{Pil12}, the analogue of Conjecture \ref{conj:base change} for compactified Siegel Shimura varieties, establishing such a statement requires a significant amount of work to discuss the local geometry around cusps and various techniques unrelated to most of the rest of this article. Therefore, considering the length of this paper, we leave this statement as a conjecture and hope to return to its proof in subsequent work.
\end{remark}

\begin{proof}[Proof (of Theorem \ref{thm:integrality lift thm}).]
	To lighten the notation, we omit $r$ and $\tau$ in what follows. As $\Sord^*$ is affine, we know
	\[
		H^0_{\cusp}(\Sord^*, \pi^* \omega^\kappa) \otimes \RRcal/\varpi_\RRcal^m
			=
		H^0_{\cusp}(\Sord^*|_{\RRcal/\varpi_\RRcal^m}, i_m^* \pi^* \omega^\kappa)
	\]
	
	Therefore, from the base change Conjecture \ref{conj:base change}, we obtain
	\begin{align*}
		H^0_{\cusp}(\Sord, \omega^\kappa) \otimes \RRcal/\varpi_\RRcal^m
			&=
		H^0_{\cusp}(\Sord^*, \pi^* \omega^\kappa) \otimes \RRcal/\varpi_\RRcal^m \\
			&=
		H^0_{\cusp}(\Sord^*|_{\RRcal/\varpi_\RRcal^m}, \pi^* i_m^* \omega^\kappa) \\
			&=
		H^0_{\cusp}(\Sord|_{\RRcal/\varpi_\RRcal^m}, i_m^* \omega^\kappa)
	\end{align*}

	For the last assertion, the ampleness of $\omega^{\ul 1}$ on $X^*$ implies that
	\[
		H^1_{\cusp}(X^*, \pi_*\omega^{\kappa + \ul k}) = H^1_{\cusp}(X^*, \pi_*\omega^{\kappa} \otimes \omega^{\ul k}) = 0
	\]
	for all $k \gg 0$. Therefore, for sufficiently large $k$, the base change of coefficients
	\[
		H^0_{\cusp}(X^*, \pi_*\omega^{\kappa + \ul k}) \otimes \RRcal/\varpi_\RRcal^m 
			= 
		H^0_{\cusp}(X^*, i_m^* \pi_*\omega^{\kappa + \ul k})
	\]
	is valid and we can proceed as above to obtain the desired surjection.
\end{proof}

\begin{theorem} \label{thm:Pord forms extend outside ord locus}
	With notation as above, the space $e_PH^0_{\cusp}(\Sord_{1, r}, \omega^{\kappa})$ is finite dimensional over $\FF = R/\varpi_R R$. Furthermore, if $\kappa$ is sufficiently large, then
	\[
		e_PH^0_{\cusp}(\Sord_{1, r}, \omega^\kappa_{r, \tau /\FF})
			\simeq
		e_PS_\kappa(K_r, \tau; \FF).
	\]
	
	Lastly, if we assume Conjecture \ref{conj:base change}, then 
	\[
		e_PH^0_{\cusp}(\Sord_{\infty, r}, \omega^\kappa_{r, \tau /R})
			\simeq
		e_PS_\kappa(K_r, \tau; R),
	\]
	for $\kappa$ sufficiently large.
\end{theorem}

\begin{proof}
	As multiplication-by-$H$ is injective, we can embed 
	\[
		H^0_{\cusp}(\Sord_{1,r}, \omega_{r, \tau}^\kappa) 
			\xrightarrow{H^k} 
		H^0_{\cusp}(\Sord_{1,r}, \omega_{r, \tau}^{\kappa + \ul{k(p-1)}}),
	\]
	for any $k \geq 0$. Therefore, it suffices to prove that $e_P H^0_{\cusp}(\Sord_{1,r}, \omega_{r, \tau}^\kappa)$ is finite-dimensional for $\kappa$ sufficiently large. To do so, recall that
	\[
		H^0_{\cusp}(\Sord_{1,r}, \omega_{r, \tau}^\kappa)
			=
		\bigcup_{k \in \NN}
		\frac{
			S_{\kappa + \ul{k(p-1)}}(K_r, \tau; \FF)
		}{
			H^k
		},
	\]
	as in Equation \eqref{eq:Hasse mult on cohomology}.
	
	Therefore, applying $e_P$ on both sides, we obtain
	\[
		e_PH^0_{\cusp}(\Sord_{1,r}, \omega_{r, \tau}^\kappa)
			=
		\bigcup_{k \in \NN}
		\frac{
			S^{\Pord}_{\kappa + \ul{k(p-1)}}(K_r, \tau; \FF)
		}{
			H^k
		}
			=
		S^{\Pord}_{\kappa}(K_r, \tau; \FF),
	\]
	where the second equality holds from Corollary \ref{cor:iso Hasse mult on Pord parts}. This proves both the first statement and the first isomorphism.
	
	Lastly, assuming Conjecture \ref{conj:base change}, we know from Theorem \ref{thm:integrality lift thm} that the two downward ``mod $R/\varpi_R$'' maps in the diagram
	\begin{center}
	\begin{tikzcd}
		 e_PH^0_{\cusp}(\Sord_{\infty, r}, \omega_{r, \tau}^\kappa)
			\arrow[r]
			\arrow[d] &
		S^{\Pord}_{\kappa}(K_r, \tau; R)
			\arrow[d] \\
		e_PH^0_{\cusp}(\Sord_{1, r}, \omega_{r, \tau}^\kappa)
			\arrow[r] &
		S^{\Pord}_{\kappa}(K_r, \tau; \FF)
	\end{tikzcd}
	\end{center}
	are surjective for $\kappa$ sufficiently large. In particular, since the bottom map is an isomorphism, the kernel and cokernel of the top map vanish in $\FF$. By topological Nakayama's lemma, this implies that the top map is an isomorphism as desired.
\end{proof}


\section{$P$-ordinary Hida theory -- Classicality} \label{sec:classicality}
In the following section, we fix a dominant weight $\kappa$ and a $P$-nebentypus type $\tau$ of level $r$. Let $R$ be a $p$-adic ring with uniformizer $\varpi_R$. Assume $R$ is an $S_p[\tau]$-algebra as in Section \ref{subsubsec:P nebentypus forms}.

Therefore, we simply write $\omega$ for both $\omega_{r, \tau}^{\rho_{L_0, \kappa_p}}$ over $\Sord_{\infty, r}$ and its pullback over $\Ig_{\infty, n}/P$, for all $n \geq r$. Similarly, we write $\omega_0$ (resp. $\Omega$) for $\omega_{r, \tau, 0}^{\rho_{L_0, \kappa_p}}$ (resp. $\Omega_{r, \tau}^{\rho_{L_0, \kappa_p}}$) over the profinite cover $\Ig_{\infty, \infty}/P = \varprojlim_n \Ig_{\infty, n}/P$.

\subsection{Rigid analytic Igusa tower}
Let $\Sord_{\rig, r}$ denote the rigid analytic space associated to $\Sord_{\infty, r}$. Similarly, for $n\geq 1$, let $\Ig_{\rig, n}/P$ denote the rigid analytic space associated to $\Ig_{\infty, n}/P$. 

\subsubsection{Classical rigid sheaves}
Let $\omega_{\rig}$ denote the rigid coherent sheaf on $\Sord_{\rig, r}$ associated to $\omega$. By abuse of notation, we also write $\omega_{\rig}$ for its pullback to $\Ig_{\rig, n}/P$, for all $n \geq r$. 

Similarly, we define $\omega_{\rig, 0}$ (resp. $\Omega_{\rig}$) as the rigid coherent sheaf associated to $\omega_0$ (resp. $\Omega$) on the profinite rigid analytic space $\Ig_{\rig, \infty}/P = \varprojlim_r \Ig_{\rig, r}/P$ (namely, when $n = \infty$).

As $\Sord_{\rig, r}$ and $\Ig_{\rig, n}/P$ are all quasi-compacts, it follows that
\[
    H^0(\Sord_{\rig, r}, \omega_{\rig})
        =
    H^0(\Sord_{\infty, r}, \omega) \otimes \QQ_p
\]
and
\[
    H^0(\Ig_{\rig, n}/P, \omega_{\rig})
        =
    H^0(\Ig_{\infty, n}, \omega) \otimes \QQ_p.
\]

Note that the second identity also holds for $\omega_{0, \rig}$ and $\Omega_{\rig}$ but only over $\Ig_{\rig, \infty}/P$ as both sheafs are only well-defined when $n=\infty$.
    
Lastly, \eqref{eq:SES omega and Omega} induces a short exact sequence
\begin{equation} \label{eq:SES omega and Omega rig}
    0 \to \omega_{0, \rig} \to \omega_{\rig} \xrightarrow{\res} \Omega_{\rig} \to 0
\end{equation}
of coherent sheaves on $\Ig_{\rig, \infty}/P$.

\subsection{$P$-ordinary Hecke operators over the Igusa tower} \label{subsubsec:Hecke op at p scalar case}

Fix $\beta \in \HH_P$ as in Section \ref{subsubsec:certain matrices at p}. Recall that we defined a correspondence $\Sord_{\infty, r}(\beta)$ over $\Sord_{\infty, r}$ in Section \ref{subsubsec:Hecke operators U r beta}. In this section, we consider both its pullback $\Ig_{\infty, n}^{\nc}/P^u(\beta)$ via $\Ig_{\infty, n}^{\nc}/P^u \twoheadrightarrow \Ig_{\infty, r}^{\nc}/P^u \hookrightarrow \Sord_{\infty, r}$, as well as the quotient $\Ig_{\infty, n}^{\nc}/P(\beta)$ of $\Ig_{\infty, n}^{\nc}/P^u(\beta)$ obtained via $\Ig_{\infty, n}^{\nc}/P^u \twoheadrightarrow \Ig_{\infty, n}^{\nc}/P$.

\subsubsection{The operators $U_n(\beta)$ on $\Ig_{\infty, n}/P$} \label{subsubsec:Hecke operators U n beta on Ig/P}
The $R$-points of $\Ig_{\infty, n}^{\nc}/P(\beta)$ are given by tuples $(\ul{A}, \phi_n, \ul{A}', \phi_n', \pi)$, where
\begin{enumerate}
    	\item $\ul{A}$ and $\ul{A}'$ are ordinary abelian varieties in $\Sord_\infty(R)$;
    	\item $\phi_n$ and $\phi'_n$ are isomorphisms
    	\[
        		\VV^+ \otimes \mu_{p^n} \simeq A[p^n]^\circ \text{ mod } P 
            		\ \ \ \text{and} \ \ \
        		\VV^+ \otimes \mu_{p^n} \simeq A^{\prime}[p^n]^\circ \text{ mod } P;
    	\]
    	\item $\pi : \ul{A} \to \ul{A}'$ is a $p$-isogeny whose similitude factor equals $\nu(\beta)$, such that, étale locally, there exists trivialisations
    	\[
        		\phi_\infty : \VV^+ \otimes \mu_{p^\infty} \simeq A[p^\infty]^\circ
            		\ \ \ \text{and} \ \ \
        		\phi'_\infty : \VV^+ \otimes \mu_{p^\infty} \simeq A^{\prime}[p^\infty]^\circ
    	\]
   	where $\phi_\infty|_{\VV^+ \otimes \mu_{p^n}}$ mod $P = \phi_n$, $\phi'_\infty|_{\VV^+ \otimes \mu_{p^n}}$ mod $P = \phi'_n$, and
    	\[
        		(\phi_\infty')^{-1} \circ \pi \circ \phi_\infty = \beta
    	\]
\end{enumerate}

As in Section \ref{subsubsec:Hecke operators U r beta}, we have two natural projections $p_1, p_2 : \Ig_{\infty, n}^{\nc}/P(\beta) \to \Ig_{\infty, n}^{\nc}/P$ and we can define $\pi_{r, \tau}^{\rho_{L_0, \kappa}}(\beta) = \pi(\beta) : p_2^* \omega \to p_1^* \omega$ over $\Ig_{\infty, n}^{\nc}/P(\beta)$. When $n = \infty$, we have similar statements for $\omega_0$ and $\Omega$.

\begin{lemma} \label{lma:rigid auto sheaves above hensel rings}
    Given $\ol{x} \in (\Ig_{\infty,n}^{\nc} / P(\beta))(\ol{\FF}_p)$, let $\RRcal = \OO_{\Ig_{\infty,n}^{\nc} / P(\beta), \ol{x}}$ and $K = \RRcal[1/p]$. Then, for $\omega = \omega_{r, \tau}^{\rho_{L_0, \kappa}}$ and $\pi(\beta) = \pi_{r, \tau}^{\rho_{L_0, \kappa}}(\beta)$, the following diagram commutes
    \begin{center}
    \begin{tikzcd}
        W_\RRcal[\kappa'] \otimes \MMcal_{\tau, \RRcal}^\vee
            \arrow[r] &
        W_K[\kappa'] \otimes \MMcal_{\tau, K}^\vee
            \arrow[r, "T_\beta^{\alg}"] &
        W_K[\kappa'] \otimes \MMcal_{\tau, K}^\vee
            \\
        p_2^* \omega(\RRcal)
            \arrow[r]
            \arrow[u] &
        p_2^* \omega_{\rig}(K)
            \arrow[r, "\pi(\beta)"]
            \arrow[u] &
        p_1^* \omega_{\rig}(K)
            \arrow[u] 
    \end{tikzcd}
    \end{center}
    and the vertical maps are isomorphisms. Furthermore, the above is compatible with $\res$ when $n = \infty$.
\end{lemma}

\begin{proof}
	This is the exact analogue of \cite[Lemme 5.1]{Pil12} and is proved the same way. Consider $(A, \phi_n, A', \phi_n', \pi)$ above $\spec \RRcal$ associated to $\bar x$ in the definition of $\Ig_{\infty,n}^{\nc} / P(\beta)$. 
	
	Recall that $\phi_n$ and $\phi'_n$ are compatible with $\phi_\infty : \VV^+ \otimes \mu_{p^\infty} \simeq A[p^\infty]^\circ$ and $\phi'_\infty : \VV^+ \otimes \mu_{p^\infty} \simeq A'[p^\infty]^\circ$. In other words, $\pi$ corresponds to $\beta$ on the connected component of these $p$-divisible groups and the following diagram commutes
    	\begin{center}
    	\begin{tikzcd}
        		e^* \Omega^1_{A'/\RRcal}
            		\arrow[r, "\pi^*"] &
        		e^* \Omega^1_{A/\RRcal}
            	\\
        	\Lambda_0^\vee \otimes \RRcal
            	\arrow[r, "\beta"]
            	\arrow[u, "\omega(\phi'_\infty)"] &
        	\Lambda_0^\vee \otimes \RRcal
            	\arrow[u, "\omega(\phi_\infty)"] 
    	\end{tikzcd}
    	\end{center}

    	Given a section $F$ of $p^*_1 \omega$ (resp. $p_2^* \omega)$, we define $\tilde{F} \in W_\RRcal[\kappa] \otimes \MMcal_{\tau, \RRcal}^\vee$ as $\tilde{F}(g) = F(\omega(\phi_\infty) \circ g)$ (resp. $\tilde{F}(g) = F(\omega(\phi'_\infty) \circ g)$).Therefore,
    	\begin{equation} \label{eq:comparison pi beta and T beta}
    	\begin{aligned}
        		\widetilde{(\pi(\beta)F)}(g)
            		&=
        		(\pi(\beta) F)(\omega(\phi_\infty) \circ g) \\
            		&=
        		F((\pi^*)^{-1} \circ \omega(\phi_\infty) \circ g \circ \beta) \\
            		&=
        		F(\omega(\phi'_\infty) \circ \beta^{-1} \circ g \circ \beta) \\
            		&=
        		\tilde{F}(\beta^{-1} \circ g \circ \beta)  \\
        	    		&=
        		T_\beta^{\alg}\tilde{F}(g)
    	\end{aligned}
    	\end{equation}
\end{proof}

Then, analogous to \cite[Corollaire 5.1]{Pil12}, it follows from Lemma \ref{lma:rigid auto sheaves above hensel rings} and Proposition \ref{prop:Hecke stable lattice} that $\pi_{r, \tau}^{\rho_{L_0, \kappa}}(\beta)$ induces a morphism
\[
	\pi_{r, \tau}^{\rho_{L_0, \kappa}}(\beta)
        		: 
    	p_2^* \tilde{\omega}_{r, \tau}^{\rho_{L_0, \kappa}} 
        		\to 
    	p_1^* \tilde{\omega}_{r, \tau}^{\rho_{L_0, \kappa}}.
\]

Furthermore, as in Section \ref{subsubsec:integrality and prop mod p}, we can define a Hecke operator
\begin{align*}
    U_n(\beta) 
        : 
    H^0(\Ig_{\rig, n}^{\nc} / P, \omega_{\rig}) 
        &\to 
    H^0(\Ig_{\rig, n}^{\nc} / P(\beta), p_2^*\omega_{\rig}) \\
        &\xrightarrow{\pi(\beta)}
    H^0(\Ig_{\rig, n}^{\nc} / P(\beta), p_1^*\omega_{\rig}) \\
        &\xrightarrow{\tr_\beta}
    H^0(\Ig_{\rig, n}^{\nc} / P, \omega_{\rig}),
\end{align*}
where $\tr_\beta := \mu(\beta)^{-1}\tr_{p_1}$, and the same approach similarly yields a Hecke operator
\begin{align*}
    U_n(\beta) 
        : 
    H^0(\Ig_{\infty,r}^{\nc} / P, \tilde \omega_{r, \tau}^{\rho_{L_0, \kappa}}) 
        \to 
    H^0(\Ig_{\infty,r}^{\nc} / P, \tilde \omega_{r, \tau}^{\rho_{L_0, \kappa}}).
\end{align*}

When $n = \infty$, the operator $U_\infty(\beta)$ is well-defined on both $H^0(\Ig_{\infty,r}^{\nc} / P, \omega_{0,\rig})$ and $H^0(\Ig_{\infty,r}^{\nc} / P, \Omega_{\rig})$. Lastly, by the Koecher principle, all these operators extend to toroidal compactifications.

\begin{proposition} \label{prop:Hecke algebra on Ig rig n mod P}
    Let $\omega = \omega_{r, \tau}^{\rho_{L_0, \kappa}}$, $\tilde \omega = \tilde \omega_{r, \tau}^{\rho_{L_0, \kappa}}$ and $\Omega = \Omega_{r, \tau}^{\rho_{L_0, \kappa}}$. Then, given $n \geq r$, the map $\beta \mapsto U_n(\beta)$ yields algebra homomorphisms
    \[
        \ZZ[\HH_P]
            \to
        \ehom(
            H^0(
                \Ig_{\rig,n} / P, \omega_{\rig}
            )
        )
    \]
    and
    \[
        \ZZ[\HH_P]
            \to
        \ehom(
            H^0(
                \Ig_{\rig,\infty} / P, \Omega_{\rig}
            )
        )
    \]
    such that the action of $\ZZ[\HH_P]$ respects
    \begin{enumerate}
        \item the inclusion $H^0(\Ig_{\infty, n} / P, \tilde\omega) \hookrightarrow H^0(\Ig_{\rig, n} / P, \omega_{\rig})$,
        \item the subspaces of cusp forms,
        \item the morphism $H^0(\Ig_{\rig,n} / P, \omega_{\rig}) \to H^0(\Ig_{\rig,n+1} / P, \omega_{\rig})$, and
        \item the restriction map $H^0(\Ig_{\rig,n} / P, \omega_{\rig}) \to H^0(\Ig_{\rig,n} / P, \Omega_{\rig})$ from \eqref{eq:SES omega and Omega rig}.
    \end{enumerate}
\end{proposition}

\subsubsection{The operators $U_n(\beta)$ on $\Ig_{\infty, n}/P^u$} \label{subsubsec:Hecke operators U n beta on Ig/P^u}

The $R$-points of $\Ig_{\infty, n}^{\nc}/P^u(\beta)$ are given by tuples $(\ul{A}, \phi_n, \ul{A}', \phi_n', \pi)$, where
\begin{enumerate}
    	\item $\ul{A}$ and $\ul{A}'$ are ordinary abelian varieties in $\Sord_\infty(R)$;
    	\item $\phi_n$ and $\phi'_n$ are isomorphisms
    	\[
        		\VV^+ \otimes \mu_{p^n} \simeq A[p^n]^\circ \text{ mod } P^u 
            		\ \ \ \text{and} \ \ \
        		\VV^+ \otimes \mu_{p^n} \simeq A^{\prime}[p^n]^\circ \text{ mod } P^u;
    	\]	
	
    	\item $\pi : \ul{A} \to \ul{A}'$ is a $p$-isogeny whose similitude factor equals $\nu(\beta)$, such that, étale locally, there exists trivialisations
    	\[
        		\phi_\infty : \VV^+ \otimes \mu_{p^\infty} \simeq A[p^\infty]^\circ
            		\ \ \ \text{and} \ \ \
        		\phi'_\infty : \VV^+ \otimes \mu_{p^\infty} \simeq A^{\prime}[p^\infty]^\circ
    	\]
   	where $\phi_\infty|_{\VV^+ \otimes \mu_{p^n}}$ mod $P^u = \phi_n$, $\phi'_\infty|_{\VV^+ \otimes \mu_{p^n}}$ mod $P^u = \phi'_n$, and
    	\[
        		(\phi_\infty')^{-1} \circ \pi \circ \phi_\infty = \beta
    	\]
\end{enumerate}

Let $\Vscr = \Vscr_{L, \kappa_p'} \otimes \MMcal_\tau^\vee$, as in Section \ref{subsubsec:vec valued padic mod forms}. Then, as in Section \ref{subsubsec:Hecke operators U n beta on Ig/P}, we have operators
\[
    	U_n(\beta)
        		:
    	V_{\infty,r}(\Vscr; \RRcal)
        		\xrightarrow{p_2^*}
   	H^0(\Ig^{\nc}_{\infty,r} / P^u(\beta), \ul\Vscr)
        		\xrightarrow{\tr_\beta}
    	V_{\infty,r}(\Vscr; \RRcal),
\]
and one readily checks that these stabilizes the subspace $V_{\infty,n}(\rho_{L, \kappa_p}, \tau; \RRcal) \subset V_{\infty,n}(\Vscr; \RRcal)$.

\begin{proposition}
    Given $n \geq 1$, the map $\beta \mapsto U_n(\beta)$ yields an algebra homomorphism
    \[
        \ZZ[\HH_P]
            \to
        \ehom(
            V_{\infty, n}(\rho_{L, \kappa_p}, \tau; \RRcal)
        )
    \]
    such that the action of $\ZZ[\HH_P]$ respects
    \begin{enumerate}
        \item the subspace of cusp forms, and
        \item the morphism $V_{\infty, n}(\rho_{L, \kappa_p}, \tau; \RRcal) \to V_{\infty, n+1}(\rho_{L, \kappa_p}, \tau; \RRcal)$, and
        \item the map 
        $
            \Lambda_{\infty, \infty} 
                : 
            H^0(\Ig_{\infty,\infty} / P, \Omega^{\rho_{L_0, \kappa}}_{r, \tau}) 
                \xrightarrow{\sim}
            V_{\infty, \infty}^{P^u}(\rho_{L, \kappa_p}, \tau ;\RRcal)
        $ from Proposition \ref{prop:fundamental isomorphism}, via the action from Proposition \ref{prop:Hecke algebra on Ig rig n mod P} on the domain.
    \end{enumerate}
\end{proposition}

\begin{proof}
    	The first two statements follow directly from the definition of $U_n(\beta)$. To show equivariance of $\Lambda_{\infty, \infty}$, consider the projections
    	\[
        		h : \Ig_{\infty, \infty}/P^u \to \Ig_{\infty, \infty}/P
            		\ \ \ \text{and} \ \ \
        		h(\beta) : \Ig_{\infty, \infty}/P^u(\beta) \to \Ig_{\infty, \infty}/P(\beta).
    	\]

    	For any dominant weight $\kappa$ and $P$-nebentypus $\tau$ of level $r$, let $\Omega := \Omega_{r, \tau}^{\rho_{L_0, \kappa}}$. Similarly, let $\ul{\Vscr}$ (resp. $\ul{\Vscr}(\beta)$) denote the trivial vector bundle associated to $\Vscr_{L, \kappa'_p} \otimes \MMcal_\tau^\vee$ over $\Ig_{\infty, \infty}/P^u$ (resp. $\Ig_{\infty, \infty}/P^u(\beta)$). We have a map $\Omega \to h_* \ul{\Vscr}$ over $\Ig_{\infty, \infty}/P$. 
	
	Then, pulling back via $p_i$ for both $i = 1, 2$, this yields
    	\[
        		p_i^* \Omega
            		\to 
        		h(\beta)_* \ul{\Vscr}(\beta)
    	\]
    	and all these morphisms fit into the diagram
    	\begin{equation*}
    	\begin{tikzcd}
        		p_2^* \Omega
            		\arrow[r, "\pi(\beta)"]
            		\arrow[d] &
        		p_1^* \Omega
            		\arrow[ld] \\
        		h(\beta)_* \ul{\Vscr}(\beta)
    	\end{tikzcd}
    	\end{equation*}
    	over $\Ig_{\infty, \infty}/P(\beta)$.

    	By definition, the equivariance of $\Lambda_{\infty, \infty}$ is equivalent to showing that this diagram commutes. We verify this locally on $\Ig_{\infty, \infty}/P(\beta)$, with respect to the étale topology. This follows from the proof of Lemma \ref{lma:rigid auto sheaves above hensel rings}. Indeed, using the notation from this proof, we see that Equation \eqref{eq:comparison pi beta and T beta} for $g = 1$ yields
    	\[
        		(\pi(\beta) F)(\omega(\phi_\infty))
            		=
        		F(\omega(\phi'_\infty))
    	\]
    	which is exactly the desired commutativity.
\end{proof}

\subsubsection{Properties of Hecke Operators}
Now, recall that we associated a matrix $\beta_P = \beta_{P, p} \in \HH_P$ in Section \ref{subsubsec:certain matrices at p} to our fixed parabolic subgroup $P$. In this section, we study the corresponding Hecke operator $U_n(\beta_P)$ and the $P$-ordinary projector
\[
    e_P
        =
    \varinjlim_N
        (U_n(\beta_P))^{N!}.
\]

We refer to $e_P V_{\infty, \infty}^{P^u}(\RRcal)$ as the space of $\RRcal$-valued \emph{$P$-ordinary} $p$-adic modular forms. We have similar terminology for $e_P V_{\infty, \infty}^{P^u}(\rho_{L,\kappa_p}; \RRcal)$ and for cuspidal subspaces.

\begin{proposition} \label{prop: lower Igusa tower level}
    Let $n > r$. Then, for $\omega = \omega^{\rho_{L_0, \kappa}}_{r, \tau}$, we have
    \[
        U_n(\beta_P).
        H^0(
            \Ig_{\rig, n}/P, \omega_{\rig}
        )
            \subset
        H^0(
            \Ig_{\rig, n-1}/P, \omega_{\rig}
        )
    \]
    and
    \[
        U_n(\beta_P).
        H^0(
            \Ig_{\infty, n}/P, \tilde \omega
        )
            \subset
        H^0(
            \Ig_{\infty, n-1}/P, \tilde \omega
        )
    \]
\end{proposition}

\begin{proof}
    The same proof holds for both statements. It suffices to show that $I^0_n \beta_P I^0_n = I^0_n \beta_P I^0_{n-1}$, where $I^0_\bullet = I^0_{P, \bullet}$ is as in Definition \ref{def:def of PIwahori of level r}.
    
    The proof of \cite[Proposition 5.3]{Pil12} for the analogous statement in the symplectic case holds verbatim here to prove this identity in the unitary case.
\end{proof}

\begin{proposition}\label{prop:Pord forms on Ig rig r}
    For all $\kappa \in X^+(T)$ and $P$-nebentypus $\tau$ of level $r$, we have
    \begin{center}
        \begin{tikzcd}
            e_P H^0(
                \Ig_{\rig, r}/P, \omega^{\rho_{L_0, \kappa}}_{r, \tau, \rig}
            )
                \arrow[r, "\simeq"]
                &
            e_P V_\infty(\rho_{L, \kappa_p}, \tau; \RRcal) \otimes_{\ZZ_p} \QQ_p
                \\
            e_P H^0(
                \Ig_{\infty, r}/P, \tilde\omega^{\rho_{L_0, \kappa}}_{r, \tau}
            )
                \arrow[r, "\simeq"]
                \arrow[u]
                &
            e_P V_\infty(\rho_{L, \kappa_p}, \tau; \RRcal)
                \arrow[u]
        \end{tikzcd}
    \end{center}
\end{proposition}

\begin{proof}
    We consider the diagram
    \begin{equation*}
    \begin{tikzcd}
        H^0(\Ig_{\infty, \infty}/P, \tilde \omega^{\rho_{L_0, \kappa}})
            \arrow[r, "\res"] &
        H^0(\Ig_{\infty, \infty}/P, \Omega^{\rho_{L_0, \kappa}})
            \arrow[r, "\Lambda_{\infty, \infty}^{\rig}"] &
        V_{\infty, \infty}^{P^u}(\rho_{L, \kappa_p}; \RRcal)
            \\
        H^0(\Ig_{\infty, 1}/P, \tilde \omega^{\rho_{L_0, \kappa}})
            \arrow[u]
    \end{tikzcd}
    \end{equation*}

    We must show that after, upon applying the $P$-ordinary projection $e_P$, the composition of these three maps is an isomorphism. 
    
    From Proposition \ref{prop:fundamental isomorphism}, we know the last map is an isomorphism (even before applying $e_P$). From Proposition \ref{prop: lower Igusa tower level}, we know that
    \[
        e_P H^0(\Ig_{\infty, 1}/P, \tilde \omega^{\rho_{L_0, \kappa}})
            \xrightarrow{\sim} 
        e_P H^0(\Ig_{\infty, \infty}/P, \tilde \omega^{\rho_{L_0, \kappa}})
    \]
    is an isomorphism. 

    Therefore, we must show that the restriction map induces an isomorphism
    \[
        e_P H^0(\Ig_{\infty, \infty}/P, \tilde \omega^{\rho_{L_0, \kappa}})
            \xrightarrow{\sim}
        e_P H^0(\Ig_{\infty, \infty}/P, \Omega^{\rho_{L_0, \kappa}})
    \]

    This is shown by following the same logic as in the (second half of the) proof of \cite[Proposition 5.4]{Pil12}. Again, the argument holds verbatim for both the unitary case here and the analogous statement in the symplectic case.
\end{proof}

\subsection{Descent to ordinary locus}
Fix $r \geq 1$. We define $\tilde\Ig_{\infty, r}^{\nc}/P$ as the correspondence whose $R$-points are given tuples $(\ul{A}, \phi_r, \ul{A}', \phi_r', \pi))$, where
\begin{enumerate}
    \item $\ul{A}$ and $\ul{A}'$ are ordinary abelian varieties in $\Sord_\infty(R)$;
    \item $\phi_r$ and $\phi_r'$ are isomorphisms
    \[
        \VV^+ \otimes \mu_{p^r} \simeq A[p^r]^\circ \text{ mod } P 
            \ \ \ \text{and} \ \ \
        \VV^+ \otimes \mu_{p^r} \simeq A'[p^r]^\circ \text{ mod } P;
    \]
    \item $\pi : \ul{A} \to \ul{A}'$ is a $p$-isogeny whose similitude factor equals $\nu(\beta_P)$, such that, étale locally, there exists trivializations
    \[
        \tilde \phi_\infty : \VV^+ \otimes \mu_{p^\infty} \simeq A[p^\infty]^\circ
            \ \ \ \text{and} \ \ \
        \phi'_\infty : \VV^+ \otimes \mu_{p^\infty} \simeq A^{\prime}[p^\infty]^\circ
    \]
    where $\phi'_\infty|_{\VV^+ \otimes \mu_{p^r}}$ mod $P = \phi'_r$, and
    \[
        (\phi_\infty')^{-1} \circ \pi \circ \tilde \phi_\infty = \beta_P.
    \]
\end{enumerate}

By definition, there is an immersion (both open and closed) $\Ig_{\infty,r}^{\nc} / P(\beta_P) \hookrightarrow \tilde \Ig_{\infty,r}^{\nc} / P$. Furthermore, as in the previous sections, there are two projections 
\begin{center}
\begin{tikzcd}
    &
    \tilde \Ig_{\infty,r}^{\nc} / P
        \arrow[dl, "p_1"] \arrow[dr, "p_2"] &
        \\
    \Ig_{\infty,r}^{\nc} / P &
    &
    \Ig_{\infty,r}^{\nc} / P
\end{tikzcd}
\end{center}

\begin{lemma} \label{lma:shift points of tilde Ig1 to Ig1 beta P}
    Let $\tilde x : \spec k \to \tilde \Ig^{\nc}_{\infty, r}/P$ be a geometric point. Using the same notation as in the definition of $\tilde \Ig_{\infty, r}^{\nc} / P$ for the data associated to $\tilde x$, there are trivialization over $\spec k$
    \[
        \phi_\infty : \VV^+ \otimes \mu_{p^\infty} \simeq A[p^\infty]^\circ
            \ \ \ ; \ \ \
        \phi'_\infty : \VV^+ \otimes \mu_{p^\infty} \simeq A^{\prime}[p^\infty]^\circ 
    \]
    such that $\phi_\infty |_{\VV^+ \otimes \mu_{p^r}} \equiv \phi_r$ mod $P$, $\phi'_\infty |_{\VV^+ \otimes \mu_{p^r}} \equiv \phi'_r$ mod $P$, and at least one $w(\tilde x) \in \WWcal_H/\WWcal_L$ such that
    \[
        (\phi_\infty')^{-1} \circ \pi \circ \phi_\infty = \beta_P \omega(\tilde x)
    \]

    Furthermore, $\omega(\tilde x) = 1$ if and only if $\tilde x$ lies in $\Ig_{\infty,r}^{\nc} / P(\beta_P)$. In that case, $\omega(\tilde x)$ is unique.
\end{lemma}

\begin{proof}
    This follows from the correspondence between trivializations of $A[p^r]^\circ$ modulo $P$ and $P$-flags in $A[p^r]^\circ$. In other words, consider the trivializations
    \[
        \tilde \phi_\infty : \VV^+ \otimes \mu_{p^\infty} \simeq A[p^\infty]^\circ
            \ \ \ \text{and} \ \ \
        \phi'_\infty : \VV^+ \otimes \mu_{p^\infty} \simeq A^{\prime}[p^\infty]^\circ,
    \]
    where $\phi'_\infty|_{\VV^+ \otimes \mu_{p^r}}$ mod $P = \phi'_r$, and
    \[
        (\phi_\infty')^{-1} \circ \pi \circ \tilde \phi_\infty = \beta_P,
    \]
    corresponding to the point $\tilde x$, using the notation from the definition of $\tilde \Ig_{\infty,1}^{\nc} / P$. There exists some element $\omega \in \WWcal_H$ sending the $P$-flag corresponding to $\tilde \phi_\infty|_{\VV^+ \otimes \mu_{p^r}}$ mod $P$ to the $P$-flag corresponding to $\phi_r$. Therefore, we have $\tilde \phi_\infty|_{\VV^+ \otimes \mu_{p^r}} \circ \omega$ mod $P = \phi_r$.

    To obtain our result, let $\phi_\infty = \tilde \phi_\infty \circ \omega$ and $\omega(\tilde x) = \omega^{-1}$. The last two statement are clear.
\end{proof}

Once more, given a dominant weight $\kappa$ and $P$-nebentypus $\tau$ of level $r$, we define
\[
    \tilde \pi = \tilde \pi_{r, \tau}^{\rho_{L_0, \kappa}}
        :
    p_2^* \omega_{\rig}
        \to
    p_1^* \omega_{\rig},
\]
where $\omega_{\rig} = \omega_{r, \tau}^{\rho_{L_0, \kappa}, \rig}$ on $\Ig^{\nc}_{\infty, r}/P$, by proceeding as in Section \ref{subsubsec:Hecke operators U n beta on Ig/P}, with $\beta = \beta_P$. Similarly, we have a Hecke operator
\begin{align*}
    \tilde U_r
        : 
    H^0(\Ig_{\rig,r}^{\nc}/P, \omega_{\rig}) 
        &\to 
    H^0(\tilde\Ig_{\rig,r}^{\nc}/P, p_2^*\omega_{\rig}) \\
        &\xrightarrow{\tilde\pi}
    H^0(\tilde\Ig_{\rig,r}^{\nc}/P, p_1^*\omega_{\rig}) \\
        &\xrightarrow{\tr_\beta}
    H^0(\Ig_{\rig,r}^{\nc} / P, \omega_{\rig})
\end{align*}

Recall that we constructed a ``twisted'' Hecke operator $T^{\alg}_{\omega, \beta_P}$ for any $\omega \in \WWcal_H$ in Section \ref{subsec:Pord Hecke op on reps}.

\begin{lemma} \label{lma:rigid auto sheaves above hensel rings for tilde Ig1 corresp}
    Given $\tilde x \in (\tilde \Ig_{\infty,r}^{\nc} / P)(\ol{\FF}_p)$, let $\RRcal = \OO_{\tilde \Ig_{\infty,r}^{\nc} / P(\beta), \tilde x}$ and $K = \RRcal[1/p]$. Then, the following diagram commutes
    \begin{center}
    \begin{tikzcd}
        W_\RRcal[\kappa'] \otimes \MMcal_{\tau, \RRcal}^\vee
            \arrow[r] &
        W_K[\kappa'] \otimes \MMcal_{\tau, K}^\vee
            \arrow[r, "T^{\alg}_{\omega(\ol x), \beta_P}"] &
        W_K[\kappa'] \otimes \MMcal_{\tau, K}^\vee
            \\
        p_2^* \omega_{r, \tau}^{\rho_{L_0, \kappa}}(\RRcal)
            \arrow[r]
            \arrow[u] &
        p_2^* \omega_{r, \tau, \rig}^{\rho_{L_0, \kappa}}(K)
            \arrow[r, "\tilde \pi"]
            \arrow[u] &
        p_1^* \omega_{r, \tau, \rig}^{\rho_{L_0, \kappa}}(K)
            \arrow[u] 
    \end{tikzcd}
    \end{center}
    where $\omega(\tilde x) \in \WWcal_H$ is as in Lemma \ref{lma:shift points of tilde Ig1 to Ig1 beta P}, and the vertical maps are isomorphisms.
\end{lemma}

\begin{proof}
    Let $\phi_\infty$ and $\phi_\infty'$ be as in Lemma \ref{lma:shift points of tilde Ig1 to Ig1 beta P}. Then, by construction, we know that the following diagram commutes:
    \begin{center}
    \begin{tikzcd}
        e^* \Omega^1_{A'/\RRcal}
            \arrow[r, "\pi^*"] &
        e^* \Omega^1_{A/\RRcal}
            \\
        \Lambda_0^\vee \otimes \RRcal
            \arrow[r, "\omega \beta_P"]
            \arrow[u, "\omega(\phi'_\infty)"] &
        \Lambda_0^\vee \otimes \RRcal
            \arrow[u, "\omega(\phi_\infty)"]
    \end{tikzcd}
    \end{center}
    again using the notation from the definition of $\tilde \Ig_{\infty, 1}^{\nc} / P$ freely. Therefore, using a similar logic as in the proof of Lemma \ref{lma:rigid auto sheaves above hensel rings}, we obtain our result from the definition of $T^{\alg}_{\omega(\ol x), \beta_P}$ and the identity
    \[
        (\tilde \pi F)(
            \omega(\phi_\infty) \circ g
        )
            =
        F(
            \omega(\phi'_\infty) \circ \beta_P^{-1} \omega^{-1} \circ g \circ \beta_P
        ).
    \]
\end{proof}

\begin{proposition} \label{prop:difference of Hecke operators and vanishing mod p}
    Given a $P$-regular weight $\kappa$ and a $P$-nebentypus of level $r$, let $F \in e_P H^0(\Ig_{\infty, 1} / P, \tilde\omega_{r, \tau}^{\rho_{L_0, \kappa}})$
    \[
        f|_{U_r(\beta_P)}
            -
        f|_{\tilde{U}^r}
            \in
        p H^0(
            \Ig_{\infty, r} / P, \tilde\omega_{r, \tau}^{\rho_{L_0, \kappa}}
        ).
    \]
\end{proposition}

\begin{proof}
    This is just a combination of the previous two lemmas with Lemma \ref{lma:T omega is 0 mod p on Pord forms}.
\end{proof}

\begin{corollary} \label{cor:iso level r Igusa to level r ord locus}
    Given a $P$-regular weight $\kappa$ and a $P$-nebentypus of level $r$, we have a natural isomorphism
    \[
        e_P H^0(
            \Sord_{\infty, r}, \omega_{r, \tau}^{\rho_{L_0, \kappa}}
        )
            \xrightarrow{\sim}
        e_P H^0(
            \Ig_{\infty, r} / P, \omega_{r, \tau}^{\rho_{L_0, \kappa}}
        )
    \]
\end{corollary}

\begin{proof}
    This follows from the previous proposition and the topological Nakayama Lemma applied to the embedding
    \[
        e_P H^0(
            \Sord_{\infty, r}, \omega_{r, \tau}^{\rho_{L_0, \kappa}}
        )
            \hookrightarrow
        e_P H^0(
            \Ig_{\infty, r} / P, \omega_{r, \tau}^{\rho_{L_0, \kappa}}
        )
    \]
\end{proof}

\subsection{Finiteness and Rank Independence} \label{subsubsec:finiteness and rk indep}
\begin{theorem}
	Assume Conjecture \ref{conj:base change}. For all dominant weight $\kappa$ and $P$-nebentypus $\tau$ of level $r$, the module $e_P V^{\cusp}(\kappa_p, \tau; \RRcal)$ is finite free. Its rank is independent of the class of $\kappa$ modulo $p-1$.
\end{theorem}

\begin{proof}
	Assuming Conjecture \ref{conj:base change}, it follows from Theorem \ref{thm:integrality lift thm} that 
	\[
		e_PV^{\cusp}(\kappa_p, \tau; \RRcal) \otimes \RRcal/\varpi_\RRcal
			=
		e_PV_{1, \infty}^{\cusp}(\kappa_p, \tau; \RRcal/\varpi_\RRcal),
	\]
	hence the rank of $e_PV^{\cusp}(\kappa_p, \tau; \RRcal)$ is independent of the class of $\kappa$ modulo $p-1$.
	
	Therefore, we can assume $\kappa$ is sufficiently regular, in which case we know
	\[
		e_PV^{\cusp}(\kappa_p, \tau; \RRcal) = e_PS_\kappa(K_r, \tau; \RRcal)
	\]
	from Theorem \ref{thm:Pord forms extend outside ord locus}, Proposition \ref{prop:Pord forms on Ig rig r} and Corollary \ref{cor:iso level r Igusa to level r ord locus}. The latter has finite rank, as desired.
\end{proof}


\section{$P$-ordinary Hida theory -- Vertical Control Theorem} \label{sec:VCT}
Let $P$ denote a parabolic subgroup of $H_{/\ZZ_p}$ as in Section \ref{subsubsec:para subgp of G over Zp}. Let $L = P / P^u$ denotes its Levi factor, $T$ denote the maximal torus of $L$ and $T_L$ denote the cocenter of $L$. Fix a $p$-adic ring $\RRcal$ as in Section \ref{subsubsec:vec valued padic mod forms}.

In this section, let $V_{m,r}^{P^u} := V^{\cusp}_{m,r}(\RRcal)^{P^u(\ZZ/p^r\ZZ)}$. Recall that $V^{P^u} := \varprojlim \limits_m V_{m, \infty}^{P^u}$ and define
\[
	\VVcal_{P^u} := \varinjlim \limits_m  V^{P^u}/p^m V^{P^u} = \varinjlim \limits_m  V_{m, \infty}.
\]

By construction, $\VVcal_{P^u}$ is a discrete $L(\ZZ_p)$-module, hence its Pontryagin dual $\VVcal_{P^u}^* := \hom(\VVcal^{P^u}, \QQ_p/\ZZ_p)$ is a compact $\RRcal[[L(\ZZ_p))]]$. Let $\VVcal^{\Pord, *} = e_P\VVcal_{P^u}^*$, a direct summand of $\VVcal_{P^u}^*$.


As $L(\ZZ_p)$ is non-abelian, the typical arguments (see \cite[Theorem 2.4]{Hid02}) to prove a vertical control theorem for $\VVcal^{\Pord, *}$ do not apply. Instead, we study its structure over $\RRcal[[T(\ZZ_p))]]$ and $\RRcal[[T_L(\ZZ_p))]]$.

\subsection{Vertical control theorem over $T(\ZZ_p)$} \label{subsec:VCT over torus}
The natural embedding $T \hookrightarrow L$ endows $\VVcal^{\Pord, *}*$ with a structure of a compact module over $\Lambda_T :=\RRcal[[T(\ZZ_p)]]$. Let $T^\circ(\ZZ_p)$ denote the maximal pro-$p$ subgroup of $T(\ZZ_p)$, namely the kernel of $T(\ZZ_p) \to T(\ZZ/p\ZZ)$. One can use Teichmuller lifts to construct a natural section for this projection, let $\Delta_T \simeq T(\ZZ/p\ZZ)$ denote its image, and obtain a canonical factorization $T(\ZZ_p) = T^\circ(\ZZ_p) \times \Delta_T$. As $\Delta_T$ is finite group of order prime to $p$, we have the decomposition
\[
	\VVcal^{\Pord, *}
		=
	\bigoplus_{\tilde \chi}
		\VVcal^{\Pord, *}*[\chi]
		=
	\bigoplus_{\tilde \chi} \VVcal^{\Pord, *} \otimes_{\Delta_T, \chi} \ZZ_p
\]
where the direct sum runs over all characters $\tilde \chi : \Delta \to \FF_p^\times$ and $\chi : \Delta \to \ZZ_p^\times$ denotes its Teichmuller lift. The $\chi$-eigenspace $\VVcal^{\Pord, *}[\chi]$ is a compact module over $\Lambda_T^\circ := \RRcal[[T^\circ(\ZZ_p)]]$. 

\begin{theorem} \label{thm:VCT over torus}
	 The module $\VVcal^{\Pord, *}$ is finite free over $\Lambda_T^\circ$. For all dominant weights $\kappa$ of $T_0$, let $\kappa_p$ be the corresponding $p$-adic weight of $\kappa$. Then, 
	\[
		\VVcal^{\Pord, *} \otimes_{\Lambda_T, \kappa_p} \RRcal
			\simeq
		\hom(
			e_PV(\kappa_p; \RRcal),
			\RRcal
		).
	\]
	
	In particular, assuming Conjecture \ref{conj:base change}, we have
	\[
		\VVcal^{\Pord, *} \otimes_{\Lambda_T, \kappa_p} \RRcal
			\simeq
		\hom(
			S^{\Pord}_{\kappa}(G(\ZZ_p)K^p, \RRcal),
			\RRcal
		).
	\]
	for all $\kappa$ is sufficiently large.
\end{theorem}

\begin{proof}
	For the first part, it suffices to show that $\VVcal^{\Pord, *}[\chi]$ is finite free over $\Lambda_T^\circ$. For this, let $X_\chi$ denote the subset of all sufficiently large characters $\kappa_p \in X^*(T)$ such that $\kappa_p|_{\Delta_T} = \chi$. Restriction to $T^\circ(\ZZ_p)$ embeds $X_\chi$ into the weight space $\WWcal_T^\circ := \spec(\Lambda_T^\circ)$ of $T^\circ(\ZZ_p)$, and one readily sees that the image is dense. 
	
	For each $\kappa \in X_\chi$, we have
	\begin{align*}
		\VVcal^{\Pord, *}[\chi] \otimes_{\Lambda_T^\circ, \kappa_p} \RRcal
			&=
		\VVcal^{\Pord, *} \otimes_{\Lambda_T, \kappa_p} \RRcal \\
			&=
		\hom(e_P \VVcal \otimes_{\Lambda_T, \kappa_p}\RRcal, \QQ_p/\ZZ_p) \\
			&=
		\hom(e_PV(\RRcal) \otimes_{\Lambda_T, \kappa_p} \RRcal, \RRcal) \\
			&=
		\hom(e_PV(\kappa_p; \RRcal), \RRcal).
	\end{align*}
	
	Furthermore, $e_PV(\kappa_p; \RRcal)$ is canonically isomorphic to $S^{\Pord}_{\kappa}(G(\ZZ_p)K^p, \RRcal)$ if we assume Conjecture \ref{conj:base change}. The above yields both desired isomorphisms. Furthermore, it shows that $\VVcal^{\Pord, *}[\chi] \otimes_{\Lambda_T^\circ, \kappa_p} \RRcal$ is finite free over $\RRcal$.
	
	To conclude, let $s(\chi)$ denote the $\RRcal$-rank of $\VVcal^{\Pord, *}[\chi] \otimes_{T^\circ(\ZZ_p), \kappa_p} \RRcal$ and let
	\[
		\bar f_{\chi, \kappa_p}
			:
		\RRcal^{s(\chi)} = (\Lambda^\circ_T)^{s(\chi)} \otimes_{\Lambda_T^\circ, \kappa_p} \RRcal
			\to
		\VVcal^{\Pord, *}[\chi] \otimes_{T^\circ(\ZZ_p), \kappa_p} \RRcal
	\]
	be an isomorphism. By the topological version of Nakayama's Lemma, one can lift it to a surjection
	\[
		f_{\chi}
			:
		(\Lambda^\circ_T)^{s(\chi)}
			\to
		\VVcal^{\Pord, *}[\chi].
	\]
	
	Since the set $X_{\chi}$ is Zariski dense in $\WWcal_T^\circ$, it follows that $f_\chi$ is an isomorphism, concluding our proof.
\end{proof}

\subsection{Vertical control theorem over cocenter of $L(\ZZ_p)$}
Instead of taking $P^u(\ZZ_p)$-invariant of global sections on the Igusa tower in our definition of $p$-adic modular forms (see Section \ref{subsubsec:vec valued padic mod forms}), one could take invariants under the product $SP(\ZZ_p)$ of $P^u(\ZZ_p)$ with the derived subgroup of $L(\ZZ_p)$. 

Proceeding thus, the space of $p$-adic modular forms no longer admits an action of $L(\ZZ_p)$ but rather an action by the cocenter $T_L(\ZZ_p) = P(\ZZ_p) / SP(\ZZ_p)$. Then, using the same arguments as in Section \ref{subsec:VCT over torus}, one obtains a version of Theorem \ref{thm:VCT over torus} over $\Lambda_L := \RRcal[[T_L(\ZZ_p)]]$. However, this only provides a vertical control theorem for $P$-parallel weights of $T(\ZZ_p)$. As such, it would be a direct analogue of \cite[Theorème 7.1 (5)-(6)]{Pil12} in the setting of unitary groups instead of symplectic groups. 

In what follows, we generalize the above to accommodate all dominant weights instead. Namely, let $\WWcal_T := \spec(\RRcal[[T(\ZZ_p)]])$ and $\WWcal_L := \spec(\RRcal[[T_L(\ZZ_p)]]$ denote the weight space of $T(\ZZ_p)$ and $T_L(\ZZ_p)$. The obvious projection $\Lambda_T \to \Lambda_L$ corresponds to a closed embedding $\iota_L : \WWcal_L \hookrightarrow \WWcal_T$. 

Fix any dominant weight $\kappa$ of $T_0$ and let $\kappa_p$ denote the corresponding $p$-adic weight of $T$. Consider the \emph{translation-by-$\kappa$} isomorphism $\iota_{\kappa_p} : \WWcal_T \to \WWcal_T$. On classical algebraic points, it is given by $\kappa_0 \mapsto \kappa_0 + \kappa_p$. It corresponds to a ring isomorphism of $\Lambda_T = \RRcal[[T(\ZZ_p)]]$ which we do not describe explicitly. Let $\iota_{L, \kappa_p} = \iota_{\kappa_p} \circ \iota_L : \WWcal_L \hookrightarrow \WWcal_T$ and, by abuse of notation, denote the corresponding ring homomorphism $\Lambda_T \to \Lambda_L$ by $\iota_{L, \kappa_p}$ as well. Define
\[
	\VVcal_{L, \kappa_p}^*
		:=
	\VVcal^*_{P^u} \otimes_{\Lambda_T, \iota_{L, \kappa_p}} \Lambda_L,
\]
a compact $\Lambda_L$-module. In other words, the $\WWcal_L$-scheme $\spec \VVcal_{L, \kappa_p}^*$ is the restriction of $\VVcal_{P^u}^*$ over the image of $\iota_{L, \kappa_p}$.

\begin{remark}
	The image of $\iota_{L, \kappa_p}$ in $\WWcal_T$ contains the $P$-parallel lattice $[\kappa_p] := \{\kappa_p + \theta_p : \theta_p \in \iota_L(X^*(Z_L(\ZZ_p)))\}$. Given any $\kappa_p' \in [\kappa_p]$, then $\VVcal_{L, \kappa_p}^* = \VVcal_{L, \kappa_p'}^*$ as groups but their structure as $\Lambda_L$-modules differ the $P$-parallel weight $\kappa_p' - \kappa_p$. In other words, given any character $\theta_p$ of $Z_L(\ZZ_p)$, then
	\[
		\VVcal_{L, \kappa_p'}^*[\theta_p]
			=
		\VVcal^*_{P^u}[\kappa_p' + \theta_p]
			=
		\VVcal^*_{P^u}[\kappa_p + \theta_p + (\kappa_p' - \kappa_p)]
			=
		\VVcal_{L, \kappa}^*[\theta_p + (\kappa_p' - \kappa_p)].
	\]
\end{remark}

Finally, write $Z_L(\ZZ_p) = \Delta_L \times Z_L^\circ(\ZZ_p)$ where $Z^\circ_L(\ZZ_p)$ is a pro-$p$ group and $\Delta_L$ is finite group of order prime to $p$, using Teichmüller lifts as in Section \ref{subsec:VCT over torus}. Let $\Lambda_L^0 := \RRcal[[Z^\circ_L(\ZZ_p)]]$ and $\VVcal_{L, \kappa_p}^{\Pord, *} = e_P\VVcal_{L, \kappa_p}^*$. Then, proceeding as in the proof of Theorem \ref{thm:VCT over torus}, we obtain the following theorem.

\begin{theorem} \label{thm:VCT over cocenter}
	Assume Conjecture \ref{conj:base change}. Fix any dominant weight $\kappa$ of $T_0$. The module $\VVcal_{L, \kappa_p}^{\Pord, *}$ is finite free over $\Lambda_L^\circ$. For  any $P$-parallel dominant weight $\theta$, let $\theta_p$ be the corresponding $p$-adic weight of $Z_L$. If $\theta$ is sufficiently large, then
	\[
		\VVcal_{L, \kappa_p}^{\Pord, *} \otimes_{\Lambda_L, \theta_p} \RRcal
			\simeq
		\hom(
			S^{\Pord}_{\kappa+\theta}(G(\ZZ_p)K^p, \RRcal),
			\RRcal
		).
	\]
\end{theorem}

\begin{proof}
	The proof is identical by looking at isotypic components with respect to characters of $\Delta_L$. All one needs is the identity
	\[
		\VVcal_{L, \kappa_p}^{\Pord, *} \otimes_{\Lambda_L, \theta_p} \RRcal
			=
		\VVcal^{\Pord, *} \otimes_{\Lambda_T, \kappa_p  + \theta_p} \RRcal
	\]
	which is obvious from the definition of $\VVcal_{L, \kappa_p}^{\Pord, *}$.
\end{proof}

Lastly, by twisting the above by a fixed $P$-nebentypus $\tau$ of level $r$, we can similarly obtain a theorem for more general level structures at $p$.

\begin{theorem} \label{thm:VCT over cocenter with types}
	Assume Conjecture \ref{conj:base change}. Fix any dominant weight $\kappa$ of $T_0$ and a $P$-nebentypus $\tau$ of level $r$. There exists a module $\VVcal_{L, \kappa_p, \tau}^{\Pord, *}$ that is finite free over $\Lambda_L^\circ$. For  any $P$-parallel dominant weight $\theta$, let $\theta_p$ be the corresponding $p$-adic weight of $Z_L$. If $\theta$ is sufficiently large, then
	\[
		\VVcal_{L, \kappa_p, \tau}^{\Pord, *} \otimes_{\Lambda_L, \theta_p} \RRcal
			\simeq
		\hom(
			S^{\Pord}_{\kappa+\theta}(K_{P, r}, \tau, \RRcal),
			\RRcal
		).
	\]
\end{theorem}

\subsection{$P$-ordinary Hida families} \label{subsec:Pord Hida families}
Fix an integer $r \geq 0$ and a sufficiently large $p$-adic ring $R$. Let $\TT = \TT_{K_r}$ denote the Hecke algebra over $R$ generated by the double coset operators $K_r g K_r$, for all $g \in G(\AA_f^{S,p})$, where $S = S(K_r^p)$ is the set of bad primes as in Section \ref{subsubsec:bad primes}.


Let $\TT^{\Pord} = \TT^{\Pord}_{\kappa_p, \tau}$ denote the image of $\TT$ on the finite $\Lambda_L$-module $\VVcal_{L, \kappa_p, \tau}^{\Pord, *}$. By definition, given any $P$-parallel weight $\theta$ of $T_L$, the $\bQQ_p$-points of $\spec \TT^{\Pord} \otimes_{\Lambda_L, \kappa_p} R$ correspond to Hecke eigensystems for the action of $\TT$ on $e_PV(\kappa_p+\theta_p, \tau; R)$. Furthermore, it decomposes as
\begin{center}
\begin{tikzcd}
	\spec \TT^{\Pord}
		\arrow[r] &
	\spec \Lambda_L
		\\
	\coprod_\chi \spec \TT^{\Pord}_{\chi}
		\arrow[r]
		\arrow[u] &
	\coprod_\chi \spec \Lambda_L^\circ
		\arrow[u]
\end{tikzcd}
\end{center}
where $\chi$ ranges over all characters $\Delta_L \to \ZZ_p^\times$ as above, and $\TT^{\Pord}_{\chi} = \TT^{\Pord} \otimes_{\Lambda_L, \chi} \Lambda_L^\circ$.

\begin{theorem} \label{thm:Pord families}
	Assume Conjecture \ref{conj:base change}. For all characters $\tilde \chi : \Delta \to \ZZ_p^\times$, the map
	\[
		\spec \TT_\chi^{\Pord} \to \spec \Lambda_L^\circ
	\]
	is finite and all irreducible components of $\spec \TT_\chi^{\Pord}$ surject onto $\spec \Lambda_L^\circ$.
\end{theorem}

\begin{corollary}
	Fix notation as above. Let $f \in e_P V(\kappa_p, \tau; R) \otimes \FF$ be an Hecke eigenform for the action of $\TT$. For every $P$-parallel weight $\theta$ vanishing modulo $p-1$, there exists some Hecke eigenform
	\[
		g \in e_P V(\kappa_p + \theta_p, \tau; R) \otimes \bZZ_p
	\]
	such that the eigenvalue systems of $f$ and $g$ are congruent modulo the maximal ideal of $\bZZ_p$.
	
	Furthermore, there exists a sequence $(\theta_n)_{n=1}^\infty$ of very regular $P$-parallel weights converging to $0$ and Hecke eigenforms 
	\[
		g_n \in S^{\Pord}_{\kappa_p + \theta_p}(K_r, \tau; \bZZ_p)
	\]
	such that the eigenvalue systems of $g_n$ converge to the eigenvalue system of $f$.
\end{corollary}

\newpage 

\bibliography{references.bib}
\bibliographystyle{amsalpha}

\end{document}